\documentclass[10pt]{amsart}
\usepackage[T1]{fontenc}
\usepackage{lmodern}
\usepackage{amsmath,amssymb,amsthm,mathtools,booktabs}
\usepackage[margin=3.6cm]{geometry}
\usepackage{microtype}
\usepackage[hidelinks]{hyperref}
\usepackage{bookmark}
\newcommand{\R}{\mathbb R}
\newcommand{\C}{\mathbb C}

\DeclareMathOperator{\divergence}{div}
\newtheorem{maintheorem}{Theorem}

\newtheorem{theorem}{Theorem}[section]
\newtheorem{lemma}[theorem]{Lemma}
\newtheorem{proposition}[theorem]{Proposition}
\newtheorem{corollary}[theorem]{Corollary}
\theoremstyle{remark}
\numberwithin{equation}{section}
\newcommand{\manuscriptauthors}{%
\author[C. Cao]{Chen Cao}
\address{\textsc{Chen Cao}\newline School of Mathematical Sciences, CMA-Shanghai,
Shanghai Jiao Tong University, Shanghai, 200240, P. R. China}
\email{aceaccce@sjtu.edu.cn}
\author[J. Llibre]{Jaume Llibre}
\address{\textsc{Jaume Llibre}\newline Departament de Matem\`atiques,
Universitat Aut\`onoma de Barcelona, 08193 Bellaterra, Barcelona, Catalonia,
Spain\newline Reial Acad\`emia de Ci\`encies i Arts de Barcelona, La Rambla 115,
08002 Barcelona, Catalonia, Spain}
\email{jaume.llibre@uab.cat}
\author[Y. Tang]{Yilei Tang}
\address{\textsc{Yilei Tang}\newline School of Mathematical Sciences, CMA-Shanghai,
Shanghai Jiao Tong University, Shanghai, 200240, P. R. China}
\email{mathtyl@sjtu.edu.cn}
\date{}}

\usepackage{pgfplots}
\pgfplotsset{compat=1.18}

\hypersetup{pdftitle={Limit cycles on a single irreducible invariant algebraic curve of a quadratic system},pdfauthor={Chen Cao, Jaume Llibre, and Yilei Tang}}
\begin{document}
\title[Limit cycles on a single algebraic curve]{Limit cycles on a single irreducible invariant algebraic curve of a quadratic system}
\manuscriptauthors
\begin{abstract}
We prove that a fixed irreducible real invariant algebraic curve of a
quadratic polynomial differential system contains at most one limit cycle.
The degree and geometric genus of the curve are arbitrary. Two such
cycles would enclose the same focus. The cofactor and the divergence
then determine a pencil of lines whose intersections with the base
points of the field are constrained by the two periodic disks.
The pencil and a comparison of returns force a negative residue at
infinity and leave five possible intersection divisors. We exclude them using the local equations
of the branches and a comparison of the two halves of a real return
map. The comparison includes neutral cycles and periodic orbits in the
annulus between the two prescribed ovals.
\end{abstract}
\maketitle
\section{Introduction and statement of the problem}\label{sec:introduction}

Consider the differential system
\begin{equation}\label{eq:field}
 \dot x=P(x,y),\qquad \dot y=Q(x,y),\qquad
 P,Q\in\R[x,y],\quad \max(\deg P,\deg Q)\le 2 .
\end{equation}
Write $X=P\partial_x+Q\partial_y$ and $D=P_x+Q_y$. A periodic orbit
will always mean the image of a nonconstant periodic solution. It is a
\emph{limit cycle} if it is isolated among the periodic orbits in the
plane. For an algebraic periodic orbit we take its \emph{carrier} to be
the zero set of a real irreducible polynomial $F$ vanishing on the
orbit, taken with multiplicity one. Our question is whether two limit
cycles can have the same carrier.

\begin{maintheorem}\label{main:theorem}
Let $C$ be a fixed irreducible real invariant algebraic curve of
system~\eqref{eq:field}, given by its reduced minimal equation.
Then its real locus contains at most one limit cycle.
\end{maintheorem}

The degree of the curve and the geometric genus of its projective
closure are arbitrary. Its affine real locus can have other components
and isolated points. The two limit cycles in a proof by contradiction
may have multiplier one, and there may be other periodic orbits between
them. In particular a test for the stability of a smooth oval only in
the hyperbolic case does not suffice for the assertion.

An irreducible polynomial as above is unique up to a constant factor.
Indeed some factor of any polynomial vanishing on a periodic
parametrization vanishes on an arc by real analyticity, hence on the
whole orbit. If a real irreducible factor splits over $\C$, its distinct
conjugate factors intersect at every real point of their zero set. This
intersection is finite by B\'ezout's theorem. Thus a factor containing an
orbit is absolutely irreducible. B\'ezout also gives uniqueness and,
since $XF$ vanishes along the orbit, the polynomial identity
\begin{equation}\label{eq:darboux}
                 XF=KF,\qquad \deg K\le1 .
\end{equation}
The affine function $K$ is the cofactor. Taking a power of $F$ would
multiply $K$ by the same exponent and destroy the simple transverse
coordinate used in the return map.

\subsection*{Two ovals on one curve}
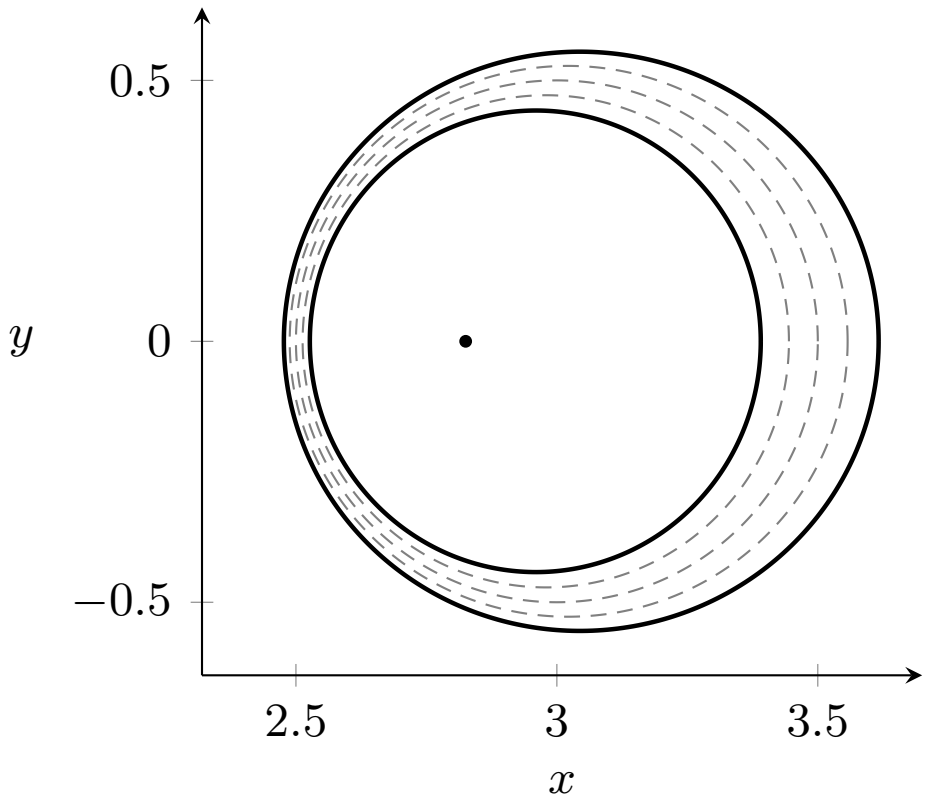
\begin{figure}[htbp]
\centering
\begin{tikzpicture}
\pgfplotstableread[row sep=\\]{
x0 y0 x1 y1 x2 y2 x3 y3 x4 y4\\
3.3906974089 0.0000000000 3.4446758432 0.0000000000 3.5000000000 0.0000000000 3.5571281499 0.0000000000 3.6165485089 0.0000000000\\
3.3906463457 0.0068187573 3.4446129447 0.0077607478 3.4999238476 0.0087262032 3.5570370516 0.0097231179 3.6164404141 0.0107600075\\
3.3904931551 0.0136363215 3.4444242581 0.0155196371 3.4996954135 0.0174497484 3.5567637998 0.0194426203 3.6161162006 0.0215152518\\
3.3902378345 0.0204514983 3.4441098103 0.0232748089 3.4993147674 0.0261679781 3.5563085239 0.0291548943 3.6155760806 0.0322609754\\
3.3898803793 0.0272630920 3.4436696462 0.0310244039 3.4987820251 0.0348782369 3.5556714394 0.0388563322 3.6148204071 0.0429924310\\
3.3894207834 0.0340699039 3.4431038286 0.0387665618 3.4980973490 0.0435778714 3.5548528476 0.0485433341 3.6138496735 0.0537048875\\
3.3888590394 0.0408707320 3.4424124385 0.0464994210 3.4972609477 0.0522642316 3.5538531353 0.0582123102 3.6126645124 0.0643936351\\
3.3881951383 0.0476643696 3.4415955755 0.0542211188 3.4962730758 0.0609346717 3.5526727742 0.0678596839 3.6112656943 0.0750539899\\
3.3874290703 0.0544496049 3.4406533572 0.0619297906 3.4951340344 0.0695865505 3.5513123202 0.0774818937 3.6096541259 0.0856812997\\
3.3865608247 0.0612252199 3.4395859201 0.0696235699 3.4938441703 0.0782172325 3.5497724129 0.0870753959 3.6078308487 0.0962709488\\
3.3855903905 0.0679899893 3.4383934195 0.0773005880 3.4924038765 0.0868240888 3.5480537749 0.0966366674 3.6057970363 0.1068183623\\
3.3845177566 0.0747426804 3.4370760300 0.0849589738 3.4908135917 0.0954044977 3.5461572105 0.1061622074 3.6035539926 0.1173190117\\
3.3833429124 0.0814820514 3.4356339454 0.0925968536 3.4890738004 0.1039558454 3.5440836051 0.1156485404 3.6011031489 0.1277684185\\
3.3820658479 0.0882068512 3.4340673793 0.1002123507 3.4871850324 0.1124755272 3.5418339237 0.1250922179 3.5984460611 0.1381621596\\
3.3806865546 0.0949158184 3.4323765655 0.1078035856 3.4851478631 0.1209609478 3.5394092103 0.1344898211 3.5955844069 0.1484958707\\
3.3792050260 0.1016076805 3.4305617580 0.1153686754 3.4829629131 0.1294095226 3.5368105859 0.1438379630 3.5925199824 0.1587652508\\
3.3776212577 0.1082811532 3.4286232319 0.1229057340 3.4806308480 0.1378186779 3.5340392478 0.1531332901 3.5892546986 0.1689660658\\
3.3759352489 0.1149349398 3.4265612831 0.1304128718 3.4781523780 0.1461858524 3.5310964678 0.1623724850 3.5857905780 0.1790941526\\
3.3741470021 0.1215677303 3.4243762296 0.1378881956 3.4755282581 0.1545084972 3.5279835909 0.1715522680 3.5821297511 0.1891454219\\
3.3722565245 0.1281782006 3.4220684113 0.1453298087 3.4727592878 0.1627840772 3.5247020336 0.1806693989 3.5782744520 0.1991158619\\
3.3702638287 0.1347650125 3.4196381907 0.1527358106 3.4698463104 0.1710100717 3.5212532823 0.1897206793 3.5742270146 0.2090015410\\
3.3681689330 0.1413268122 3.4170859533 0.1601042970 3.4667902132 0.1791839748 3.5176388917 0.1987029537 3.5699898688 0.2187986110\\
3.3659718627 0.1478622304 3.4144121084 0.1674333601 3.4635919273 0.1873032967 3.5138604830 0.2076131115 3.5655655361 0.2285033090\\
3.3636726508 0.1543698816 3.4116170893 0.1747210883 3.4602524267 0.1953655642 3.5099197421 0.2164480888 3.5609566253 0.2381119604\\
3.3612713389 0.1608483633 3.4087013540 0.1819655665 3.4567727288 0.2033683215 3.5058184178 0.2252048692 3.5561658283 0.2476209805\\
3.3587679782 0.1672962557 3.4056653858 0.1891648761 3.4531538935 0.2113091309 3.5015583200 0.2338804856 3.5511959155 0.2570268765\\
3.3561626303 0.1737121216 3.4025096937 0.1963170948 3.4493970231 0.2191855734 3.4971413176 0.2424720217 3.5460497318 0.2663262492\\
3.3534553685 0.1800945055 3.3992348132 0.2034202976 3.4455032621 0.2269952499 3.4925693367 0.2509766127 3.5407301921 0.2755157942\\
3.3506462784 0.1864419334 3.3958413067 0.2104725562 3.4414737964 0.2347357814 3.4878443588 0.2593914468 3.5352402766 0.2845923033\\
3.3477354594 0.1927529127 3.3923297643 0.2174719395 3.4373098536 0.2424048101 3.4829684187 0.2677137661 3.5295830270 0.2935526654\\
3.3447230256 0.1990259316 3.3887008042 0.2244165139 3.4330127019 0.2500000000 3.4779436023 0.2759408675 3.5237615415 0.3023938670\\
3.3416091069 0.2052594594 3.3849550735 0.2313043438 3.4285836504 0.2575190375 3.4727720451 0.2840701037 3.5177789710 0.3111129930\\
3.3383938502 0.2114519458 3.3810932488 0.2381334914 3.4240240481 0.2649596321 3.4674559296 0.2920988838 3.5116385147 0.3197072271\\
3.3350774204 0.2176018211 3.3771160366 0.2449020177 3.4193352840 0.2723195175 3.4619974841 0.3000246742 3.5053434160 0.3281738516\\
3.3316600021 0.2237074961 3.3730241740 0.2516079824 3.4145187863 0.2795964517 3.4563989798 0.3078449990 3.4988969583 0.3365102474\\
3.3281418000 0.2297673620 3.3688184297 0.2582494447 3.4095760221 0.2867882182 3.4506627297 0.3155574405 3.4923024610 0.3447138943\\
3.3245230409 0.2357797905 3.3644996040 0.2648244638 3.4045084972 0.2938926261 3.4447910860 0.3231596400 3.4855632755 0.3527823697\\
3.3208039746 0.2417431343 3.3600685299 0.2713310990 3.3993177550 0.3009075116 3.4387864384 0.3306492978 3.4786827818 0.3607133489\\
3.3169848750 0.2476557267 3.3555260732 0.2777674109 3.3940053768 0.3078307377 3.4326512123 0.3380241735 3.4716643842 0.3685046039\\
3.3130660418 0.2535158820 3.3508731337 0.2841314613 3.3885729807 0.3146601955 3.4263878667 0.3452820864 3.4645115083 0.3761540027\\
3.3090478013 0.2593218961 3.3461106452 0.2904213147 3.3830222216 0.3213938048 3.4199988925 0.3524209158 3.4572275970 0.3836595080\\
3.3049305081 0.2650720466 3.3412395764 0.2966350382 3.3773547901 0.3280295145 3.4134868105 0.3594386006 3.4498161076 0.3910191768\\
3.3007145461 0.2707645935 3.3362609312 0.3027707024 3.3715724127 0.3345653032 3.4068541695 0.3663331397 3.4422805084 0.3982311585\\
3.2964003298 0.2763977791 3.3311757497 0.3088263827 3.3656768508 0.3409991800 3.4001035451 0.3731025918 3.4346242755 0.4052936937\\
3.2919883059 0.2819698294 3.3259851078 0.3148001594 3.3596699002 0.3473291852 3.3932375372 0.3797450755 3.4268508901 0.4122051131\\
3.2874789541 0.2874789541 3.3206901187 0.3206901187 3.3535533906 0.3535533906 3.3862587689 0.3862587689 3.4189638358 0.4189638358\\
3.2828727887 0.2929233477 3.3152919327 0.3264943540 3.3473291852 0.3596699002 3.3791698845 0.3926419095 3.4109665953 0.4255683674\\
3.2781703597 0.2983011898 3.3097917377 0.3322109661 3.3409991800 0.3656768508 3.3719735481 0.3988927939 3.4028626488 0.4320172990\\
3.2733722541 0.3036106466 3.3041907599 0.3378380649 3.3345653032 0.3715724127 3.3646724418 0.4050097777 3.3946554708 0.4383093049\\
3.2684790970 0.3088498712 3.2984902639 0.3433737695 3.3280295145 0.3773547901 3.3572692646 0.4109912749 3.3863485284 0.4444431412\\
3.2634915530 0.3140170049 3.2926915531 0.3488162099 3.3213938048 0.3830222216 3.3497667305 0.4168357576 3.3779452789 0.4504176439\\
3.2584103272 0.3191101783 3.2867959699 0.3541635277 3.3146601955 0.3885729807 3.3421675671 0.4225417557 3.3694491679 0.4562317269\\
3.2532361664 0.3241275121 3.2808048963 0.3594138773 3.3078307377 0.3940053768 3.3344745147 0.4281078563 3.3608636275 0.4618843804\\
3.2479698599 0.3290671186 3.2747197537 0.3645654266 3.3009075116 0.3993177550 3.3266903244 0.4335327033 3.3521920746 0.4673746689\\
3.2426122413 0.3339271026 3.2685420035 0.3696163585 3.2938926261 0.4045084972 3.3188177571 0.4388149968 3.3434379094 0.4727017293\\
3.2371641886 0.3387055632 3.2622731470 0.3745648721 3.2867882182 0.4095760221 3.3108595823 0.4439534929 3.3346045136 0.4778647692\\
3.2316266257 0.3434005946 3.2559147255 0.3794091832 3.2795964517 0.4145187863 3.3028185768 0.4489470025 3.3256952495 0.4828630646\\
3.2260005236 0.3480102881 3.2494683204 0.3841475262 3.2723195175 0.4193352840 3.2946975235 0.4537943914 3.3167134585 0.4876959583\\
3.2202869004 0.3525327330 3.2429355536 0.3887781548 3.2649596321 0.4240240481 3.2864992107 0.4584945794 3.3076624601 0.4923628582\\
3.2144868229 0.3569660186 3.2363180868 0.3932993432 3.2575190375 0.4285836504 3.2782264304 0.4630465396 3.2985455509 0.4968632349\\
3.2086014071 0.3613082356 3.2296176221 0.3977093877 3.2500000000 0.4330127019 3.2698819781 0.4674492981 3.2893660037 0.5011966204\\
3.2026318188 0.3655574778 3.2228359013 0.4020066075 3.2424048101 0.4373098536 3.2614686511 0.4717019331 3.2801270668 0.5053626060\\
3.1965792743 0.3697118437 3.2159747062 0.4061893459 3.2347357814 0.4414737964 3.2529892481 0.4758035744 3.2708319631 0.5093608407\\
3.1904450411 0.3737694384 3.2090358585 0.4102559718 3.2269952499 0.4455032621 3.2444465682 0.4797534028 3.2614838898 0.5131910292\\
3.1842304382 0.3777283753 3.2020212188 0.4142048810 3.2191855734 0.4493970231 3.2358434099 0.4835506493 3.2520860177 0.5168529304\\
3.1779368367 0.3815867777 3.1949326873 0.4180344969 3.2113091309 0.4531538935 3.2271825705 0.4871945947 3.2426414906 0.5203463558\\
3.1715656599 0.3853427813 3.1877722026 0.4217432721 3.2033683215 0.4567727288 3.2184668455 0.4906845688 3.2331534255 0.5236711675\\
3.1651183838 0.3889945352 3.1805417419 0.4253296898 3.1953655642 0.4602524267 3.2096990274 0.4940199499 3.2236249116 0.5268272771\\
3.1585965373 0.3925402045 3.1732433204 0.4287922647 3.1873032967 0.4635919273 3.2008819058 0.4972001641 3.2140590109 0.5298146438\\
3.1520017022 0.3959779721 3.1658789904 0.4321295440 3.1791839748 0.4667902132 3.1920182659 0.5002246847 3.2044587574 0.5326332730\\
3.1453355130 0.3993060403 3.1584508416 0.4353401094 3.1710100717 0.4698463104 3.1831108885 0.5030930315 3.1948271571 0.5352832150\\
3.1385996576 0.4025226332 3.1509609997 0.4384225775 3.1627840772 0.4727592878 3.1741625494 0.5058047705 3.1851671886 0.5377645633\\
3.1317958762 0.4056259986 3.1434116263 0.4413756013 3.1545084972 0.4755282581 3.1651760186 0.5083595131 3.1754818022 0.5400774538\\
3.1249259619 0.4086144096 3.1358049179 0.4441978714 3.1461858524 0.4781523780 3.1561540598 0.5107569153 3.1657739208 0.5422220629\\
3.1179917597 0.4114861671 3.1281431055 0.4468881170 3.1378186779 0.4806308480 3.1470994302 0.5129966777 3.1560464394 0.5441986066\\
3.1109951667 0.4142396015 3.1204284535 0.4494451071 3.1294095226 0.4829629131 3.1380148800 0.5150785445 3.1463022257 0.5460073394\\
3.1039381312 0.4168730748 3.1126632591 0.4518676516 3.1209609478 0.4851478631 3.1289031517 0.5170023030 3.1365441199 0.5476485529\\
3.0968226523 0.4193849824 3.1048498515 0.4541546023 3.1124755272 0.4871850324 3.1197669798 0.5187677835 3.1267749356 0.5491225749\\
3.0896507792 0.4217737551 3.0969905908 0.4563048540 3.1039558454 0.4890738004 3.1106090906 0.5203748582 3.1169974590 0.5504297683\\
3.0824246105 0.4240378612 3.0890878673 0.4583173455 3.0954044977 0.4908135917 3.1014322018 0.5218234410 3.1072144502 0.5515705303\\
3.0751462935 0.4261758081 3.0811441003 0.4601910607 3.0868240888 0.4924038765 3.0922390218 0.5231134874 3.0974286429 0.5525452913\\
3.0678180228 0.4281861444 3.0731617372 0.4619250292 3.0782172325 0.4938441703 3.0830322498 0.5242449932 3.0876427450 0.5533545140\\
3.0604420400 0.4300674616 3.0651432527 0.4635183276 3.0695865505 0.4951340344 3.0738145754 0.5252179948 3.0778594387 0.5539986928\\
3.0530206321 0.4318183960 3.0570911472 0.4649700804 3.0609346717 0.4962730758 3.0645886780 0.5260325686 3.0680813811 0.5544783528\\
3.0455561306 0.4334376301 3.0490079461 0.4662794603 3.0522642316 0.4972609477 3.0553572267 0.5266888301 3.0583112043 0.5547940492\\
3.0380509103 0.4349238948 3.0408961987 0.4674456896 3.0435778714 0.4980973490 3.0461228803 0.5271869345 3.0485515160 0.5549463668\\
3.0305073878 0.4362759709 3.0327584766 0.4684680409 3.0348782369 0.4987820251 3.0368882866 0.5275270752 3.0388048996 0.5549359189\\
3.0229280203 0.4374926903 3.0245973730 0.4693458373 3.0261679781 0.4993147674 3.0276560822 0.5277094844 3.0290739151 0.5547633472\\
3.0153153045 0.4385729379 3.0164155013 0.4700784538 3.0174497484 0.4996954135 3.0184288925 0.5277344321 3.0193610985 0.5544293210\\
3.0076717743 0.4395156532 3.0082154937 0.4706653175 3.0087262032 0.4999238476 3.0092093311 0.5276022261 3.0096689633 0.5539345368\\
3.0000000000 0.4403198313 3.0000000000 0.4711059084 3.0000000000 0.5000000000 3.0000000000 0.5273132116 3.0000000000 0.5532797178\\
2.9923025865 0.4409845244 2.9917716866 0.4713997597 2.9912737968 0.4999238476 2.9908034889 0.5268677709 2.9903566768 0.5524656135\\
2.9845821715 0.4415088434 2.9835332348 0.4715464586 2.9825502516 0.4996954135 2.9816223750 0.5262663233 2.9807414401 0.5514929993\\
2.9768414238 0.4418919583 2.9752873398 0.4715456466 2.9738320219 0.4993147674 2.9724592233 0.5255093243 2.9711567143 0.5503626762\\
2.9690830418 0.4421331003 2.9670367092 0.4713970202 2.9651217631 0.4987820251 2.9633165856 0.5245972661 2.9616049028 0.5490754705\\
2.9613097517 0.4422315622 2.9587840617 0.4711003308 2.9564221286 0.4980973490 2.9541970008 0.5235306768 2.9520883878 0.5476322334\\
2.9535243051 0.4421866995 2.9505321256 0.4706553855 2.9477357684 0.4972609477 2.9451029942 0.5223101202 2.9426095307 0.5460338409\\
2.9457294781 0.4419979314 2.9422836379 0.4700620472 2.9390653283 0.4962730758 2.9360370779 0.5209361958 2.9331706726 0.5442811935\\
2.9379280686 0.4416647415 2.9340413425 0.4693202346 2.9304134495 0.4951340344 2.9270017499 0.5194095387 2.9237741344 0.5423752162\\
2.9301228948 0.4411866787 2.9258079888 0.4684299230 2.9217827675 0.4938441703 2.9179994940 0.5177308190 2.9144222169 0.5403168578\\
2.9223167933 0.4405633576 2.9175863308 0.4673911438 2.9131759112 0.4924038765 2.9090327799 0.5159007417 2.9051172013 0.5381070914\\
2.9145126170 0.4397944595 2.9093791252 0.4662039854 2.9045955023 0.4908135917 2.9001040624 0.5139200469 2.8958613492 0.5357469142\\
2.9067132331 0.4388797323 2.9011891304 0.4648685922 2.8960441546 0.4890738004 2.8912157817 0.5117895091 2.8866569030 0.5332373468\\
2.8989215214 0.4378189916 2.8930191050 0.4633851657 2.8875244728 0.4871850324 2.8823703624 0.5095099375 2.8775060859 0.5305794338\\
2.8911403720 0.4366121204 2.8848718064 0.4617539639 2.8790390522 0.4851478631 2.8735702139 0.5070821754 2.8684111019 0.5277742434\\
2.8833726838 0.4352590698 2.8767499895 0.4599753013 2.8705904774 0.4829629131 2.8648177299 0.5045071005 2.8593741365 0.5248228676\\
2.8756213619 0.4337598590 2.8686564054 0.4580495489 2.8621813221 0.4806308480 2.8561152876 0.5017856242 2.8503973559 0.5217264219\\
2.8678893163 0.4321145757 2.8605938000 0.4559771342 2.8538141476 0.4781523780 2.8474652483 0.4989186921 2.8414829080 0.5184860453\\
2.8601794595 0.4303233755 2.8525649128 0.4537585408 2.8454915028 0.4755282581 2.8388699562 0.4959072832 2.8326329220 0.5151029007\\
2.8524947049 0.4283864827 2.8445724752 0.4513943081 2.8372159228 0.4727592878 2.8303317387 0.4927524101 2.8238495082 0.5115781744\\
2.8448379643 0.4263041894 2.8366192099 0.4488850316 2.8289899283 0.4698463104 2.8218529056 0.4894551191 2.8151347586 0.5079130763\\
2.8372121469 0.4240768560 2.8287078289 0.4462313619 2.8208160252 0.4667902132 2.8134357493 0.4860164893 2.8064907466 0.5041088401\\
2.8296201566 0.4217049104 2.8208410326 0.4434340049 2.8126967033 0.4635919273 2.8050825438 0.4824376334 2.7979195266 0.5001667230\\
2.8220648907 0.4191888483 2.8130215086 0.4404937214 2.8046344358 0.4602524267 2.7967955447 0.4787196967 2.7894231347 0.4960880063\\
2.8145492376 0.4165292321 2.8052519302 0.4374113263 2.7966316785 0.4567727288 2.7885769890 0.4748638575 2.7810035881 0.4918739945\\
2.8070760755 0.4137266913 2.7975349556 0.4341876888 2.7886908691 0.4531538935 2.7804290944 0.4708713267 2.7726628850 0.4875260164\\
2.7996482702 0.4107819212 2.7898732262 0.4308237316 2.7808144266 0.4493970231 2.7723540588 0.4667433477 2.7644030048 0.4830454243\\
2.7922686738 0.4076956831 2.7822693657 0.4273204303 2.7730047501 0.4455032621 2.7643540605 0.4624811965 2.7562259077 0.4784335946\\
2.7849401225 0.4044688032 2.7747259789 0.4236788134 2.7652642186 0.4414737964 2.7564312571 0.4580861808 2.7481335345 0.4736919273\\
2.7776654354 0.4011021721 2.7672456509 0.4198999611 2.7575951899 0.4373098536 2.7485877857 0.4535596409 2.7401278068 0.4688218468\\
2.7704474126 0.3975967444 2.7598309452 0.4159850054 2.7500000000 0.4330127019 2.7408257619 0.4489029484 2.7322106263 0.4638248010\\
2.7632888337 0.3939535373 2.7524844033 0.4119351291 2.7424809625 0.4285836504 2.7331472799 0.4441175069 2.7243838748 0.4587022621\\
2.7561924562 0.3901736308 2.7452085436 0.4077515654 2.7350403679 0.4240240481 2.7255544116 0.4392047515 2.7166494142 0.4534557262\\
2.7491610142 0.3862581659 2.7380058598 0.4034355973 2.7276804825 0.4193352840 2.7180492066 0.4341661483 2.7090090859 0.4480867134\\
2.7421972165 0.3822083444 2.7308788204 0.3989885567 2.7204035483 0.4145187863 2.7106336914 0.4290031947 2.7014647105 0.4425967679\\
2.7353037458 0.3780254279 2.7238298677 0.3944118240 2.7132117818 0.4095760221 2.7033098692 0.4237174189 2.6940180879 0.4369874579\\
2.7284832567 0.3737107366 2.7168614164 0.3897068274 2.7061073739 0.4045084972 2.6960797194 0.4183103795 2.6866709966 0.4312603755\\
2.7217383749 0.3692656487 2.7099758531 0.3848750422 2.6990924884 0.3993177550 2.6889451967 0.4127836660 2.6794251936 0.4254171368\\
2.7150716953 0.3646915993 2.7031755352 0.3799179899 2.6921692623 0.3940053768 2.6819082314 0.4071388974 2.6722824140 0.4194593820\\
2.7084857815 0.3599900795 2.6964627899 0.3748372377 2.6853398045 0.3885729807 2.6749707285 0.4013777232 2.6652443706 0.4133887749\\
2.7019831639 0.3551626350 2.6898399133 0.3696343976 2.6786061952 0.3830222216 2.6681345670 0.3955018220 2.6583127536 0.4072070034\\
2.6955663390 0.3502108657 2.6833091700 0.3643111257 2.6719704855 0.3773547901 2.6614015999 0.3895129022 2.6514892304 0.4009157789\\
2.6892377679 0.3451364241 2.6768727916 0.3588691216 2.6654346968 0.3715724127 2.6547736536 0.3834127008 2.6447754447 0.3945168367\\
2.6829998757 0.3399410144 2.6705329762 0.3533101273 2.6590008200 0.3656768508 2.6482525269 0.3772029840 2.6381730168 0.3880119353\\
2.6768550499 0.3346263916 2.6642918879 0.3476359267 2.6526708148 0.3596699002 2.6418399914 0.3708855461 2.6316835425 0.3814028568\\
2.6708056399 0.3291943601 2.6581516555 0.3418483445 2.6464466094 0.3535533906 2.6355377904 0.3644622096 2.6253085933 0.3746914067\\
2.6648539556 0.3236467730 2.6521143721 0.3359492458 2.6403300998 0.3473291852 2.6293476385 0.3579348248 2.6190497155 0.3678794135\\
2.6590022670 0.3179855303 2.6461820943 0.3299405348 2.6343231492 0.3409991800 2.6232712213 0.3513052695 2.6129084301 0.3609687287\\
2.6532528028 0.3122125787 2.6403568415 0.3238241544 2.6284275873 0.3345653032 2.6173101946 0.3445754485 2.6068862322 0.3539612264\\
2.6476077497 0.3063299097 2.6346405952 0.3176020851 2.6226452099 0.3280295145 2.6114661845 0.3377472930 2.6009845907 0.3468588035\\
2.6420692520 0.3003395586 2.6290352985 0.3112763442 2.6169777784 0.3213938048 2.6057407862 0.3308227609 2.5952049476 0.3396633791\\
2.6366394102 0.2942436039 2.6235428551 0.3048489851 2.6114270193 0.3146601955 2.6001355640 0.3238038357 2.5895487179 0.3323768946\\
2.6313202806 0.2880441655 2.6181651291 0.2983220963 2.6059946232 0.3078307377 2.5946520507 0.3166925265 2.5840172888 0.3250013131\\
2.6261138748 0.2817434039 2.6129039444 0.2916978005 2.6006822450 0.3009075116 2.5892917471 0.3094908674 2.5786120196 0.3175386193\\
2.6210221585 0.2753435190 2.6077610835 0.2849782540 2.5954915028 0.2938926261 2.5840561216 0.3022009169 2.5733342409 0.3099908192\\
2.6160470513 0.2688467490 2.6027382880 0.2781656454 2.5904239779 0.2867882182 2.5789466098 0.2948247578 2.5681852544 0.3023599400\\
2.6111904260 0.2622553691 2.5978372571 0.2712621953 2.5854812137 0.2795964517 2.5739646136 0.2873644966 2.5631663324 0.2946480292\\
2.6064541079 0.2555716906 2.5930596476 0.2642701548 2.5806647160 0.2723195175 2.5691115014 0.2798222628 2.5582787174 0.2868571550\\
2.6018398743 0.2487980597 2.5884070734 0.2571918053 2.5759759519 0.2649596321 2.5643886073 0.2722002087 2.5535236213 0.2789894054\\
2.5973494542 0.2419368562 2.5838811048 0.2500294570 2.5714163496 0.2575190375 2.5597972305 0.2645005086 2.5489022256 0.2710468880\\
2.5929845275 0.2349904926 2.5794832681 0.2427854483 2.5669872981 0.2500000000 2.5553386354 0.2567253585 2.5444156804 0.2630317296\\
2.5887467246 0.2279614130 2.5752150456 0.2354621451 2.5626901464 0.2424048101 2.5510140507 0.2488769757 2.5400651041 0.2549460759\\
2.5846376262 0.2208520917 2.5710778744 0.2280619396 2.5585262036 0.2347357814 2.5468246689 0.2409575977 2.5358515833 0.2467920908\\
2.5806587626 0.2136650325 2.5670731467 0.2205872495 2.5544967379 0.2269952499 2.5427716466 0.2329694823 2.5317761720 0.2385719564\\
2.5768116135 0.2064027672 2.5632022089 0.2130405173 2.5506029769 0.2191855734 2.5388561033 0.2249149064 2.5278398911 0.2302878721\\
2.5730976074 0.1990678549 2.5594663617 0.2054242092 2.5468461065 0.2113091309 2.5350791215 0.2167961661 2.5240437286 0.2219420543\\
2.5695181217 0.1916628807 2.5558668594 0.1977408143 2.5432272712 0.2033683215 2.5314417461 0.2086155754 2.5203886385 0.2135367359\\
2.5660744817 0.1841904546 2.5524049097 0.1899928437 2.5397475733 0.1953655642 2.5279449841 0.2003754661 2.5168755409 0.2050741660\\
2.5627679611 0.1766532105 2.5490816733 0.1821828297 2.5364080727 0.1873032967 2.5245898043 0.1920781871 2.5135053214 0.1965566089\\
2.5595997810 0.1690538051 2.5458982637 0.1743133248 2.5332097868 0.1791839748 2.5213771369 0.1837261035 2.5102788308 0.1879863441\\
2.5565711099 0.1613949170 2.5428557471 0.1663869008 2.5301536896 0.1710100717 2.5183078732 0.1753215962 2.5071968846 0.1793656654\\
2.5536830637 0.1536792455 2.5399551414 0.1584061482 2.5272407122 0.1627840772 2.5153828653 0.1668670614 2.5042602630 0.1706968805\\
2.5509367050 0.1459095094 2.5371974169 0.1503736747 2.5244717419 0.1545084972 2.5126029255 0.1583649094 2.5014697101 0.1619823104\\
2.5483330433 0.1380884465 2.5345834953 0.1422921052 2.5218476220 0.1461858524 2.5099688266 0.1498175646 2.4988259341 0.1532242887\\
2.5458730345 0.1302188119 2.5321142498 0.1341640799 2.5193691520 0.1378186779 2.5074813011 0.1412274643 2.4963296066 0.1444251613\\
2.5435575807 0.1223033776 2.5297905051 0.1259922544 2.5170370869 0.1294095226 2.5051410412 0.1325970584 2.4939813624 0.1355872853\\
2.5413875305 0.1143449311 2.5276130365 0.1177792982 2.5148521369 0.1209609478 2.5029486982 0.1239288084 2.4917817992 0.1267130290\\
2.5393636782 0.1063462744 2.5255825705 0.1095278938 2.5128149676 0.1124755272 2.5009048828 0.1152251869 2.4897314776 0.1178047707\\
2.5374867639 0.0983102232 2.5236997842 0.1012407362 2.5109261996 0.1039558454 2.4990101645 0.1064886769 2.4878309206 0.1088648985\\
2.5357574736 0.0902396058 2.5219653049 0.0929205318 2.5091864083 0.0954044977 2.4972650714 0.0977217708 2.4860806132 0.0998958093\\
2.5341764387 0.0821372621 2.5203797107 0.0845699975 2.5075961235 0.0868240888 2.4956700902 0.0889269703 2.4844810026 0.0908999083\\
2.5327442361 0.0740060427 2.5189435296 0.0761918598 2.5061558297 0.0782172325 2.4942256658 0.0801067849 2.4830324978 0.0818796085\\
2.5314613882 0.0658488076 2.5176572398 0.0677888541 2.5048659656 0.0695865505 2.4929322013 0.0712637317 2.4817354693 0.0728373297\\
2.5303283623 0.0576684258 2.5165212695 0.0593637236 2.5037269242 0.0609346717 2.4917900577 0.0624003346 2.4805902492 0.0637754982\\
2.5293455714 0.0494677738 2.5155359966 0.0509192186 2.5027390523 0.0522642316 2.4907995540 0.0535191235 2.4795971307 0.0546965456\\
2.5285133732 0.0412497349 2.5147017489 0.0424580954 2.5019026510 0.0435778714 2.4899609667 0.0446226334 2.4787563683 0.0456029087\\
2.5278320705 0.0330171980 2.5140188041 0.0339831157 2.5012179749 0.0348782369 2.4892745301 0.0357134039 2.4780681776 0.0364970284\\
2.5273019113 0.0247730571 2.5134873891 0.0254970455 2.5006852326 0.0261679781 2.4887404359 0.0267939784 2.4775327350 0.0273813491\\
2.5269230883 0.0165202098 2.5131076807 0.0170026544 2.5003045865 0.0174497484 2.4883588334 0.0178669032 2.4771501778 0.0182583181\\
2.5266957395 0.0082615566 2.5128798051 0.0085027146 2.5000761524 0.0087262032 2.4881298293 0.0089347271 2.4769206043 0.0091303848\\
2.5266199473 0.0000000000 2.5128038382 0.0000000000 2.5000000000 0.0000000000 2.4880534874 0.0000000000 2.4768440732 0.0000000000\\
2.5266957395 -0.0082615566 2.5128798051 -0.0085027146 2.5000761524 -0.0087262032 2.4881298293 -0.0089347271 2.4769206043 -0.0091303848\\
2.5269230883 -0.0165202098 2.5131076807 -0.0170026544 2.5003045865 -0.0174497484 2.4883588334 -0.0178669032 2.4771501778 -0.0182583181\\
2.5273019113 -0.0247730571 2.5134873891 -0.0254970455 2.5006852326 -0.0261679781 2.4887404359 -0.0267939784 2.4775327350 -0.0273813491\\
2.5278320705 -0.0330171980 2.5140188041 -0.0339831157 2.5012179749 -0.0348782369 2.4892745301 -0.0357134039 2.4780681776 -0.0364970284\\
2.5285133732 -0.0412497349 2.5147017489 -0.0424580954 2.5019026510 -0.0435778714 2.4899609667 -0.0446226334 2.4787563683 -0.0456029087\\
2.5293455714 -0.0494677738 2.5155359966 -0.0509192186 2.5027390523 -0.0522642316 2.4907995540 -0.0535191235 2.4795971307 -0.0546965456\\
2.5303283623 -0.0576684258 2.5165212695 -0.0593637236 2.5037269242 -0.0609346717 2.4917900577 -0.0624003346 2.4805902492 -0.0637754982\\
2.5314613882 -0.0658488076 2.5176572398 -0.0677888541 2.5048659656 -0.0695865505 2.4929322013 -0.0712637317 2.4817354693 -0.0728373297\\
2.5327442361 -0.0740060427 2.5189435296 -0.0761918598 2.5061558297 -0.0782172325 2.4942256658 -0.0801067849 2.4830324978 -0.0818796085\\
2.5341764387 -0.0821372621 2.5203797107 -0.0845699975 2.5075961235 -0.0868240888 2.4956700902 -0.0889269703 2.4844810026 -0.0908999083\\
2.5357574736 -0.0902396058 2.5219653049 -0.0929205318 2.5091864083 -0.0954044977 2.4972650714 -0.0977217708 2.4860806132 -0.0998958093\\
2.5374867639 -0.0983102232 2.5236997842 -0.1012407362 2.5109261996 -0.1039558454 2.4990101645 -0.1064886769 2.4878309206 -0.1088648985\\
2.5393636782 -0.1063462744 2.5255825705 -0.1095278938 2.5128149676 -0.1124755272 2.5009048828 -0.1152251869 2.4897314776 -0.1178047707\\
2.5413875305 -0.1143449311 2.5276130365 -0.1177792982 2.5148521369 -0.1209609478 2.5029486982 -0.1239288084 2.4917817992 -0.1267130290\\
2.5435575807 -0.1223033776 2.5297905051 -0.1259922544 2.5170370869 -0.1294095226 2.5051410412 -0.1325970584 2.4939813624 -0.1355872853\\
2.5458730345 -0.1302188119 2.5321142498 -0.1341640799 2.5193691520 -0.1378186779 2.5074813011 -0.1412274643 2.4963296066 -0.1444251613\\
2.5483330433 -0.1380884465 2.5345834953 -0.1422921052 2.5218476220 -0.1461858524 2.5099688266 -0.1498175646 2.4988259341 -0.1532242887\\
2.5509367050 -0.1459095094 2.5371974169 -0.1503736747 2.5244717419 -0.1545084972 2.5126029255 -0.1583649094 2.5014697101 -0.1619823104\\
2.5536830637 -0.1536792455 2.5399551414 -0.1584061482 2.5272407122 -0.1627840772 2.5153828653 -0.1668670614 2.5042602630 -0.1706968805\\
2.5565711099 -0.1613949170 2.5428557471 -0.1663869008 2.5301536896 -0.1710100717 2.5183078732 -0.1753215962 2.5071968846 -0.1793656654\\
2.5595997810 -0.1690538051 2.5458982637 -0.1743133248 2.5332097868 -0.1791839748 2.5213771369 -0.1837261035 2.5102788308 -0.1879863441\\
2.5627679611 -0.1766532105 2.5490816733 -0.1821828297 2.5364080727 -0.1873032967 2.5245898043 -0.1920781871 2.5135053214 -0.1965566089\\
2.5660744817 -0.1841904546 2.5524049097 -0.1899928437 2.5397475733 -0.1953655642 2.5279449841 -0.2003754661 2.5168755409 -0.2050741660\\
2.5695181217 -0.1916628807 2.5558668594 -0.1977408143 2.5432272712 -0.2033683215 2.5314417461 -0.2086155754 2.5203886385 -0.2135367359\\
2.5730976074 -0.1990678549 2.5594663617 -0.2054242092 2.5468461065 -0.2113091309 2.5350791215 -0.2167961661 2.5240437286 -0.2219420543\\
2.5768116135 -0.2064027672 2.5632022089 -0.2130405173 2.5506029769 -0.2191855734 2.5388561033 -0.2249149064 2.5278398911 -0.2302878721\\
2.5806587626 -0.2136650325 2.5670731467 -0.2205872495 2.5544967379 -0.2269952499 2.5427716466 -0.2329694823 2.5317761720 -0.2385719564\\
2.5846376262 -0.2208520917 2.5710778744 -0.2280619396 2.5585262036 -0.2347357814 2.5468246689 -0.2409575977 2.5358515833 -0.2467920908\\
2.5887467246 -0.2279614130 2.5752150456 -0.2354621451 2.5626901464 -0.2424048101 2.5510140507 -0.2488769757 2.5400651041 -0.2549460759\\
2.5929845275 -0.2349904926 2.5794832681 -0.2427854483 2.5669872981 -0.2500000000 2.5553386354 -0.2567253585 2.5444156804 -0.2630317296\\
2.5973494542 -0.2419368562 2.5838811048 -0.2500294570 2.5714163496 -0.2575190375 2.5597972305 -0.2645005086 2.5489022256 -0.2710468880\\
2.6018398743 -0.2487980597 2.5884070734 -0.2571918053 2.5759759519 -0.2649596321 2.5643886073 -0.2722002087 2.5535236213 -0.2789894054\\
2.6064541079 -0.2555716906 2.5930596476 -0.2642701548 2.5806647160 -0.2723195175 2.5691115014 -0.2798222628 2.5582787174 -0.2868571550\\
2.6111904260 -0.2622553691 2.5978372571 -0.2712621953 2.5854812137 -0.2795964517 2.5739646136 -0.2873644966 2.5631663324 -0.2946480292\\
2.6160470513 -0.2688467490 2.6027382880 -0.2781656454 2.5904239779 -0.2867882182 2.5789466098 -0.2948247578 2.5681852544 -0.3023599400\\
2.6210221585 -0.2753435190 2.6077610835 -0.2849782540 2.5954915028 -0.2938926261 2.5840561216 -0.3022009169 2.5733342409 -0.3099908192\\
2.6261138748 -0.2817434039 2.6129039444 -0.2916978005 2.6006822450 -0.3009075116 2.5892917471 -0.3094908674 2.5786120196 -0.3175386193\\
2.6313202806 -0.2880441655 2.6181651291 -0.2983220963 2.6059946232 -0.3078307377 2.5946520507 -0.3166925265 2.5840172888 -0.3250013131\\
2.6366394102 -0.2942436039 2.6235428551 -0.3048489851 2.6114270193 -0.3146601955 2.6001355640 -0.3238038357 2.5895487179 -0.3323768946\\
2.6420692520 -0.3003395586 2.6290352985 -0.3112763442 2.6169777784 -0.3213938048 2.6057407862 -0.3308227609 2.5952049476 -0.3396633791\\
2.6476077497 -0.3063299097 2.6346405952 -0.3176020851 2.6226452099 -0.3280295145 2.6114661845 -0.3377472930 2.6009845907 -0.3468588035\\
2.6532528028 -0.3122125787 2.6403568415 -0.3238241544 2.6284275873 -0.3345653032 2.6173101946 -0.3445754485 2.6068862322 -0.3539612264\\
2.6590022670 -0.3179855303 2.6461820943 -0.3299405348 2.6343231492 -0.3409991800 2.6232712213 -0.3513052695 2.6129084301 -0.3609687287\\
2.6648539556 -0.3236467730 2.6521143721 -0.3359492458 2.6403300998 -0.3473291852 2.6293476385 -0.3579348248 2.6190497155 -0.3678794135\\
2.6708056399 -0.3291943601 2.6581516555 -0.3418483445 2.6464466094 -0.3535533906 2.6355377904 -0.3644622096 2.6253085933 -0.3746914067\\
2.6768550499 -0.3346263916 2.6642918879 -0.3476359267 2.6526708148 -0.3596699002 2.6418399914 -0.3708855461 2.6316835425 -0.3814028568\\
2.6829998757 -0.3399410144 2.6705329762 -0.3533101273 2.6590008200 -0.3656768508 2.6482525269 -0.3772029840 2.6381730168 -0.3880119353\\
2.6892377679 -0.3451364241 2.6768727916 -0.3588691216 2.6654346968 -0.3715724127 2.6547736536 -0.3834127008 2.6447754447 -0.3945168367\\
2.6955663390 -0.3502108657 2.6833091700 -0.3643111257 2.6719704855 -0.3773547901 2.6614015999 -0.3895129022 2.6514892304 -0.4009157789\\
2.7019831639 -0.3551626350 2.6898399133 -0.3696343976 2.6786061952 -0.3830222216 2.6681345670 -0.3955018220 2.6583127536 -0.4072070034\\
2.7084857815 -0.3599900795 2.6964627899 -0.3748372377 2.6853398045 -0.3885729807 2.6749707285 -0.4013777232 2.6652443706 -0.4133887749\\
2.7150716953 -0.3646915993 2.7031755352 -0.3799179899 2.6921692623 -0.3940053768 2.6819082314 -0.4071388974 2.6722824140 -0.4194593820\\
2.7217383749 -0.3692656487 2.7099758531 -0.3848750422 2.6990924884 -0.3993177550 2.6889451967 -0.4127836660 2.6794251936 -0.4254171368\\
2.7284832567 -0.3737107366 2.7168614164 -0.3897068274 2.7061073739 -0.4045084972 2.6960797194 -0.4183103795 2.6866709966 -0.4312603755\\
2.7353037458 -0.3780254279 2.7238298677 -0.3944118240 2.7132117818 -0.4095760221 2.7033098692 -0.4237174189 2.6940180879 -0.4369874579\\
2.7421972165 -0.3822083444 2.7308788204 -0.3989885567 2.7204035483 -0.4145187863 2.7106336914 -0.4290031947 2.7014647105 -0.4425967679\\
2.7491610142 -0.3862581659 2.7380058598 -0.4034355973 2.7276804825 -0.4193352840 2.7180492066 -0.4341661483 2.7090090859 -0.4480867134\\
2.7561924562 -0.3901736308 2.7452085436 -0.4077515654 2.7350403679 -0.4240240481 2.7255544116 -0.4392047515 2.7166494142 -0.4534557262\\
2.7632888337 -0.3939535373 2.7524844033 -0.4119351291 2.7424809625 -0.4285836504 2.7331472799 -0.4441175069 2.7243838748 -0.4587022621\\
2.7704474126 -0.3975967444 2.7598309452 -0.4159850054 2.7500000000 -0.4330127019 2.7408257619 -0.4489029484 2.7322106263 -0.4638248010\\
2.7776654354 -0.4011021721 2.7672456509 -0.4198999611 2.7575951899 -0.4373098536 2.7485877857 -0.4535596409 2.7401278068 -0.4688218468\\
2.7849401225 -0.4044688032 2.7747259789 -0.4236788134 2.7652642186 -0.4414737964 2.7564312571 -0.4580861808 2.7481335345 -0.4736919273\\
2.7922686738 -0.4076956831 2.7822693657 -0.4273204303 2.7730047501 -0.4455032621 2.7643540605 -0.4624811965 2.7562259077 -0.4784335946\\
2.7996482702 -0.4107819212 2.7898732262 -0.4308237316 2.7808144266 -0.4493970231 2.7723540588 -0.4667433477 2.7644030048 -0.4830454243\\
2.8070760755 -0.4137266913 2.7975349556 -0.4341876888 2.7886908691 -0.4531538935 2.7804290944 -0.4708713267 2.7726628850 -0.4875260164\\
2.8145492376 -0.4165292321 2.8052519302 -0.4374113263 2.7966316785 -0.4567727288 2.7885769890 -0.4748638575 2.7810035881 -0.4918739945\\
2.8220648907 -0.4191888483 2.8130215086 -0.4404937214 2.8046344358 -0.4602524267 2.7967955447 -0.4787196967 2.7894231347 -0.4960880063\\
2.8296201566 -0.4217049104 2.8208410326 -0.4434340049 2.8126967033 -0.4635919273 2.8050825438 -0.4824376334 2.7979195266 -0.5001667230\\
2.8372121469 -0.4240768560 2.8287078289 -0.4462313619 2.8208160252 -0.4667902132 2.8134357493 -0.4860164893 2.8064907466 -0.5041088401\\
2.8448379643 -0.4263041894 2.8366192099 -0.4488850316 2.8289899283 -0.4698463104 2.8218529056 -0.4894551191 2.8151347586 -0.5079130763\\
2.8524947049 -0.4283864827 2.8445724752 -0.4513943081 2.8372159228 -0.4727592878 2.8303317387 -0.4927524101 2.8238495082 -0.5115781744\\
2.8601794595 -0.4303233755 2.8525649128 -0.4537585408 2.8454915028 -0.4755282581 2.8388699562 -0.4959072832 2.8326329220 -0.5151029007\\
2.8678893163 -0.4321145757 2.8605938000 -0.4559771342 2.8538141476 -0.4781523780 2.8474652483 -0.4989186921 2.8414829080 -0.5184860453\\
2.8756213619 -0.4337598590 2.8686564054 -0.4580495489 2.8621813221 -0.4806308480 2.8561152876 -0.5017856242 2.8503973559 -0.5217264219\\
2.8833726838 -0.4352590698 2.8767499895 -0.4599753013 2.8705904774 -0.4829629131 2.8648177299 -0.5045071005 2.8593741365 -0.5248228676\\
2.8911403720 -0.4366121204 2.8848718064 -0.4617539639 2.8790390522 -0.4851478631 2.8735702139 -0.5070821754 2.8684111019 -0.5277742434\\
2.8989215214 -0.4378189916 2.8930191050 -0.4633851657 2.8875244728 -0.4871850324 2.8823703624 -0.5095099375 2.8775060859 -0.5305794338\\
2.9067132331 -0.4388797323 2.9011891304 -0.4648685922 2.8960441546 -0.4890738004 2.8912157817 -0.5117895091 2.8866569030 -0.5332373468\\
2.9145126170 -0.4397944595 2.9093791252 -0.4662039854 2.9045955023 -0.4908135917 2.9001040624 -0.5139200469 2.8958613492 -0.5357469142\\
2.9223167933 -0.4405633576 2.9175863308 -0.4673911438 2.9131759112 -0.4924038765 2.9090327799 -0.5159007417 2.9051172013 -0.5381070914\\
2.9301228948 -0.4411866787 2.9258079888 -0.4684299230 2.9217827675 -0.4938441703 2.9179994940 -0.5177308190 2.9144222169 -0.5403168578\\
2.9379280686 -0.4416647415 2.9340413425 -0.4693202346 2.9304134495 -0.4951340344 2.9270017499 -0.5194095387 2.9237741344 -0.5423752162\\
2.9457294781 -0.4419979314 2.9422836379 -0.4700620472 2.9390653283 -0.4962730758 2.9360370779 -0.5209361958 2.9331706726 -0.5442811935\\
2.9535243051 -0.4421866995 2.9505321256 -0.4706553855 2.9477357684 -0.4972609477 2.9451029942 -0.5223101202 2.9426095307 -0.5460338409\\
2.9613097517 -0.4422315622 2.9587840617 -0.4711003308 2.9564221286 -0.4980973490 2.9541970008 -0.5235306768 2.9520883878 -0.5476322334\\
2.9690830418 -0.4421331003 2.9670367092 -0.4713970202 2.9651217631 -0.4987820251 2.9633165856 -0.5245972661 2.9616049028 -0.5490754705\\
2.9768414238 -0.4418919583 2.9752873398 -0.4715456466 2.9738320219 -0.4993147674 2.9724592233 -0.5255093243 2.9711567143 -0.5503626762\\
2.9845821715 -0.4415088434 2.9835332348 -0.4715464586 2.9825502516 -0.4996954135 2.9816223750 -0.5262663233 2.9807414401 -0.5514929993\\
2.9923025865 -0.4409845244 2.9917716866 -0.4713997597 2.9912737968 -0.4999238476 2.9908034889 -0.5268677709 2.9903566768 -0.5524656135\\
3.0000000000 -0.4403198313 3.0000000000 -0.4711059084 3.0000000000 -0.5000000000 3.0000000000 -0.5273132116 3.0000000000 -0.5532797178\\
3.0076717743 -0.4395156532 3.0082154937 -0.4706653175 3.0087262032 -0.4999238476 3.0092093311 -0.5276022261 3.0096689633 -0.5539345368\\
3.0153153045 -0.4385729379 3.0164155013 -0.4700784538 3.0174497484 -0.4996954135 3.0184288925 -0.5277344321 3.0193610985 -0.5544293210\\
3.0229280203 -0.4374926903 3.0245973730 -0.4693458373 3.0261679781 -0.4993147674 3.0276560822 -0.5277094844 3.0290739151 -0.5547633472\\
3.0305073878 -0.4362759709 3.0327584766 -0.4684680409 3.0348782369 -0.4987820251 3.0368882866 -0.5275270752 3.0388048996 -0.5549359189\\
3.0380509103 -0.4349238948 3.0408961987 -0.4674456896 3.0435778714 -0.4980973490 3.0461228803 -0.5271869345 3.0485515160 -0.5549463668\\
3.0455561306 -0.4334376301 3.0490079461 -0.4662794603 3.0522642316 -0.4972609477 3.0553572267 -0.5266888301 3.0583112043 -0.5547940492\\
3.0530206321 -0.4318183960 3.0570911472 -0.4649700804 3.0609346717 -0.4962730758 3.0645886780 -0.5260325686 3.0680813811 -0.5544783528\\
3.0604420400 -0.4300674616 3.0651432527 -0.4635183276 3.0695865505 -0.4951340344 3.0738145754 -0.5252179948 3.0778594387 -0.5539986928\\
3.0678180228 -0.4281861444 3.0731617372 -0.4619250292 3.0782172325 -0.4938441703 3.0830322498 -0.5242449932 3.0876427450 -0.5533545140\\
3.0751462935 -0.4261758081 3.0811441003 -0.4601910607 3.0868240888 -0.4924038765 3.0922390218 -0.5231134874 3.0974286429 -0.5525452913\\
3.0824246105 -0.4240378612 3.0890878673 -0.4583173455 3.0954044977 -0.4908135917 3.1014322018 -0.5218234410 3.1072144502 -0.5515705303\\
3.0896507792 -0.4217737551 3.0969905908 -0.4563048540 3.1039558454 -0.4890738004 3.1106090906 -0.5203748582 3.1169974590 -0.5504297683\\
3.0968226523 -0.4193849824 3.1048498515 -0.4541546023 3.1124755272 -0.4871850324 3.1197669798 -0.5187677835 3.1267749356 -0.5491225749\\
3.1039381312 -0.4168730748 3.1126632591 -0.4518676516 3.1209609478 -0.4851478631 3.1289031517 -0.5170023030 3.1365441199 -0.5476485529\\
3.1109951667 -0.4142396015 3.1204284535 -0.4494451071 3.1294095226 -0.4829629131 3.1380148800 -0.5150785445 3.1463022257 -0.5460073394\\
3.1179917597 -0.4114861671 3.1281431055 -0.4468881170 3.1378186779 -0.4806308480 3.1470994302 -0.5129966777 3.1560464394 -0.5441986066\\
3.1249259619 -0.4086144096 3.1358049179 -0.4441978714 3.1461858524 -0.4781523780 3.1561540598 -0.5107569153 3.1657739208 -0.5422220629\\
3.1317958762 -0.4056259986 3.1434116263 -0.4413756013 3.1545084972 -0.4755282581 3.1651760186 -0.5083595131 3.1754818022 -0.5400774538\\
3.1385996576 -0.4025226332 3.1509609997 -0.4384225775 3.1627840772 -0.4727592878 3.1741625494 -0.5058047705 3.1851671886 -0.5377645633\\
3.1453355130 -0.3993060403 3.1584508416 -0.4353401094 3.1710100717 -0.4698463104 3.1831108885 -0.5030930315 3.1948271571 -0.5352832150\\
3.1520017022 -0.3959779721 3.1658789904 -0.4321295440 3.1791839748 -0.4667902132 3.1920182659 -0.5002246847 3.2044587574 -0.5326332730\\
3.1585965373 -0.3925402045 3.1732433204 -0.4287922647 3.1873032967 -0.4635919273 3.2008819058 -0.4972001641 3.2140590109 -0.5298146438\\
3.1651183838 -0.3889945352 3.1805417419 -0.4253296898 3.1953655642 -0.4602524267 3.2096990274 -0.4940199499 3.2236249116 -0.5268272771\\
3.1715656599 -0.3853427813 3.1877722026 -0.4217432721 3.2033683215 -0.4567727288 3.2184668455 -0.4906845688 3.2331534255 -0.5236711675\\
3.1779368367 -0.3815867777 3.1949326873 -0.4180344969 3.2113091309 -0.4531538935 3.2271825705 -0.4871945947 3.2426414906 -0.5203463558\\
3.1842304382 -0.3777283753 3.2020212188 -0.4142048810 3.2191855734 -0.4493970231 3.2358434099 -0.4835506493 3.2520860177 -0.5168529304\\
3.1904450411 -0.3737694384 3.2090358585 -0.4102559718 3.2269952499 -0.4455032621 3.2444465682 -0.4797534028 3.2614838898 -0.5131910292\\
3.1965792743 -0.3697118437 3.2159747062 -0.4061893459 3.2347357814 -0.4414737964 3.2529892481 -0.4758035744 3.2708319631 -0.5093608407\\
3.2026318188 -0.3655574778 3.2228359013 -0.4020066075 3.2424048101 -0.4373098536 3.2614686511 -0.4717019331 3.2801270668 -0.5053626060\\
3.2086014071 -0.3613082356 3.2296176221 -0.3977093877 3.2500000000 -0.4330127019 3.2698819781 -0.4674492981 3.2893660037 -0.5011966204\\
3.2144868229 -0.3569660186 3.2363180868 -0.3932993432 3.2575190375 -0.4285836504 3.2782264304 -0.4630465396 3.2985455509 -0.4968632349\\
3.2202869004 -0.3525327330 3.2429355536 -0.3887781548 3.2649596321 -0.4240240481 3.2864992107 -0.4584945794 3.3076624601 -0.4923628582\\
3.2260005236 -0.3480102881 3.2494683204 -0.3841475262 3.2723195175 -0.4193352840 3.2946975235 -0.4537943914 3.3167134585 -0.4876959583\\
3.2316266257 -0.3434005946 3.2559147255 -0.3794091832 3.2795964517 -0.4145187863 3.3028185768 -0.4489470025 3.3256952495 -0.4828630646\\
3.2371641886 -0.3387055632 3.2622731470 -0.3745648721 3.2867882182 -0.4095760221 3.3108595823 -0.4439534929 3.3346045136 -0.4778647692\\
3.2426122413 -0.3339271026 3.2685420035 -0.3696163585 3.2938926261 -0.4045084972 3.3188177571 -0.4388149968 3.3434379094 -0.4727017293\\
3.2479698599 -0.3290671186 3.2747197537 -0.3645654266 3.3009075116 -0.3993177550 3.3266903244 -0.4335327033 3.3521920746 -0.4673746689\\
3.2532361664 -0.3241275121 3.2808048963 -0.3594138773 3.3078307377 -0.3940053768 3.3344745147 -0.4281078563 3.3608636275 -0.4618843804\\
3.2584103272 -0.3191101783 3.2867959699 -0.3541635277 3.3146601955 -0.3885729807 3.3421675671 -0.4225417557 3.3694491679 -0.4562317269\\
3.2634915530 -0.3140170049 3.2926915531 -0.3488162099 3.3213938048 -0.3830222216 3.3497667305 -0.4168357576 3.3779452789 -0.4504176439\\
3.2684790970 -0.3088498712 3.2984902639 -0.3433737695 3.3280295145 -0.3773547901 3.3572692646 -0.4109912749 3.3863485284 -0.4444431412\\
3.2733722541 -0.3036106466 3.3041907599 -0.3378380649 3.3345653032 -0.3715724127 3.3646724418 -0.4050097777 3.3946554708 -0.4383093049\\
3.2781703597 -0.2983011898 3.3097917377 -0.3322109661 3.3409991800 -0.3656768508 3.3719735481 -0.3988927939 3.4028626488 -0.4320172990\\
3.2828727887 -0.2929233477 3.3152919327 -0.3264943540 3.3473291852 -0.3596699002 3.3791698845 -0.3926419095 3.4109665953 -0.4255683674\\
3.2874789541 -0.2874789541 3.3206901187 -0.3206901187 3.3535533906 -0.3535533906 3.3862587689 -0.3862587689 3.4189638358 -0.4189638358\\
3.2919883059 -0.2819698294 3.3259851078 -0.3148001594 3.3596699002 -0.3473291852 3.3932375372 -0.3797450755 3.4268508901 -0.4122051131\\
3.2964003298 -0.2763977791 3.3311757497 -0.3088263827 3.3656768508 -0.3409991800 3.4001035451 -0.3731025918 3.4346242755 -0.4052936937\\
3.3007145461 -0.2707645935 3.3362609312 -0.3027707024 3.3715724127 -0.3345653032 3.4068541695 -0.3663331397 3.4422805084 -0.3982311585\\
3.3049305081 -0.2650720466 3.3412395764 -0.2966350382 3.3773547901 -0.3280295145 3.4134868105 -0.3594386006 3.4498161076 -0.3910191768\\
3.3090478013 -0.2593218961 3.3461106452 -0.2904213147 3.3830222216 -0.3213938048 3.4199988925 -0.3524209158 3.4572275970 -0.3836595080\\
3.3130660418 -0.2535158820 3.3508731337 -0.2841314613 3.3885729807 -0.3146601955 3.4263878667 -0.3452820864 3.4645115083 -0.3761540027\\
3.3169848750 -0.2476557267 3.3555260732 -0.2777674109 3.3940053768 -0.3078307377 3.4326512123 -0.3380241735 3.4716643842 -0.3685046039\\
3.3208039746 -0.2417431343 3.3600685299 -0.2713310990 3.3993177550 -0.3009075116 3.4387864384 -0.3306492978 3.4786827818 -0.3607133489\\
3.3245230409 -0.2357797905 3.3644996040 -0.2648244638 3.4045084972 -0.2938926261 3.4447910860 -0.3231596400 3.4855632755 -0.3527823697\\
3.3281418000 -0.2297673620 3.3688184297 -0.2582494447 3.4095760221 -0.2867882182 3.4506627297 -0.3155574405 3.4923024610 -0.3447138943\\
3.3316600021 -0.2237074961 3.3730241740 -0.2516079824 3.4145187863 -0.2795964517 3.4563989798 -0.3078449990 3.4988969583 -0.3365102474\\
3.3350774204 -0.2176018211 3.3771160366 -0.2449020177 3.4193352840 -0.2723195175 3.4619974841 -0.3000246742 3.5053434160 -0.3281738516\\
3.3383938502 -0.2114519458 3.3810932488 -0.2381334914 3.4240240481 -0.2649596321 3.4674559296 -0.2920988838 3.5116385147 -0.3197072271\\
3.3416091069 -0.2052594594 3.3849550735 -0.2313043438 3.4285836504 -0.2575190375 3.4727720451 -0.2840701037 3.5177789710 -0.3111129930\\
3.3447230256 -0.1990259316 3.3887008042 -0.2244165139 3.4330127019 -0.2500000000 3.4779436023 -0.2759408675 3.5237615415 -0.3023938670\\
3.3477354594 -0.1927529127 3.3923297643 -0.2174719395 3.4373098536 -0.2424048101 3.4829684187 -0.2677137661 3.5295830270 -0.2935526654\\
3.3506462784 -0.1864419334 3.3958413067 -0.2104725562 3.4414737964 -0.2347357814 3.4878443588 -0.2593914468 3.5352402766 -0.2845923033\\
3.3534553685 -0.1800945055 3.3992348132 -0.2034202976 3.4455032621 -0.2269952499 3.4925693367 -0.2509766127 3.5407301921 -0.2755157942\\
3.3561626303 -0.1737121216 3.4025096937 -0.1963170948 3.4493970231 -0.2191855734 3.4971413176 -0.2424720217 3.5460497318 -0.2663262492\\
3.3587679782 -0.1672962557 3.4056653858 -0.1891648761 3.4531538935 -0.2113091309 3.5015583200 -0.2338804856 3.5511959155 -0.2570268765\\
3.3612713389 -0.1608483633 3.4087013540 -0.1819655665 3.4567727288 -0.2033683215 3.5058184178 -0.2252048692 3.5561658283 -0.2476209805\\
3.3636726508 -0.1543698816 3.4116170893 -0.1747210883 3.4602524267 -0.1953655642 3.5099197421 -0.2164480888 3.5609566253 -0.2381119604\\
3.3659718627 -0.1478622304 3.4144121084 -0.1674333601 3.4635919273 -0.1873032967 3.5138604830 -0.2076131115 3.5655655361 -0.2285033090\\
3.3681689330 -0.1413268122 3.4170859533 -0.1601042970 3.4667902132 -0.1791839748 3.5176388917 -0.1987029537 3.5699898688 -0.2187986110\\
3.3702638287 -0.1347650125 3.4196381907 -0.1527358106 3.4698463104 -0.1710100717 3.5212532823 -0.1897206793 3.5742270146 -0.2090015410\\
3.3722565245 -0.1281782006 3.4220684113 -0.1453298087 3.4727592878 -0.1627840772 3.5247020336 -0.1806693989 3.5782744520 -0.1991158619\\
3.3741470021 -0.1215677303 3.4243762296 -0.1378881956 3.4755282581 -0.1545084972 3.5279835909 -0.1715522680 3.5821297511 -0.1891454219\\
3.3759352489 -0.1149349398 3.4265612831 -0.1304128718 3.4781523780 -0.1461858524 3.5310964678 -0.1623724850 3.5857905780 -0.1790941526\\
3.3776212577 -0.1082811532 3.4286232319 -0.1229057340 3.4806308480 -0.1378186779 3.5340392478 -0.1531332901 3.5892546986 -0.1689660658\\
3.3792050260 -0.1016076805 3.4305617580 -0.1153686754 3.4829629131 -0.1294095226 3.5368105859 -0.1438379630 3.5925199824 -0.1587652508\\
3.3806865546 -0.0949158184 3.4323765655 -0.1078035856 3.4851478631 -0.1209609478 3.5394092103 -0.1344898211 3.5955844069 -0.1484958707\\
3.3820658479 -0.0882068512 3.4340673793 -0.1002123507 3.4871850324 -0.1124755272 3.5418339237 -0.1250922179 3.5984460611 -0.1381621596\\
3.3833429124 -0.0814820514 3.4356339454 -0.0925968536 3.4890738004 -0.1039558454 3.5440836051 -0.1156485404 3.6011031489 -0.1277684185\\
3.3845177566 -0.0747426804 3.4370760300 -0.0849589738 3.4908135917 -0.0954044977 3.5461572105 -0.1061622074 3.6035539926 -0.1173190117\\
3.3855903905 -0.0679899893 3.4383934195 -0.0773005880 3.4924038765 -0.0868240888 3.5480537749 -0.0966366674 3.6057970363 -0.1068183623\\
3.3865608247 -0.0612252199 3.4395859201 -0.0696235699 3.4938441703 -0.0782172325 3.5497724129 -0.0870753959 3.6078308487 -0.0962709488\\
3.3874290703 -0.0544496049 3.4406533572 -0.0619297906 3.4951340344 -0.0695865505 3.5513123202 -0.0774818937 3.6096541259 -0.0856812997\\
3.3881951383 -0.0476643696 3.4415955755 -0.0542211188 3.4962730758 -0.0609346717 3.5526727742 -0.0678596839 3.6112656943 -0.0750539899\\
3.3888590394 -0.0408707320 3.4424124385 -0.0464994210 3.4972609477 -0.0522642316 3.5538531353 -0.0582123102 3.6126645124 -0.0643936351\\
3.3894207834 -0.0340699039 3.4431038286 -0.0387665618 3.4980973490 -0.0435778714 3.5548528476 -0.0485433341 3.6138496735 -0.0537048875\\
3.3898803793 -0.0272630920 3.4436696462 -0.0310244039 3.4987820251 -0.0348782369 3.5556714394 -0.0388563322 3.6148204071 -0.0429924310\\
3.3902378345 -0.0204514983 3.4441098103 -0.0232748089 3.4993147674 -0.0261679781 3.5563085239 -0.0291548943 3.6155760806 -0.0322609754\\
3.3904931551 -0.0136363215 3.4444242581 -0.0155196371 3.4996954135 -0.0174497484 3.5567637998 -0.0194426203 3.6161162006 -0.0215152518\\
3.3906463457 -0.0068187573 3.4446129447 -0.0077607478 3.4999238476 -0.0087262032 3.5570370516 -0.0097231179 3.6164404141 -0.0107600075\\
3.3906974089 -0.0000000000 3.4446758432 -0.0000000000 3.5000000000 -0.0000000000 3.5571281499 -0.0000000000 3.6165485089 -0.0000000000\\
}\ovalcontours
\begin{axis}[width=9.2cm,height=6.0cm,axis equal image,
 xmin=2.32,xmax=3.70,ymin=-.64,ymax=.64,
 axis lines=left,xlabel={$x$},ylabel={$y$},ylabel style={rotate=-90},
 xtick={2.5,3,3.5},ytick={-.5,0,.5},tick label style={font=\small},
 label style={font=\small},clip=false]
\addplot[black,line width=.85pt] table[x=x0,y=y0]{\ovalcontours};
\addplot[gray,densely dashed] table[x=x1,y=y1]{\ovalcontours};
\addplot[gray,densely dashed] table[x=x2,y=y2]{\ovalcontours};
\addplot[gray,densely dashed] table[x=x3,y=y3]{\ovalcontours};
\addplot[black,line width=.85pt] table[x=x4,y=y4]{\ovalcontours};
\addplot[only marks,mark=*,mark size=1pt] coordinates {(2.82523,0)};
\end{axis}
\end{tikzpicture}
\caption{Two ovals on the same irreducible curve. The solid ovals are
the levels $H=\pm1/2500$. The dashed ovals, including the circle
$H=0$, belong to the same period annulus. The dot marks the common
interior equilibrium.}\label{fig:oval}
\end{figure}

A smooth compact oval of an invariant curve is periodic if the field
has no zero on it. Isolation also depends on the neighboring trajectories.
To see this for two nested ovals, set $B=y^2+(x-3)^2-1/4$, $c=1/2500$,
and consider
\[
 \dot x=xy,\qquad \dot y=\tfrac94 B-x(x-3),\qquad F=B^2-c^2x^9 .
\]
Here $XB=(9/2)yB$, $XF=9yF$, and on $x>0$ the field is
$x^{11/2}(H_y,-H_x)/2$ for the first integral $H=B/x^{9/2}$.
On a ray from $(3,0)$ the level $H=t$ satisfies
$r^2-1/4=t(3+r\cos\theta)^{9/2}$. For $|t|\le c$ the difference
of the two sides increases strictly on $[3/10,7/10]$ and has opposite
signs at the endpoints. Each level gives a smooth periodic radial
graph. In particular the ovals $H=\pm c$ on $F=0$ belong to a period
annulus (Figure~\ref{fig:oval}).

The curve is irreducible. On $x\ne0$ the substitution $z=B/(cx^4)$
has inverse $x=z^2$, with $y^2=cz^9-(z^2-3)^2+1/4$. The polynomial
on the right has an odd-order pole at infinity and hence is not a
square in $\C(z)$. The excluded line $x=0$ is not a component.

\subsection*{Relation to earlier results}
Algebraic limit cycles of degree greater than four occur already in
quadratic systems~\cite{CLS}. Gasull and Giacomini~\cite{GG} use invariant
curves and their cofactors to bound the number of periodic orbits in
several families. Llibre and Valls~\cite[Theorem~1]{LVinfty} prove that
a quadratic system with at most two equilibrium directions at infinity
has at most one algebraic limit cycle. Here a direction represents a
pair of antipodal points on the Poincar\'e equator. This restriction on
the field will give three distinct real directions under the hypothesis
of two cycles. How a particular curve meets those directions is a
separate question.

For two distinct irreducible carriers, disjoint disks were treated
in~\cite{CGS} and nested disks in~\cite{CCL}. On an oval of one curve
the other curve supplies a second cofactor of zero integral, by taking
the logarithm of its defining function along the orbit. With a single
carrier the zero lines of $K$ and $D-\rho K$, $\rho\le1$, constrain
the positions of the equilibria.

\subsection*{From the focus to a return map}
Suppose two ovals of $F=0$ are limit cycles. Section~\ref{sec:geometry}
first excludes disjoint disks and shows that the nested ovals surround
one strong focus. If the curve passes through the focus, its two
conjugate branches count as an ordinary double point. At infinity,
two local sheets separate at an exponent whose reciprocal is a residue
of the field. Section~\ref{sec:infinity} proves that one residue is
negative. If all three were positive, projection along an asymptote
would place a saddle beyond the periodic disk and give a strictly
monotone weight for the return. A negative direction carries at most
one sheet, leaving five intersection divisors with either one or two
multiple directions.

Section~\ref{sec:returns} derives the comparison used in this argument
from time integrals on the two halves of an actual return, including
the case of multiplier one. With one multiple direction,
Section~\ref{sec:one} locates the exterior equilibria and evaluates the comparison in each possible
projection. With two multiple directions, Section~\ref{sec:two} uses
both axis projections. At a half-order end it also gives a change
of coordinates carrying the two ovals into the already settled
one-direction case.

\section{Geometry of two putative algebraic limit cycles}\label{sec:geometry}

Let $C=\{F=0\}$ and suppose it contains two limit cycles. We use the
word disk for the bounded component of the complement of a periodic
orbit, and write $\overline U$ when the boundary is included.
An affine field cannot have an isolated periodic orbit. Indeed its
periodic mean is an equilibrium and, after translation to that
equilibrium, dilation gives a family of periodic solutions. A common
factor of $P,Q$ has constant nonzero sign in a collar of a periodic
orbit. Removing it preserves the orbits in the collar and gives a field
of degree at most one. We may therefore assume that $X$ is quadratic
and $P,Q$ are relatively prime. A real invariant affine line would
already imply uniqueness by~\cite{ZW}. We exclude it throughout the
proof by contradiction.

The closed disk bounded by a periodic orbit of a quadratic field contains
exactly one equilibrium, with nonreal eigenvalues~\cite[\S1.3, p.~115]{Bamon}.
Thus its determinant is positive. Its trace may at this stage be zero.
The possible
relative positions of the two disks are disjointness and containment,
since their boundaries are disjoint Jordan curves. We first establish
which constraints apply in either position.

\subsection{Lines that meet a periodic disk}
The singular set of the complex affine curve is finite. Integrating
\eqref{eq:darboux} shows that each local flow map multiplies $F$ by an
analytic unit. Hence the singular set is invariant and consists of
equilibria. In particular, $dF$ is nonzero on each periodic orbit of
$C$. Write $O$ for the equilibrium in the disk under consideration.
If $F(O)\ne0$, evaluation of~\eqref{eq:darboux} gives $K(O)=0$.
If $F(O)=0$, each tangent line of a complex branch through $O$ is an
eigenline of $DX(O)$, by the lowest homogeneous part of
\eqref{eq:darboux}. In eigenvector coordinates a branch tangent to the
$x$-axis has Puiseux sheets $y=y(x)=o(x)$. If two sheets first differ
by $cx^\nu$, subtraction of $P(x,y)y'=Q(x,y)$ gives
\[
           \lambda\nu=\bar\lambda .
\]
Here $\lambda$ is the tangential eigenvalue, $P=\lambda x+o(x)$
on the sheet, and the extra term from varying $P$ is multiplied by
$y'=o(1)$. The quotient $\bar\lambda/\lambda$ cannot be positive
real, even if $\lambda$ is purely imaginary. Thus each tangent has at
most one sheet, which must be unramified. Complex conjugation supplies
both tangents. They form an ordinary double point, isolated in the real
locus, and the lowest term of~\eqref{eq:darboux} gives
\begin{equation}\label{geo:focusvalue}
              K(O)=D(O)\quad\text{if the focus lies on the curve}.
\end{equation}
This calculation also covers zero trace.

The projective base scheme of the field is the common zero scheme
$Z=\{P^h=Q^h=0\}$ in $\mathbb P^2_{\C}$, where the superscript denotes
homogenization to degree two. It has length four by B\'ezout. On a
line the length of its intersection with $Z$ is the degree of the
common zero divisor of the two restricted binary quadratics. This
description counts an infinitely near tangency in the restriction as
a double root; it also counts roots at infinity.

\begin{lemma}\label{geo:disk}
The affine functions $K$ and $D-\rho K$ for $\rho\le1$ are nonconstant.
Each zero line meets the interior of each periodic disk bounded by
one of the two cycles. For any real line $\ell=0$ through the interior
of such a disk the restriction of $X\ell$ has a real zero in its
closure. For disjoint disks cut by the line this gives two distinct
zeros.
\end{lemma}
\begin{proof}
We have $n=\deg F\ge4$. For nested disks this follows by intersecting a
line through the smaller disk with both boundaries. For disjoint disks
take a line through one interior point of each. Since $|F|$ is zero on
the boundary and positive somewhere inside, an interior maximum of
$|F|$ has $K=0$. If $K$ vanished identically, the regular levels of
$F$ near a periodic oval would be periodic.

For $\rho<1$, the density $|F|^{-\rho}$ is locally integrable throughout
the closed disk. At a regular zero take $F$ as a coordinate, and at
the possible interior double point $|F|$ is comparable with the
squared distance to the point. Invariance of the disk, the Jacobian
formula for the flow and~\eqref{eq:darboux} yield
\begin{equation}\label{geo:weight}
            \int_U |F|^{-\rho}(D-\rho K)\,dx\,dy=0 .
\end{equation}
Indeed change variables by the time $t$ map, then differentiate at zero.
The exponential factor and its first derivative are bounded uniformly
on the closed disk for bounded small times. If $D-\rho K$ were
identically zero, the induced transverse flux, in the coordinate
$s=F$ on one side of the oval, would have density
$|s|^{-\rho}c(s)\,ds$, $c(0)>0$. The measure from zero to $s$ is
finite and strictly increasing in $|s|$. Its invariance forces the
one-sided return to be the identity, contradicting isolation.
Equation~\eqref{geo:weight} now gives both signs in $U$.

For the endpoint $\rho=1$ it is convenient to work on the curve.
In general coordinates $u=P/F_y$ in its function field satisfies
$Xu=(D-K)u$. This follows by differentiating~\eqref{eq:darboux} with
respect to $y$ and substituting $PF_x=-QF_y$ on $C$. Near a smooth
closed trajectory $X=u(F_y,-F_x)$, so $u$ is a real analytic unit there
even where this particular quotient is indeterminate. Consequently
$\int(D-K)\,dt=0$ on the trajectory. If $D=K$ identically, $u$ belongs
to the constant field $\C$: a nonzero derivation of a one-variable
function field in characteristic zero cannot kill a nonconstant element,
since the extension of the rational function field it generates is
finite separable. Thus $P=cF_y$ on $C$, with $c\ne0$. Taking coordinates
with $\deg F_y=n-1$ makes $P-cF_y$ a nonzero polynomial of degree
$n-1$ divisible by $F$, a contradiction. The line $D-K=0$ therefore
takes both signs on the oval and enters the open disk.

For a transverse parallel translate of $\ell$, choose a chord in the
disk. At its two endpoints the normal components of the consistently
oriented boundary field have opposite signs. The intermediate value
theorem gives a zero on the chord. Pass to a limit of transverse
translates, using compactness of the closed disk. The restriction of
$X\ell$ is a nonzero polynomial, since the line is not invariant.
\end{proof}

\subsection{Sheets at infinity and the time differential}\label{sgeo:section}\label{sgeo:time}
To decide whether the disks can be disjoint, we relate the
directions of the field to the singularities of the curve. The radial
case would be the projectivization of a constant three-dimensional
linear field. A time map fixing four points of a periodic orbit in
general position would fix the whole projective plane, contrary to
isolation. In the nonradial case \cite[Theorem~1]{LVinfty} gives
three distinct real roots of the direction cubic $xQ_2-yP_2$.

Choose real linear coordinates so that none of these three points is
$[0:1:0]$. In the chart $z=1/x$, $s=y/x$, put
\[
 R(s)=P_2(1,s),\qquad h(s)=Q_2(1,s)-sR(s).
\]
Write $s_i$ for the roots of $h$. The residues and the intersection
multiplicities used throughout the proof are
\begin{equation}\label{inf:data}
 \sigma_i=-R(s_i)/h'(s_i),\qquad
 M_i=I_{[1:s_i:0]}(\overline C,L_\infty).
\end{equation}
We put $M_i=0$ at an unoccupied direction. To see why these two sets of
numbers belong together, write $F_n=x^nf(s)$. The highest homogeneous part
of $XF=KF$ gives
\[
 K_1(1,s)=nR(s)+h(s) f'(s)/f(s).
\]
Every zero of $f$ is thus a zero of $h$. The partial fractions of $-R/h$
have residues $\sigma_i$ and their sum is the coefficient of $1/s$ at
infinity, which is one. Taking the divergence directly gives
$D_1(1,s)=3R(s)+h'(s)$. In particular,
\begin{align}
 \sum_i M_i&=n, & \sum_i\sigma_i&=1,\label{inf:sums}\\
 K_1(1,s_i)&=(M_i-n\sigma_i)h'(s_i),&
 D_1(1,s_i)&=(1-3\sigma_i)h'(s_i).\label{inf:affine}
\end{align}

\begin{lemma}\label{inf:sheets}
At a direction with $M_i\ge2$, any two of the $M_i$ Puiseux sheets first
differ in degree $1/\sigma_i$ in $z$. In particular $\sigma_i>0$. If
$1/\sigma_i=j/e$ in lowest terms with $e>1$, the sheets form groups of
$e$ with at most one additional single sheet. If $e=1$, each sheet is
a smooth transverse branch.
\end{lemma}

\begin{proof}
Let $U=P^h(1,s,z)$ and $V=Q^h(1,s,z)$, where the superscript denotes
homogenization to degree two. On every sheet one has
\begin{equation}\label{inf:sheet-ode}
             zU(s,z)\,ds/dz=sU(s,z)-V(s,z).
\end{equation}
If $U(s_i,0)\ne0$, subtract the equations for two sheets after dividing
by $U$. For their difference $\Delta$, the limit of $z\Delta'/\Delta$
is the first exponent of $\Delta$. The right side tends to
$-h'(s_i)/R(s_i)$. Comparing every pair, including conjugate sheets
of the same branch, gives the assertion about exponents. All terms of
smaller order lie in the common single-valued prefix. The coefficients
at order $j/e$ are pairwise distinct and continuation around $z=0$
multiplies them by $\exp(2\pi\mathrm i j/e)$. Their orbits therefore
have length $e$, except for a possible zero coefficient. Continuation
fixes the sheet with this coefficient, since no other sheet has it.

If $U(s_i,0)=0$, subtract \eqref{inf:sheet-ode} without dividing by $U$.
The two terms on the left are
$zU(s_1,z)\Delta'$ and $z[U(s_1,z)-U(s_2,z)]s_2'$.
Both have order strictly higher than $\Delta$. The right side has the
same order as $\Delta$, with coefficient $-h'(s_i)\ne0$ relative to
$\Delta$. Thus such a direction has at most one sheet.
\end{proof}

On the projective normalization, let $g$ denote the genus,
$r_\infty$ the number of places over infinity, and $\omega=dx/P=dy/Q$
the time differential. In the chart of \eqref{inf:sheet-ode} one has
$\omega=-dz/U$.
At a base direction the possible single sheet is smooth, with $V=(s-zs')U$ on it. The order of $U$
there is exactly the length of $(U,V)$ restricted to that branch.
On a nonbase branch with $z=t^e$ the order of $\omega$ is $e-1$.
Thus the total order at infinity is $n-r_\infty$ less the length
of $Z\cap\overline C$ at infinity.

At a point with $M$ sheets, $b$ branches and first difference $\lambda$ the discriminant gives
\begin{equation}\label{sgeo:discriminant}
       2\delta=M(M-1)\lambda-M+b\qquad (M\ge2).
\end{equation}
To see the count, take the Weierstrass polynomial of the local equation
in $s$. Its discriminant is the product of all ordered differences of
distinct sheets, up to sign; its order in $z$ is $M(M-1)\lambda$.
The order of the discriminant on the normalization is
$\sum(e-1)=M-b$. Indeed each block is given by $t^e=z$. Passing from
the local ring to its normalization changes the discriminant order by
twice their colength, $2\delta$, by the determinant of a change of
lattice in the trace pairing. This proves~\eqref{sgeo:discriminant}.
An empty or transverse direction makes zero contribution on both sides.

For a nonsingular finite branch the ideal $(P,Q)$ restricted to it
has colength equal to the order of the tangential velocity, that is,
the pole order of $\omega$. For a singular reduced germ this rule
has a correction. Take a general linear coordinate $x$ such that
on branch $\gamma$ one has $x=t^{m_\gamma}$, and let $b$ be the number
of branches. Write $R_0=\C\{x,y\}/(F)$,
$\ell_p=\dim_\C R_0/(P,Q)$ and
$\tau_p=\dim_\C R_0/(F_x,F_y)$. On the total fraction ring
\[
       (P,Q)R_0=(P/F_y)(F_y,-F_x)R_0.
\]
The colength of a principal nonzero divisor is the sum of its orders
on the branches. This follows by comparing multiplication on $R_0$
and its normalization: on their finite-dimensional quotient the
kernel and cokernel have the same dimension. Multiplying a finite
colength ideal by a nonzero divisor adds the latter's colength.
Apply this fact to $F_y(P,Q)=P(F_y,-F_x)$. If $z_p$ is the sum of
the orders of branch velocities, it gives
\[
 \ell_p-\tau_p=\sum_\gamma\operatorname{ord}_\gamma(P/F_y)
                =z_p-2\delta_p .
\]
In the last equality the sum of orders of $F_y$ is
$2\delta_p+\sum(m_\gamma-1)$ by the same discriminant calculation,
whereas $P=(dx/dt)v_\gamma$ along each branch.
Using $\mu_p=2\delta_p-b+1$ for the Milnor number gives
$z_p=\ell_p+b-1+\mu_p-\tau_p$. At a weighted homogeneous point
Euler's identity gives $\mu_p=\tau_p$. Both numbers vanish at a smooth point.

Write $\ell=\operatorname{length}(Z\cap\overline C)$ and let $s_f$
denote the sum of $b-1$ over all affine singular points. The divisor
of $\omega$ has degree $2g-2$. Whenever all affine singularities satisfy $\mu_p=\tau_p$,
the order counts, with $\lambda_j=1/\sigma_j$ at a multiple direction, give
\begin{align}
 n&=2g-2+\ell+r_\infty+s_f, \label{sgeo:timecount}\\
 \sum_{M_j\ge2}M_j(M_j-1)\lambda_j
        +\sum_{p\ \mathrm{affine}}\mu_p&=n(n-3)+\ell .
                                                        \label{sgeo:milnor}
\end{align}
The second equality follows by summing~\eqref{sgeo:discriminant} and
substituting in the plane genus formula
$2g=(n-1)(n-2)-2\sum\delta$.

At any affine singular point $p$ with $K(p)\ne0$, \eqref{eq:darboux}
puts $F$ in its Jacobian ideal. Saito's criterion~\cite{Saito} gives
a reduced weighted homogeneous equation $G$ of degree $w$ in analytic
coordinates of positive weights $a,b$. Multiplication of the equation
by a unit $v$ adds $Xv/v$ to the cofactor and $Xv(p)=0$.
Subtract from $X$
the weighted Euler field multiplied by the cofactor of $G$ divided
by $w$. The remainder annihilates $G$, so it is a holomorphic multiple
of $(G_y,-G_x)$ since $G_x,G_y$ are relatively prime. Its linear
part has trace zero. The trace of $DX(p)$ is invariant under the
coordinate change, giving
\begin{equation}\label{geo:singular-ratio}
                 0<D(p)/K(p)=(a+b)/w\le1 .
\end{equation}
Indeed, if a mixed monomial occurs then $w\ge a+b$. Otherwise
reducedness and singularity require pure powers in both variables
with exponents at least two, so $a,b\le w/2$.

\subsection{Why the disks are nested}
Suppose the disks are disjoint. Each line in Lemma~\ref{geo:disk}
uses both zeros of its normal velocity in the two closed disks,
so it can contain no further projective base point. In particular,
every affine equilibrium outside the disks has $K\ne0$ and lies on
$C$. A singular point there would lie on $D-\rho K=0$ with
$\rho=D(p)/K(p)\le1$ by \eqref{geo:singular-ratio}.
The same argument excludes an exterior real simple saddle: if smooth
on $C$, its normal eigenvalue is $K(p)$ and $D(p)/K(p)<1$.
Thus the only affine singularities of $C$ are ordinary double points at
interior equilibria that belong to the curve, and the field has no exterior simple saddle.

Let $j$ be the number of interior equilibria on the curve. Each
is an ordinary double point. Every exterior projective base point
lies off the cofactor line and its full local scheme belongs to
the curve, since $F^hK^h=0$ in the base algebra. The two interior
equilibria are simple. Hence $\ell=2+j$ and $\sum\mu_p=j$.
Putting $\lambda_j=1/\sigma_j$ at a multiple direction,
\eqref{sgeo:milnor} becomes
\begin{equation}\label{geo:disjointsum}
          \sum_{M_j\ge2}M_j(M_j-1)\lambda_j=(n-1)(n-2).
\end{equation}

Take the line joining the two interior equilibria as $y=0$. On that
line the field is a constant vector times a quadratic with the two
equilibria as roots. This vector is transverse to $y=0$, since
otherwise the line would be invariant. Choosing $x$ to annihilate
the vector gives
$P=y(ax+by+c)$. The determinant at an interior equilibrium of
abscissa $x_i$ is $-(ax_i+c)Q_x(x_i,0)>0$.
Since the two values of $Q_x$ have opposite signs, $a\ne0$ and the
root of $ax+c$ lies between the equilibria. Translate it to zero,
and reverse time if necessary to have $a>0$. Then $q=[x^2]Q(x,0)<0$,
$Q(0,0)>0$ and $b\ne0$ by absence of an invariant line. If the leading
coefficient of $R(x)=Q(x,-ax/b)$ were negative, its two roots would
have opposite signs. At either, the determinant $axR'(x)$ would be
negative. Thus $[x^2]R\ge0$.

Write $A=a+bs$ and let $h_*(A)$ be the monic cubic with roots
$A_j=a+bs_j$. Direct substitution gives
\[
 h_*(A)=-b^2h(s),\quad h_*(0)=-b^2[x^2]R\le0,\quad
 h_*(a)=-b^2q>0,\qquad
 \sigma_j=\frac{A_j(A_j-a)}{h_*'(A_j)} .
\]
For increasing roots the derivative signs are $+,-,+$. When
$h_*(0)<0$ the possible orders, using $0<a$, are
\[
 0<A_1<a<A_2<A_3,\quad
 0<A_1<A_2<A_3<a,\quad
 A_1<A_2<0<A_3<a.
\]
In each order two residues are negative. At equality translate the
three simple roots by a common sufficiently small amount to obtain
$h_*(0)<0$ and take the limit. At most one residue becomes zero.
The sum of the residues is one, by partial fractions of
$A(A-a)/h_*(A)$. The unique positive residue is therefore greater
than one. All multiple intersections occur at its direction, since
subtracting two sheet equations gives a positive first difference
$\lambda_j$. If its multiplicity is at most $n-1$, the left side of
\eqref{geo:disjointsum} is strictly smaller than the right side.

In the remaining case put the only point at infinity at $[0:1:0]$.
Then $F_n=x^n$, $P_2=x(Ax+By)$, $K_1=n(Ax+By)$. At least one
branch at infinity has a pole of $x$, since $x$ is nonconstant on
the compact normalization. For that branch set $w=1/y=t^e$,
$x/y\sim ct^j$, $0<j<e$. Substitution into the sheet equation gives
$e(B-[y^2]Q_2)=-j[y^2]Q_2$ with $[y^2]Q_2\ne0$. Hence $B\ne0$.
Shear $y$ and translate $x,y$ to obtain
$P=Bxy+h_0$, $K=nBy+k_0$. Here $h_0$ is nonzero since otherwise
$x=0$ would be invariant. Its constant normal velocity keeps each
closed disk on one side of the line. In each disk $W=F/x^n$
satisfies $XW=(k_0-nh_0/x)W$. If both constants vanish there is a
regular first integral near the oval. Otherwise the interior maximum
of $|W|$ makes both disks meet the same vertical line $x=nh_0/k_0$,
or gives an immediate contradiction when $k_0=0$.
A transverse nearby vertical line would have to contain two zeros
of its normal velocity, which is affine in $y$. This final contradiction
excludes disjoint disks.

\subsection{The pencil of lines for nested disks}
Write $U$ for the smaller disk and $O$ for its equilibrium.
The larger closed disk contains no other equilibrium. We record
two orbit averages in the closed annulus. Each carrier orbit has
zero mean of $D-K$, by the function $P/F_y$ above. There is also
an invariant probability measure, a convex combination of time
measures on periodic orbits, with zero mean of $K$. A periodic orbit
off $C$ suffices, by integrating $X\log|F|=K$. Otherwise only
finitely many carrier orbits occur. On each, $F$ is a transverse
coordinate and the linear return multiplier is $\exp(\oint K)$.
If all these integrals had the same strict sign, choose the time
orientation in which the orbits repel. A trajectory between two
consecutive orbits then has its positive limit set in the open
annulus. This set contains a periodic orbit by Poincar\'e--Bendixson,
since the annulus contains no equilibrium. Thus one mean vanishes,
or a convex combination of two normalized time measures has zero
mean because their means have opposite signs. We use the notation
\begin{equation}\label{geo:orbit-means}
       \langle K\rangle=0\quad\text{or}\quad
       \langle D-K\rangle=0
\end{equation}
with the corresponding choice of measure in each application.

One zero of a line's normal velocity in $\overline U$ leaves room
for an exterior zero. The following bound counts common zeros
of both field components with multiplicity.
\begin{proposition}\label{geo:pencil}
For $\ell=K$ and for $\ell=D-\rho K$ with $\rho\le1$, one has
$\operatorname{length}(Z\cap\{\ell^h=0\})\le1$.
\end{proposition}
\begin{proof}
A common divisor of degree two on the projective line would make the
two restricted quadratics proportional. Thus $Xx$ vanishes on the
line for some nonconstant real affine $x$. Its gradient is independent
of that of $\ell$, since otherwise $\ell=0$ would be invariant. In
coordinates $x,y=\ell$ write
\[
             \dot x=y(H(x)+by),\qquad H(x)=ax+c .
\]
If $H=0$ identically, $x$ is monotone or constant, precluding periodic
ovals. If $ab\ne0$, differentiation gives
\[
 \frac{d}{dt}\left(H(x(t))e^{-a\int_0^t y\,ds}\right)
       =ab\,y(t)^2 e^{-a\int_0^t y\,ds}.
\]
A periodic solution starting at $H=0$ contradicts this formula after
one turn. Thus the outer oval misses the line $H=0$, and so does
its disk. When $a=0$, $H$ is already a nonzero constant. When $b=0$,
a nonconstant $H$ would give an invariant line $H=0$. In every
case $H$ is nonzero throughout the larger closed disk. Put
$W(x)=\exp(-\int^x d\xi/H(\xi))$.

For $y=K$, one has $X(WF)=-by^2WF/H$. If $b=0$ this gives a regular
first integral near the boundary. Otherwise $(WF)^2$ has a positive
interior maximum between the two cycles. Follow its orbit in the
direction in which the square increases. The orbit stays at the
maximum, so $y=0$ and $\dot x=0$ there, giving an equilibrium in the
annulus.

For $y=D-\rho K$, take the annulus between the isolated boundary and
the next oval of $C$ towards the other boundary. Such a choice is
possible because every real component there is compact, regular and
periodic, and a real algebraic curve has finitely many components.
They all enclose $O$. In the open annulus
\[
    \divergence(W|F|^{-\rho}X)=-\frac bH y^2 W|F|^{-\rho}.
\]
Cut the annulus at $|F|=\epsilon$ near each boundary. The total boundary
flux is $O(\epsilon^{1-\rho})$. Indeed its density, up to orientation, is
$\epsilon^{1-\rho}WK/|\nabla F|$, and the regular ovals have collars
with bounded level lengths and $|\nabla F|$ bounded below.
If $b\ne0$, the divergence has fixed sign and its integral is bounded
away from zero on a fixed interior open set. For $\rho<1$ this
contradicts the vanishing flux. For $\rho=1$ choose a boundary subarc
where $|y|$ is bounded below. With $r=|F|$ as a transverse coordinate
in its collar the absolute integral grows at least as
$\int_\epsilon^{r_0} dr/r$, whereas the flux stays bounded.

If $b=0$, then $H=c\ne0$. For $\rho<1$ the invariant density again
gives the one-sided identity return. For $\rho=1$ we have
$Xx=c(D-K)$, while the rational function $u=P/F_y$ in these
coordinates satisfies $Xu=(D-K)u$ on $C$. Thus the rational
differential $du/u-dx/c$ annihilates $X$ and vanishes on the
normalization, since $X$ spans its tangent line at a general point.
The nonconstant function $x$ has a pole on the compact normalization. At such a point $dx$
has a pole of order at least two, while $du/u$ has at most a simple
pole. This contradiction proves the bound.
\end{proof}

\subsection{The trace at the common equilibrium}
\begin{proposition}\label{geo:strong}
The equilibrium $O$ is a strong focus. Every ordinary double point of
the affine curve is on the line $D-K=0$. In particular there is at
most one such point.
\end{proposition}
\begin{proof}
At an ordinary double point the two linear tangent factors have sum
of cofactors equal to the trace of the linearization. The pencil bound
therefore proves the second assertion. Suppose $D(O)=0$. In both
positions relative to $C$ we have $K(O)=0$ by~\eqref{geo:focusvalue}
and~\eqref{eq:darboux}. Thus $O$ uses the one unit of length allowed on
every line in Proposition~\ref{geo:pencil}.

At a common base point at infinity, $R(s_j)=0$.
Equation~\eqref{inf:affine} gives $D_1(1,s_j)=h'(s_j)$ and
$K_1(1,s_j)=M_jh'(s_j)$. At an empty direction $K_1=0$; at an occupied direction
$D_1/K_1=1/M_j\le1$. Either alternative would put another base point
on a line through $O$. All four units of base length are consequently
finite. Each of the three units apart from $O$ has $K\ne0$ and lies on
$C$. A singular point there would have $D/K\le1$ by
\eqref{geo:singular-ratio}, again placing a second base point on a
line through $O$. Hence these points are smooth on $C$.
At a smooth point the normal eigenvalue is $K$; the tangent eigenvalue
is $D-K$. Both are nonzero by the line bounds. Thus the three points
are simple. At a real one $D/K>1$, so its index is $+1$.

At a simple direction the compactified field has eigenvalues
$h'(s_j)$ and $-R(s_j)$, hence index $\operatorname{sgn}\sigma_j$.
Poincar\'e--Hopf on the sphere, counting both hemispheres and both
representatives of a direction, gives
\[
    \#\{\text{real finite equilibria}\}
               =1-\sum_j\operatorname{sgn}\sigma_j.
\]
With $p$ positive residues and no base point at infinity the right
side is $4-2p$. The sum $\sum\sigma_j=1$ gives $p\ge1$, and the
presence of $O$ gives $4-2p>0$. Thus $p=1$ and the positive residue
is greater than one. Let $M$ be the only
possible multiple intersection and let its first difference be
$\lambda=1/\sigma<1$. The three exterior equilibria are smooth on the curve. If $O$
also belongs to it, it adds one to both $\ell$ and $\sum\mu_p$.
Thus $\ell-\sum\mu_p=3$ in either case. By \eqref{sgeo:milnor},
\[
             M(M-1)\lambda=n(n-3)+3 .
\]
For $M<n$ the left side is strictly smaller than $(n-1)(n-2)$.
For $M=n$ the numerator $n(n-3)+3$ is congruent to $3$ modulo $n$
and to $1$ modulo $n-1$. The reduced denominator of $\lambda$ is
therefore $n(n-1)/\gcd(n,3)>n$ for $n\ge4$. A nonzero coefficient of the
first difference appears on at least one sheet of ramification
degree at most $M$. That degree must be a multiple of the
denominator. This contradiction proves $D(O)\ne0$.
\end{proof}

\subsection{Affine singularities and real components}\label{sgeo:local}\label{geo:degree}
At a singular point let $F_m$ be the
first homogeneous part of a local reduced equation and let $A$ be
the Jacobian of the field there. If $K=0$ at the point then
$(Az)\cdot\nabla F_m=0$. Suppose the trace of $A$ were nonzero.
For a double eigenvalue $\lambda$ the only eigenvalue of this operator
on forms of degree $m$ is $m\lambda$, which is nonzero. For distinct
nonzero eigenvalues $\lambda,\mu$, any kernel is spanned by a single
monomial $x^iy^{m-i}$ with $i\lambda+(m-i)\mu=0$, hence
$0<i<m$ and $\lambda/\mu$ is negative rational. In each tangent
direction the sheet comparison of Section~\ref{sec:geometry} forbids
two sheets, since their first positive exponent would be a negative
eigenvalue ratio. The point is an ordinary double point and $K=D$,
a contradiction. If the eigenvalues are zero and $\lambda\ne0$,
the tangent cone is a power of the coordinate for the zero eigenvalue.
Its zero line is the nonzero eigendirection, and two distinct sheets
there would have first difference of order $0/\lambda$. Thus this
case gives only one smooth branch. In all cases $K=0$ at a singular
point implies $D=0$.

These arguments give two further counting rules used below. A line
through $O$ has at least four distinct intersections with the two ovals,
and if $O$ lies on $C$ it uses at least two more units of intersection
at $O$. There is no point of $Z$ with both $K^h=D^h=0$: it would lie
on the same pencil member as $O$, and $D(O)\ne0$. In particular a
nonreal affine singular point of $C$ is impossible. Indeed for $K=0$
the preceding calculation gives
$D=0$. For $K\ne0$ the point and its conjugate lie on the same real
member of the pencil, contrary to Proposition~\ref{geo:pencil}.
The reality of every finite \emph{equilibrium} requires an additional
argument, since there can be smooth points of $C$ at equilibria.
After Proposition~\ref{geo:strong}, every affine singular point has
nonzero cofactor. This includes the common equilibrium when it lies
on the curve. The local weights obtained from the Darboux equation
therefore apply. For unequal relatively prime weights $a<b$, factoring
a reduced weighted homogeneous equation over $\C$ gives, up to a unit,
\begin{equation}\label{sgeo:germ}
          x^A y^B\prod_{\ell=1}^k(y^a-c_\ell x^b),
 \qquad A,B\in\{0,1\},\qquad c_\ell\ne0
 \text{ distinct}.
\end{equation}
Indeed the exponent differences between monomials are integer multiples
of $(b,-a)$, so removal of the axis factors leaves a homogeneous binary
form in $x^b,y^a$. On subtracting a multiple of the Euler field, the
Hamiltonian summand has zero linear part if the multiplicity is at least
three, and adds only a triangular off-diagonal entry for a double
tangent. The eigenvalues are in ratio $b/a$ at a nonordinary point.
Here and below an ordinary double point has two distinct complex tangents.
Equal weights and at least three tangents force a scalar linearization
with nonzero eigenvalue. Through a real scalar point any real direction
of the quadratic part gives an invariant affine line, by restricting
the normal velocity to that line. Thus every
nonordinary affine singularity is a simple real equilibrium outside the
outer disk with distinct real eigenvalues of the same sign. For smooth
points on a saddle the normal eigenvalue is the cofactor and the tangent
eigenvalue is the divergence minus the cofactor. Both a smooth
separatrix and the union of both separatrices are possible locally.

Let $g$ be the geometric genus of the projective normalization and let
$r_\infty$ count its points over the line at infinity, including nonreal
points. Each regular periodic oval lifts to a whole component of the real
normalization: its image is both open and closed in a one-dimensional
manifold. Thus Harnack's inequality gives $g\ge1$. In odd degree
the line at infinity has a real preimage, since its nonreal preimages
occur in conjugate pairs with equal multiplicity. This gives a third
real component and hence $g\ge2$.

All affine singularities now have $\mu_p=\tau_p$, so
\eqref{sgeo:timecount} applies. Moreover $3\le\ell\le4$ for nested disks:
in the base algebra $F^hK^h=0$, so off the cofactor line the entire
local scheme is contained in $\overline C$; on that line the total defect
has length at most one. More precisely, the ideal generated by $F^h$
in the length-four algebra is a quotient of the algebra modulo $K^h$,
locally in a trivialization, and has length $4-\ell$.
In particular
\begin{equation}\label{geo:degreecount}
 2g+r_\infty=n+2-\ell-s_f\le n-1.
\end{equation}

\begin{lemma}\label{slow:inputs}\label{slow:elliptic}
Under the two-cycle hypothesis, $n\ge6$. At any multiple direction
an integral first exponent of separation is at least four.
\end{lemma}
\begin{proof}
For $n\le4$, \eqref{geo:degreecount} forces $g=1$ and $r_\infty\le1$.
But the two ovals exhaust the real normalization in genus one, so
the places at infinity occur in conjugate pairs. For $n=5$ odd degree
gives $g\ge2$ and $2g+r_\infty\ge5$. Thus $n\ge6$.
At an end of mass $M$ and first exponent $i/e$ in lowest terms,
Lemma~\ref{inf:sheets} gives $M=ke+\eta$ and $k+\eta$ places,
with $\eta=0,1$ and $\eta=0$ if $e=1$.
Let $l$ be an integral first exponent.

For $l=1$ take the horizontal direction and center the focus at zero.
Here $[x^2]Q=[xy]Q=0$. On a sheet $y=c+O(1/x)$ we have
$P\,dy/dx=O(1)$, forcing $Q_x(0,0)=0$, impossible at a focus. For $l=2,3$ translate by the common horizontal
asymptote and scale time. The equations take the form
\[
 P=x^2+Bxy+ux+R(y),\qquad Q=(1-l)xy+qy^2+dy+h .
\]
Indeed the common constant term of $y$ removes the pure linear term
in $x$ in $Q$. Substituting $y=a_1/x+a_2/x^2+\cdots$ first gives
$(l-2)a_1=h$. For $l=2$, $y=0$ is invariant. For $l=3$, comparison
at $1/x$ gives $(u+d)h=0$. If $h\ne0$, an orbit stays in one of
the half-planes of $y=0$ and the divergence is $(B+2q)y$. This
excludes a periodic orbit by the divergence theorem if $B+2q\ne0$.
Otherwise the field is Hamiltonian and a regular periodic level belongs to a period annulus. Hence $l\ge4$.
\end{proof}

\section{The reduction at infinity}\label{sec:infinity}\label{sinf:all}

Lemma~\ref{inf:sheets} limits a zero residue to one sheet. A negative residue has a geometric interpretation. Multiplying
the field in this chart by $z$ gives normal and tangential eigenvalues
$-R(s_i)$ and $h'(s_i)$ along $z=0$. Opposite signs make this a saddle.
Its second separatrix is transverse to the line at infinity. A reduced
carrier can therefore miss this point or pass through it once. The main
issue is to prove that at least one direction is of this kind.

\begin{proposition}\label{inf:negative}
Under the two-cycle hypothesis, at least one of the three residues is
strictly negative.
\end{proposition}

The residue sum is one by \eqref{inf:sums}. If no residue is
negative, either one of the directions has zero residue or all three
are positive. The time and polar identities \eqref{sgeo:timecount}
and \eqref{sgeo:milnor} apply also to an occupied zero direction.

\subsection{The boundary of the nonnegative region}

If two residues are zero, the third is one and its intersection number
is at least $n-2$. Lemma~\ref{inf:sheets} gives plane multiplicity
$M_i$ there. The line through this point and the focus meets both ovals
in at least four further points, contrary to B\'ezout. With just one
zero residue the other two are strictly between zero and one. At their
multiple directions the common prefix has integer exponents and the
first separating exponent is greater than one. Thus their plane
multiplicities are again their intersection numbers. In particular
each is at most $n-4$. Both are multiple.

Here the nonzero directions have positive sphere index. At the zero
direction the nonzero tangential eigenvalue bounds the absolute local
index by one. The sphere index formula gives finite index sum at most
zero in the affine plane. There are at most three units of affine base
length. Once the focus has used one unit, a negative total index is
required from the remainder. A rank-zero point costs at least four
units and a rank-one point of length two has index zero, as one sees
by eliminating its regular component. Hence the other finite points
are simple saddles. At a saddle the carrier has at most two smooth
transverse branches. On each, the time form has a simple pole.

If the zero direction were empty, combining the degree $2g-2$ of the
time divisor with the plane genus formula and \eqref{sgeo:discriminant} would give
\[
 T:=\sum_{M_i\ge2}M_i(M_i-1)/\sigma_i\le n(n-3)+3 .
\]
Indeed, a smooth saddle contributes one to the difference $T-n(n-3)$,
and a node, including a focus on the curve, contributes two time poles
and twice its $\delta$ invariant, which cancel. But if the two positive
intersection numbers are $a,b$, with $a+b=n$, Cauchy's inequality gives
\[
 T\ge\big(\sqrt{a(a-1)}+\sqrt{b(b-1)}\big)^2
      >(n-6/5)^2>n(n-3)+3 .
\]
We used $\sqrt{m(m-1)}>m-3/5$ for integers $m\ge2$.

The zero direction is therefore occupied once. Equation~\eqref{inf:affine}
puts this base point on $(D-K)^h=0$. The length bound on that line
excludes both a focus on the curve and any finite double point. The line
$K=0$ already contains the focus. At every other point of the base
scheme $K^h$ is a unit, and the homogenized invariance equation puts
$F^h$ in the base ideal there. Its total length away from the focus is
three. The finite points counted in this length are smooth saddles and
the remaining length is precisely the time correction at infinity
computed above. We obtain
\begin{equation}\label{inf:zero-energy}
          a+b=n-1,\qquad T=n(n-3)+3 .
\end{equation}
In particular $a,b\ge3$. Both positive residues are rational by
Lemma~\ref{inf:sheets}. Write them as $q/(p+q),p/(p+q)$ with coprime
positive integers $p,q$. Substituting in \eqref{inf:zero-energy} gives
\begin{equation}\label{inf:zero-squares}
 (pa-qb)^2=p^2a+q^2b+pq,\qquad
 (pa-qb)(pa-qb-p+q)=pqn .
\end{equation}
Equality $p=q=1$ is impossible modulo two in the first identity.

At this point the numerical restrictions alone allow many rows. The
cofactor equation provides the additional condition that rules them out.
Take the two positive directions for axes. The two quadratic parts
have a common linear factor at the zero direction. After axis scalings,
translation and a constant change of time, the exact affine equations
are
\begin{align}
 Xx&=x(H+pz)+c, & Xy&=y(H-qz)+d,\notag\\
 z&=x+y-L, & Xz&=z(H+px-qy)+c_3,\qquad c_3=c+d+HL .
 \label{inf:zero-model}
\end{align}
Indeed their quadratic parts are $px(x+y),-qy(x+y)$. Translations first
remove the linear terms in $y$ from $Xx$ and in $x$ from $Xy$. The
remaining linear coefficients uniquely determine $H,L$. Neither $c$
nor $d$ is zero, by the invariant-line exclusion. The axes, having
constant nonzero normal speed, miss the closed periodic disk.

Put $M=pa-qb$ and $m=M-p+q$. Interchanging axes makes $M,m>0$.
Let $(x_0,y_0)$ be the focus. The product of the
off-diagonal entries of its linearization is $-pq x_0 y_0<0$. Simultaneously
reversing the two axes and time if necessary, take $x_0,y_0>0$. Set
$U=px_0$, $V=qy_0$ and $d_0=L-x_0-y_0$. The discriminant condition is
\[
 [U+V-(p+q)d_0]^2<4UV .
\]
In particular $d_0>0$. A further common scaling of coordinates and time
makes $d_0=1$. The same strict inequality then gives
$U+V>(p+q)/2$, since $2\sqrt{UV}\le U+V$. At the focus,
\begin{equation}\label{sinf:zero-constants}
 c=x_0(p-H),\qquad d=-y_0(q+H),\qquad c_3=H+U-V .
\end{equation}

The first two homogeneous carrier equations in triangle coordinates
relate the three constants in the translated-line equations.
\begin{lemma}\label{sinf:zero}\label{sinf:drift-lemma}
Let $z_i$ be affine coordinates of a triangle, $\sum z_i=1$, and
suppose $Xz_i=z_i(\alpha+w_i)+d_i$ with constant $\alpha,d_i$,
$w=z\times\sigma$, $\sum\sigma_i=1$ and $0\le\sigma_i<1$.
If an invariant $F$ has the same leading part as $B=\prod z_i^{M_i}$, then
$K=\sum M_i(\alpha+w_i)$. A half residue requires $M_i d_i=0$.
In the absence of half residues,
\begin{equation}\label{sinf:drift}
                 \sum_i M_i d_i/(1-2\sigma_i)=0 .
\end{equation}
\end{lemma}
\begin{proof}
Put $S=\sum z_i$ in homogeneous coordinates. On $S=0$ the derivation
is $X_0z_i=z_iw_i$. Expand $F/B$ at this line. For its homogeneous
correction of degree $-j$, a pole of order $b$ at $z_i=0$ has
leading multiplier $j\sigma_i-b$: at the cyclic point
$e_i=(0,1,-1)$ the three values of $w$ are
$(1-\sigma_i,-\sigma_i,-\sigma_i)$. The first correction has
constant forcing $K-\sum M_i(\alpha+w_i)$ by leading-degree
comparison. It has no poles and so vanishes. The second correction
has forcing $-\sum M_i d_i/z_i$, whence its poles are at most simple.
It is $V/G$ on $S=0$, with $V$ linear and $G=z_1z_2z_3$. Thus
\[
 X_0 V-V\sum w_i=-\sum_i M_i d_i z_jz_k
       \qquad ((i,j,k)\text{ cyclic}).
\]
Evaluation at $e_i$ gives $(1-2\sigma_i)V(e_i)=-M_i d_i$.
The three evaluations sum to zero.
\end{proof}

Here $L=x_0+y_0+1>0$. Take
$(z_1,z_2,z_3)=(x,y,-z)/L$, $\sigma=(q,p,0)/(p+q)$ and
divide the field by $(p+q)L$. In the lemma
$\alpha=H/[(p+q)L]$, $(d_i)=(c,d,-c_3)/[(p+q)L^2]$ and
$(M_i)=(a,b,1)$. Returning to the original time gives
\begin{align}
 K&=nH+Mz+px-qy,& D-K&=(2-n)H-mz,\notag\\
 (p+q)(ac-bd)&=(p-q)c_3 .\label{inf:zero-test}
\end{align}

On a carrier orbit, \eqref{geo:orbit-means} gives
$\langle z\rangle=-(n-2)H/m$. Since $X\log x=H+pz+c/x$ and $x>0$ on the disk, we obtain
\[
 x_0\langle1/x\rangle=
 \left(\frac{p(n-2)}m-1\right)\frac{H}{p-H}.
\]
Since $a,b\ge3$ we have $n=a+b+1\ge7$. By
\eqref{inf:zero-squares}, $M/q>\sqrt b$ and
$p(n-2)/m=(M/q)(1-2/n)>1$. The positive average therefore forces
$0<H<p$, $c>0$ and $d<0$. For $p<q$ the right side of
\eqref{inf:zero-test} is $(q-p)(V-U-H)<(q-p)V$, whereas the left
side exceeds $(p+q)bV$. For $p>q$ the same equation requires
$c_3>0$. Now $K(O)=0$ yields $c_3=M-(n-1)H$. The first square
identity gives $M^2<p^2n$, so
\[
 H<\frac M{n-1}<\frac{p\sqrt n}{n-1}
          \le \frac{p\sqrt7}{6}<\frac{4p}{9}.
\]
Consequently $ac>3U/2$ and $-bd>3V$. The focus discriminant and
Cauchy's inequality give
\[
 U/2+4V\ \ge\ 4(\sqrt U+\sqrt V)^2/9\ >\ 4(p+q)/9\ >H.
\]
It follows that $ac-bd>H+U-V=c_3$, contrary to
$(p+q)(ac-bd)=(p-q)c_3$. 

\subsection{Three positive residues}\label{inf:positive-projection}

Suppose that all three residues are positive. We project the two ovals
onto an axis and use the saddle beyond the right endpoint of their
projection. The return comparison needed here is
Corollary~\ref{ret:saddle-weight}. Its proof in the first two
subsections of Section~\ref{sec:returns} uses the common strong focus
and the orbit means of Section~\ref{sec:geometry}.

Take two directions at infinity for the coordinate axes. Their radial
coefficients are nonzero. Separate scalings of the axes put the
quadratic part in the form $(x(x+By),y(Cx+y))$. The residue formula
\eqref{inf:data} at $x=0$ and $y=0$ gives
\[
 B=1-1/\sigma_1<0,\qquad C=1-1/\sigma_2<0,\qquad
 \Delta=1-BC=-\frac{\sigma_3}{\sigma_1\sigma_2}<0 .
\]
Translations now remove the linear $y$ term in $P$ and the linear
$x$ term in $Q$, giving
\[
 P=A(x)+Bxy,\qquad A(x)=x^2+u x+p,\qquad
 Q=y(Cx+y+z)+q .
\]
Here $p\ne0$, since otherwise $x=0$ is invariant. The constant normal
speed on $x=0$ keeps the closed periodic disk on one side of that line. A common scaling
of both coordinates and a constant change of time put the focus at
abscissa $1$ with the same quadratic part. The outer closed disk thus
lies in $x>0$.

At any equilibrium $y=Y(x)=-A(x)/(Bx)$. The abscissae are exactly
the roots of the quartic
\[
 H(x)=(Bx)^2Q(x,Y(x))=A(x)^2-Bx(Cx+z)A(x)+B^2q x^2 .
\]
It has leading coefficient $\Delta<0$ and constant term $p^2>0$.
At a root $r$, differentiation on $P=0$ gives
$H'(r)=-Br\det DX(r,Y(r))$. In particular $H'(1)>0$ at the focus.
Thus $H$ is negative just to the left of $1$, positive just to its right,
and negative at both ends of the real axis. There is a root in each
of $(-\infty,0)$, $(0,1)$ and $(1,\infty)$.
Together with $1$ these exhaust the quartic and all are simple. Write
them in the order
\[
                         -s<0<v<1<w,\qquad s>0 .
\]
In particular $H'(w)<0$, so the point $S=(w,Y(w))$ is a saddle.
On either line $x=v,w$ the only zero of the normal speed is its
equilibrium. Each is exterior to the outer closed disk. By
Lemma~\ref{geo:disk} these lines miss its interior, and contact with
its boundary would also require zero normal speed. The projection of
the closed disk lies strictly inside $(v,w)$.

We give the force and the weight in the original time. Put
$U(1)=0$, $U'=x^{-1-1/B}$ and $V=U'P$. Differentiating gives
$\dot U=V$, $\dot V=f(U)V-g(U)$, with
\[
              f(U)=D(x,Y(x)),\qquad
              g(U)=-x^{-2-1/B}H(x)/B .
\]
In particular $g'(0)=\det DX(O)>0$ (derivative in $U$), and $Ug(U)>0$
away from the focus abscissa on $(v,w)$. The change of coordinates is
regular there because $U'>0$ and $Bx\ne0$. Multiplying $F$ by
$x^{-K_y/B}$ gives cofactor $k(U)=K(x,Y(x))$, as follows from
$X\log x=B(y-Y(x))$.

Choose an affine test $h$ vanishing at $S$. At a smooth point of the
carrier the normal and tangential eigenvalues are $K(S)$ and
$(D-K)(S)$. Their opposite signs give $h=D-\rho K$ with
$\rho=D(S)/K(S)<1$. If both separatrices belong to the carrier, take
$h=D-K$. If the carrier misses $S$, take $h=K$. These exhaust the
possibilities at a simple saddle by the local sheet comparison.
In every case $h$ is nonconstant by Lemma~\ref{geo:disk}. The
corresponding return test is $\widetilde h(U)=h(x,Y(x))$, hence
$k$ or $f-\rho k$. The polynomial $x h(x,Y(x))$ has degree at most two
and vanishes at $w$. It is nonzero, since the term $-p/(Bx)$ in $Y(x)$
prevents an affine line from containing its graph. Cancelling $x-w$
in $\widetilde h/g$ therefore gives
\[
 \frac{\widetilde h}{g}
   = W(x)\frac{\alpha x+\beta}{x-1},\qquad
 W(x)=\frac{x^{1+1/B}}{(x+s)(x-v)},\qquad
 (\alpha,\beta)\ne(0,0).
\]
On the full interval $(v,w)$, which contains the projection of the
closed disk and a collar of that projection, $W>0$ and
\[
 \frac{xW'(x)}{W(x)}
     =1+\frac1B-\frac{x}{x+s}-\frac{x}{x-v}
     <\frac1B<0 .
\]
At the focus $f(0)=D(O)\ne0$ and $k(0)$ is zero off the curve
and $D(O)$ on it. If $S$ is missed, it already lies on $K=0$, so
the pencil bound puts the focus on the curve. If $S$ has both branches,
the same bound on $D-K=0$ puts the focus off the curve. Thus in
both cases the test at the focus equals $D(O)$. At a smooth saddle
the test at the focus equals $D(O)$ or $(1-\rho)D(O)$ according
as the focus is off or on the curve, and $1-\rho>0$.
Corollary~\ref{ret:saddle-weight} now excludes the two carrier
cycles. This completes the proof of Proposition~\ref{inf:negative}.

\begin{proposition}\label{inf:partition}
Let $J$ be the number of directions with $M_i\ge2$. Up to reordering,
the only remaining possibilities are
\[
\begin{array}{c|c|l}
 J & (M_1,M_2,M_3) & \text{other occupied directions}\\ \hline
 1 &(n,0,0) & \text{none}\\
 1 &(n-1,1,0) & \text{one transverse branch}\\
 1 &(n-2,1,1) & \text{two transverse branches}\\
 2 &(a,b,0) & \text{none},\quad a,b\ge2\\
 2 &(a,b,1) & \text{one transverse branch},\quad a,b\ge2
\end{array}
\]
In the last two cases the third direction has negative residue.
\end{proposition}
\begin{proof}
Every negative direction contributes zero or one by Lemma~\ref{inf:sheets}.
Thus at most two directions are multiple. If none were multiple,
\eqref{inf:sums} would give $n\le3$. The possible contributions of
the remaining directions are independently zero or one. Their sum
determines the entries in the displayed list.
\end{proof}

\subsection{Finite equilibria in the five partitions}\label{inf:finite-inputs}
With only one multiple direction a nonordinary affine singularity is
necessary at every degree. Indeed its intersection number $M$ is at
least $n-2$. The focus chord leaves at most $n-4$ at this direction.
If the exponent $\alpha$ were at least one, all $M$ sheets would
contribute to the multiplicity. Hence $\alpha<1$, and their combined
multiplicity is at least $M\alpha$. If every affine singularity were
ordinary, the polar identity \eqref{sgeo:milnor} would give
\[
 n(n-3)+\ell-J_0=M(M-1)\alpha\le (n-1)(n-4),
\]
where $J_0\le1$ counts affine ordinary nodes and $\ell\ge3$.
The left side exceeds the right side by at least $2n-2$.

The pencil already excludes nonreal singular points of the carrier;
a smooth point can still be an equilibrium. Suppose there is a pair $z,\bar z$. Both are simple, since together
with the focus $O$ they would otherwise use at least five units of the
intersection of the field components. No line contains all three:
it would be a common factor of the two quadratics. Conjugation
preserves the remaining unit of intersection, which therefore gives
a simple real point, finite or infinite. The focus is simple since
its eigenvalues are nonreal. Proposition~\ref{geo:pencil} implies
that $K(z)\ne0$, since its zero line would contain the whole pair.
Thus $z,\bar z$ belong to $C$ and are smooth there by the exclusion
of nonreal curve singularities above. In local coordinates along and
across $C$, the normal eigenvalue at a smooth equilibrium $Z$ is
$K(Z)$. With $T=D-K$ we have
\begin{equation}\label{geo:smoothpair}
              K(Z)T(Z)=\det DX(Z)\qquad (Z=z,\bar z).
\end{equation}

We shall use this necessary condition in each partition before
ordering the exterior equilibria. At one multiple direction the
fourth point is a node by the polar bound; at two it is a saddle
by the index formula. Write $I=1$ for a focus on the curve and
$I=0$ otherwise, and $\mu_{\rm aff}$ for the sum of the affine
Milnor numbers in \eqref{sgeo:milnor}.

\section{Comparison of return maps}\label{sec:returns}

Between the two carrier ovals there may be closed
orbits disjoint from the curve. We use the time of \eqref{eq:field}
to distinguish their multipliers.

\begin{lemma}\label{ret:multipliers}
Let $\Pi$ be the return to a local transversal at a periodic orbit
$\Gamma$. For the reduced carrier $F=0$ one has
\begin{equation}\label{ret:period}
 \log\Pi'=\oint_\Gamma D\,dt,\qquad
 \oint_\Gamma K\,dt=
 \begin{cases}
 \log\Pi',&\Gamma\subset C,\\
 0,&\Gamma\cap C=\varnothing .
 \end{cases}
\end{equation}
\end{lemma}
\begin{proof}
The velocity solves the variational equation with multiplier
one. Its period determinant is $\exp(\oint D\,dt)$, hence gives the
transverse multiplier. On $C$, $F=s$ is a transverse coordinate
and the exact return is $s\exp(\int K\,dt)$. Off $C$, integrate
$d\log|F|=K\,dt$ around the orbit.

\end{proof}

\subsection{The two excursions of a return}
We first recover the restoring force on the entire disk.

Suppose in a vertical strip containing the disk that
\[
  \dot x=p(x)+h(x)y,\qquad
  \dot y=a(x)y^2+b(x)y+c(x),\qquad h(x)\ne0 .
\]
Let $u=\dot x$. Differentiating the original equation and eliminating
$y=(u-p)/h$ gives
\[
 \dot u=\frac{h'+a}{h}u^2+
  \left(p'+b-\frac{p(h'+2a)}{h}\right)u+
  \frac{ap^2}{h}-bp+hc.
\]
Choose $U''/U'=-(h'+a)/h$ with $U'>0$, $U(x_O)=0$,
and set $v=U'u$. The quadratic term cancels; the damping $f$
is the displayed coefficient of $u$ and
$g=-U'(ap^2/h-bp+hc)$. Thus $g=0$ locates the actual equilibria
on $y=-p/h$. The coordinate Jacobian $(U')^2 h$ and the multiplier
$\exp(-\int^x k_1/h)$ of $F$, for an original cofactor $k_0(x)+k_1(x)y$,
are units depending only on $x$. The new divergence and cofactor
differ from the old ones by their logarithmic derivatives; the
new cofactor is $k=k_0-k_1p/h$. These corrections integrate to
zero even on an open return with endpoints above $x_O$. We obtain

\begin{equation}\label{ret:well}
 \dot U=v,\qquad \dot v=f(U)v-g(U),\qquad X\Psi=k(U)\Psi .
\end{equation}
Here $\Psi$ is reduced up to a unit. On the projected
interval $I$ of the disk and a small collar we require $g(0)=0$,
$Ug(U)>0$ for $U\ne0$ and $(0,0)$ as unique interior equilibrium.
The following sections check the projection before applying the
comparison. At $U=0$ a periodic orbit crosses each velocity ray
once: the crossings on a ray have the same orientation and signed
count equal to the winding number. At $v=0$ the sign of
$\dot v=-g$ fixes the direction of turning, allowing just one
turn per excursion. For nearby initial upper velocities $z>0$,
transversality defines the next lower and upper crossings $s(z)<0$
and $P_*(z)>0$. The flow determinant gives $s'<0<P_*'$.

Take the primitive $\Phi'=f$, $\Phi(0)=0$. The derivative of
$v-\Phi(U)$ is $-g(U)$. Thus the masses of $|g|\,dt$ on the right
and left arcs are respectively
\[
             M_R=z-s(z),\qquad M_L=P_*(z)-s(z).
\]
Normalize each measure by its mass. A test function $\xi(U)$ gives
two means $A,B$, the expectations of $\xi/g$ against these measures
on the right and left, respectively. For $T=A-B$ one obtains even
on an open return segment
\begin{equation}\label{ret:segment}
       \int \xi\,dt=M_R T-(P_*(z)-z)B .
\end{equation}
The means are smooth functions of $z$. Their numerators are $\int\xi\,dt$
on the right and $-\int\xi\,dt$ on the left, both integrals over finite
smooth families of arcs. This justifies the use of a kernel $\xi/g$
with a simple pole at the center of the well.

\begin{lemma}\label{ret:halves}\label{ret:endpoints}
On either excursion let $d=|U|$ and put $H_R(d)=(\xi/g)(d)$,
$H_L(d)=-(\xi/g)(-d)$. Suppose each $H_i$ is nondecreasing,
with strict increase on a subinterval of at least one half of
each orbit's projection. Then $T_{\rm out}>T_{\rm in}$ on nested
periodic orbits and $T'(z)>0$ at a periodic orbit.

More generally, for a pair of excursions it suffices that on each
side $H_i$ be at most its inner turning value on the common interval
and at least that value on the additional outer interval. Require
strict inequality on a compact subinterval of the common interior
on at least one side. For the derivative impose these conditions on nearby outer excursions,
or on nearby inner excursions with a uniform strict gap on a fixed
compact subinterval. Reversing the
inequalities reverses both conclusions.
\end{lemma}
\begin{proof}
Over their common projection the arcs have velocities $v_+>0>v_-$.
By uniqueness and the order of the adjacent crossings, both absolute
velocities are larger on the outer excursion. For nearby excursions
their variations are strict: $\partial_U(\partial_zv)=g\partial_zv/v^2$
preserves the sign at the adjacent crossing. Both $M_R'$ and $M_L'$
are positive. The density of the normalized measure is
\[
       \frac{|g|}{M_i}\left(\frac1{v_+}+\frac1{|v_-|}\right).
\]
Subtract the inner turning value from $H_i$. The resulting function
is nonpositive where the density decreases, and nonnegative on the
new tail. Its expectation therefore increases. On the compact interval
of strict inequality the density loss is at least
$1-M_{i,\rm in}/M_{i,\rm out}$ times the inner density. This gives
strict increase for separated orbits and, since $M_i'>0$, a strictly
positive lower bound for the difference quotient at a fixed orbit,
also when it is approached from inside. In the monotone case continuity
of the turning value gives the uniform gap on a smaller compact
subinterval.
The two expectations add to $T$ and are differentiable by their
half-arc time integrals. Monotonicity implies the stated endpoint
conditions.
\end{proof}

\begin{figure}[htbp]
\centering
\begin{tikzpicture}
\begin{axis}[name=orbits,width=5.45cm,height=4.65cm,axis equal image,
 xmin=-1.7,xmax=1.7,ymin=-1.65,ymax=1.65,axis lines=middle,
 xlabel={$U$},ylabel={$v$},xtick=\empty,ytick=\empty,
 label style={font=\small},clip=false]
\addplot[black,thick,domain=0:360,samples=141,variable=\t] ({1.4*sin(\t)},{1.4*cos(\t)});
\addplot[black,dashed,domain=0:360,samples=141,variable=\t] ({.8*sin(\t)},{.8*cos(\t)});
\draw[->,thick] (axis cs:0,0)--(axis cs:0,1.58);
\end{axis}
\begin{axis}[at={(orbits.east)},anchor=west,xshift=1cm,
 width=6.15cm,height=4.65cm,xmin=0,xmax=1.60,ymin=0,ymax=1.10,
 axis lines=left,xlabel={$d$},ylabel={$C_z(d)$},xtick={.8,1.4},
 ytick={0,.5,1},tick label style={font=\small},label style={font=\small},
 ylabel style={rotate=-90}]
\addplot[black,dashed,domain=0:.8,samples=100] {1-sqrt(max(0,1-(x/.8)^2))};
\addplot[black,dashed,domain=.8:1.58] {1};
\addplot[black,thick,domain=0:1.4,samples=120] {1-sqrt(max(0,1-(x/1.4)^2))};
\addplot[black,thick,domain=1.4:1.58] {1};
\end{axis}
\end{tikzpicture}
\caption{Two returns of the linear oscillator, from $z=0.8$ (dashed)
and $z=1.4$ (solid). The right-hand plot gives the normalized mass
between the section and a distance $d$ on either excursion.}
\label{fig:half-mass}
\end{figure}
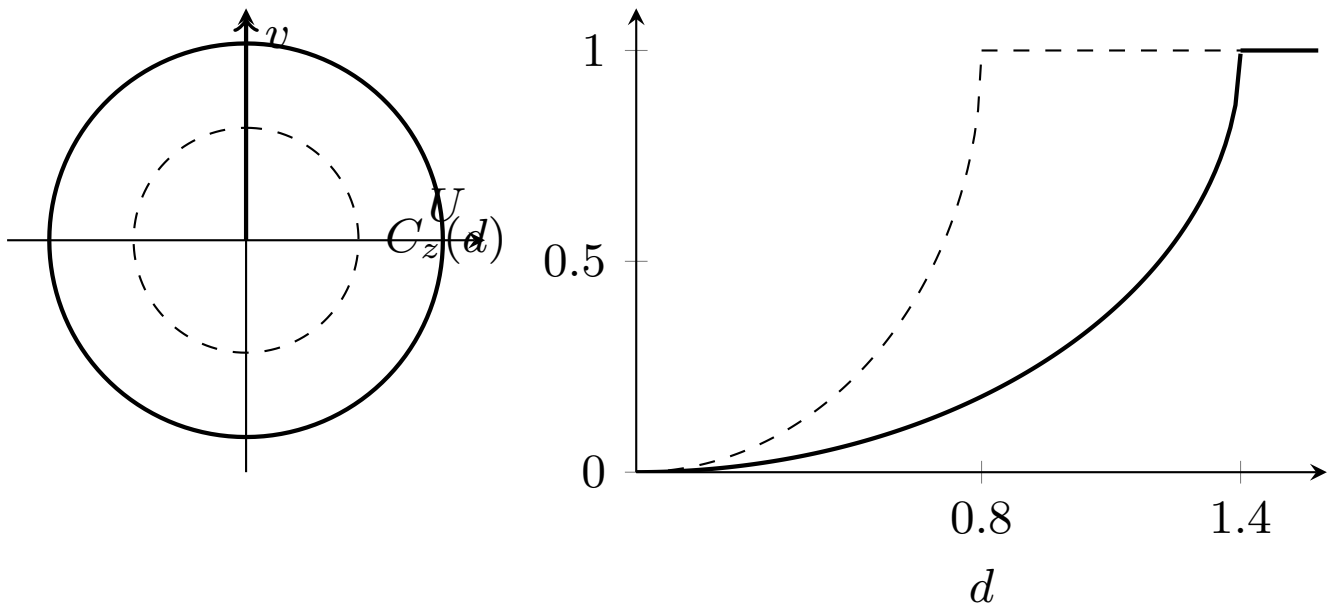

For the harmonic oscillator $f=0$, $g=U$, one has
$v=\pm\sqrt{z^2-U^2}$, $M_i=2z$, and
the normalized mass up to distance $d$ is $C_z(d)=1-\sqrt{1-d^2/z^2}$ for $0\le d\le z$, then $C_z=1$.
Figure~\ref{fig:half-mass} shows the decrease at a fixed distance.
For $\xi=U^2$ the two means are $\pi z/4,-\pi z/4$, giving
$M_RT=\pi z^2=\oint U^2\,dt$. An application to isolation requires
a test tied to the actual return.

\subsection{The displacement of a neutral orbit}
Put $q=z^2/2$, $R(q)=P_*(z)^2/2$, and
$\phi(q)=\Psi(0,\sqrt{2q})$. The flux element on the section is
$z\,dz=dq$. The flow determinant and the cofactor equation give,
for $\xi=\lambda f+\nu k$,
\begin{equation}\label{ret:flux}
 \int\xi\,dt=\lambda\log R'(q)+
             \nu\log\left|\frac{\phi(R(q))}{\phi(q)}\right|.
\end{equation}
At a fixed point $q_0$ write $\phi=(q-q_0)^\epsilon h(q)$,
$h(q_0)\ne0$, with $\epsilon=1$ on $C$ and zero off it.
Taking the limit at the fixed point in \eqref{ret:segment} gives
\begin{equation}\label{ret:mixfixed}
               M_R T=(\lambda+\nu\epsilon)\log R' .
\end{equation}
If $R'=1$, strict variation rules out an identity return since
it would give $T=0$ on an interval. Analyticity then gives
$R(q)-q=c_m(q-q_0)^m+O((q-q_0)^{m+1})$ with $m\ge2$, $c_m\ne0$.
The leading possible term in \eqref{ret:flux} is
$(m\lambda+\nu\epsilon)c_m(q-q_0)^{m-1}$, whereas the segment
correction $(P_*-z)B$ is $O((q-q_0)^m)$. Since $T'(q_0)\ne0$,
comparison of linear terms forces
\begin{equation}\label{ret:fold}
            m=2,\qquad (2\lambda+\nu\epsilon)c_2=M_R\,dT/dq .
\end{equation}
In particular, when $2\lambda+\nu\epsilon=0$ a neutral orbit is
impossible under strict variation.

\begin{proposition}\label{ret:mixed}\label{ret:pure}
In the well \eqref{ret:well} suppose the comparison of
Lemma~\ref{ret:halves} holds. For $\xi=f-\rho k$, assume that the
focus is strong, $g'(0)>0$, and $k(0)$ is zero off the curve and
$f(0)$ on it. If $\rho=1$ there is at most one carrier orbit.
If $\rho<1$ there is at most one periodic orbit in the closed disk.
For $\xi=k$, an increasing comparison at an attracting focus, or a
decreasing comparison at a repelling focus, excludes two carrier cycles.

The same assertions hold with a one-sided comparison. In the increasing
case assume the focus attracts when $\rho<1$ or $\xi=k$, that every
periodic orbit surrounding one with $T\ge0$ has $T>0$, and that
$T'>0$ at a neutral orbit under consideration (only carrier orbits
for the pure test). Reverse the three signs and time for a decreasing
comparison. For $\rho=1$ it suffices to exclude two carrier zeros of $T$.
\end{proposition}
\begin{proof}
For $\rho=1$, \eqref{ret:mixfixed} gives $T=0$ on every carrier orbit.
For $\rho<1$ a full increasing comparison forces attraction: near
$U=0$ the right kernel has leading term
$(f(0)-\rho k(0))/(g'(0)U)$, with numerator of the sign of the nonzero
focus trace. The endpoint bound makes that sign negative.

Work now with the increasing one-sided comparison. An orbit under
consideration with $T\le0$ attracts from the inside by
\eqref{ret:mixfixed} and \eqref{ret:fold}. Every interior periodic
orbit has $T<0$ and attracts on both sides, since the pure test
has $T=0$ off the curve. But the focus basin would have a compact
invariant boundary separated by collars from both the focus and the
chosen orbit. This boundary must contain a periodic orbit by
Poincar\'e--Bendixson, whereas a two-sided attracting orbit has an
open neighborhood disjoint from the focus basin.

Thus every orbit under consideration has $T>0$ and repels. Between
two such orbits every periodic orbit would also have $T>0$ and repel.
A point near the inner repeller has a periodic positive limit set
in this compact annulus, which cannot repel. Reversing time and $v$
gives the decreasing case.
\end{proof}

In particular, let $t$ increase with the well coordinate and put
$w=t(0)$. Suppose $\xi/g=CJ$ with
$J=B(t)(t-h)/(t-w)$, $B>0$, and $w<h$. If $J$ increases strictly
on $t<w$ and $t>h$, Lemma~\ref{ret:endpoints} gives this
one-sided comparison, increasing for $C>0$ and decreasing for $C<0$.
Indeed $\xi/C$ has the sign of $t-h$: an orbit with nonnegative
integral of $\xi/C$ extends past $h$, and all the intervening right
values of $J$ are nonpositive. For $h<w$ the reflected statement uses
strict decrease on $t<h$ and $t>w$ and an orbit with nonpositive
integral of $\xi/C$. In either case the strict derivative at a neutral
orbit follows from the same endpoint comparison on nearby excursions.

\begin{corollary}\label{ret:saddle-weight}
In the well \eqref{ret:well} assume the strong focus and cofactor
conditions of Proposition~\ref{ret:mixed}, with $g'(0)>0$.
Let $t$ be an increasing regular coordinate, $w=t(0)$,
and take $h=k$ or $h=f-\rho k$ with $\rho\le1$.
Suppose
\[
              h/g=B(t)(at+b)/(t-w)
\]
on the projected disk, where $(a,b)\ne(0,0)$ and $B>0$ is
strictly monotone. Then two carrier cycles are impossible.
\end{corollary}
\begin{proof}
Reflect both well coordinates and $t$ if necessary to make $B$
decreasing, absorbing constant signs into $a,b$. If $a=0$ the
test $h$ has constant strict sign. If $a\ne0$, put $H=-b/a$.
For $H\ge w$ the left values of $(h/g)/a$ exceed $B(w)$
and the right values are smaller. Thus again all closed-orbit
integrals have one strict sign. This is impossible for $k$ by
\eqref{geo:orbit-means}, and for $f-k$ on a carrier.
For $\rho<1$ every closed orbit would have the same strict
stability by \eqref{ret:mixfixed}, contradicting the existence
of two by the annulus argument. If $H<w$, the kernel divided by
$a$ decreases on its positive parts $t<H$ and $t>w$. The one-sided
comparison applies. For $f-k$ it excludes two carrier zeros.
For the other tests the focus trace has the sign of $a$: at the
focus $h$ is nonzero and is either the trace or a positive
multiple of it. Proposition~\ref{ret:mixed} gives the assertion.
\end{proof}

This form arises when $g$ contains the factor of an exterior
equilibrium. At a smooth saddle the normal and tangent eigenvalues
are $K$ and $D-K$, of opposite signs. Thus $\rho=D/K<1$ there,
and $D-\rho K$ vanishes there. The same choice works at a
nonordinary node for which $K(D-K)<0$. At an ordinary double
point take $D-K$, and at a missing point take $K$. Corrections
by logarithmic derivatives of regular units vanish at an equilibrium.
Cancelling its factor leaves a linear numerator in the quadratic
charts below.

Without strict first variation a neutral displacement may begin
in higher degree. In an analytic periodic transverse coordinate
$r$ its equation is $r'=a(t)r+b(t)r^2+c(t)r^3+\cdots$.
Putting $r=u(t)w$ with $u=\exp(\int_0^t a)$ and $u(T_0)=1$
gives the quadratic displacement $\int_0^{T_0}bu\,dt$ and, if
this vanishes, the cubic displacement $\int_0^{T_0}cu^2\,dt$.
The first nonzero coefficient and its parity determine the signs on
the two sides. Vanishing to every order gives an identity return.

\subsection{Two positive directions of the quadratic part}\label{stwo:projection}
The comparison only uses the directions of the field. Thus it can
also be applied when just one of these directions is occupied by a
multiple point of the curve.

\begin{proposition}\label{ret:two-axes}
Suppose all four base units are real and affine. Suppose the
three simple real directions have two positive ratios of tangential
to normal eigenvalues and one negative ratio. If one positive
ratio $\alpha$ is less than one, two carrier cycles are impossible.
\end{proposition}
\begin{proof}
Put the two positive directions on the coordinate axes and denote the
other positive ratio by $\beta$. As the directions are not base points,
the pure square coefficients are nonzero. Rescale the coordinates
to make them one. Then the homogeneous part is
$(x(x+By),y(Cx+y))$ with $B=1-\alpha$, $C=1-\beta$.
The third direction has negative ratio, so $\Delta=1-BC>0$.
For the first projection we record the calculation for any $B\ne0$.
Translations remove the linear $y$ term in $P$ and, if $C\ne0$,
the linear $x$ term in $Q$. Write
\[
 P=x(x+By+u)+p,\qquad Q=y(Cx+y+z)+\ell x+q,\qquad C\ell=0.
\]
The axis $x=0$ would be invariant for $p=0$. Otherwise its normal
speed never vanishes. Scale the coordinates and time to put the
focus at $(1,t)$, so the disk lies in $x>0$. Each exterior line
$x=x_i$ misses the disk since $P_y=Bx_i\ne0$ there. With
$A=x^2+ux+p$, eliminate $y$ by $f(x)=-A/(Bx)$. The abscissae are
the four roots counted with multiplicity of
\begin{equation}\label{two:quartic}
 H=(Bx)^2Q(x,f)=A^2-Bx(Cx+z)A+B^2 x^2(\ell x+q).
\end{equation}
Its leading and constant coefficients are $\Delta,p^2$, and
$H'(x_i)=-Bx_i\det DX(x_i,f(x_i))$ by differentiation on $P=0$.

Taking $U'=x^{-1-1/B}>0$, $U(1)=0$, $V=U'P$ gives
$V'=D(x,f)V-g$, with $g=-x^{-2-1/B}H/B$ and $g'(0)>0$ in $U$.
The mean of any affine test $h$ is preserved by subtracting
$(h_y/B)X\log x$, which gives $h(x,f)$. At three distinct exterior
points two are saddles, since the finite index sum is zero.
Otherwise take a multiple point. It is missing, ordinary double,
or smooth by Section~\ref{sgeo:local}; in the smooth case its
zero determinant gives $K(D-K)=0$. Thus Corollary~\ref{ret:saddle-weight}
allows cancellation at a saddle or a multiple point. The pencil
bound makes the selected test nonzero at the focus. Since $xh(x,f)$
is quadratic, the remaining kernel has denominator $x-1$, an affine
numerator and positive weight
\begin{equation}\label{two:strip-weight}
               \frac{x^{1+1/B}}{|x-r|\,|x-s|}.
\end{equation}

Now $0<B<1$. If $1$ were the first positive abscissa, every
negative remaining root would subtract less than $1/x$ from the
logarithmic derivative of this weight, and each root above the disk
would add a positive term. Since $1+1/B>2$, this order is impossible.
As $H'(1)<0$ and the root product is positive, the order must be
$0<r_1\le r_2<1<r_4$. In particular $r_4$ is a simple saddle.
Moreover $p>0$. Indeed, if $p=-P_0<0$, the constant and linear
coefficients of $H$ give $P_0^2=\Delta r_1r_2r_4$ and
\[
 BD(O)=-(1+\Delta-B)+P_0\bigl(B+2-\textstyle\sum_i1/r_i\bigr),
\]
including $r_3=1$ in the sum. With $v_i=1/r_i-1$ for $i=1,2$,
we get
\[
 B^2D(O)^2>P_0^2(v_1+v_2)^2\ge
 4\Delta r_4(1-r_1)(1-r_2)>4B^2\det DX(O),
\]
contrary to the focus.

We next locate every exterior ordinate. Put $k=-(Ct+\ell)>0$
by the off-diagonal product at the focus, and put $a=p/x$
at an exterior point. Subtracting the equilibrium equations at
$(x,y),(1,t)$ gives $y-t=(1-x)(1-a)/B$ and
$(y+t+z+Cx)(1-a)=-Bk$. In particular $a\ne1$. The difference
of the focus diagonal entries and its discriminant give
\begin{equation}\label{two:discriminant}
 \left|(1-a)+\frac{Bk}{1-a}+
                      \frac{(1-x)(\Delta-\alpha a)}{B}\right|<2\sqrt{Bk}.
\end{equation}
The first two terms have absolute sum at least $2\sqrt{Bk}$.
For $x<1$ this forces $a>1$, since $\Delta-\alpha=B\beta>0$.
Also the product of $1-p/x_i$ over the three exterior points is
$B^2k>0$: evaluate $H(p)$ using $f(p)=t$ and cancel $p-1$.
When $p=1$ the same product is $-H'(1)=B\det DX(O)=B^2k$.
It follows that $p/r_4<1$. The ordinate formula now gives
$y_i<t$ at all three exterior points.

If $C>0$, then $C<1$ and $t<0$. Exchanging the axes and
normalizing $y/t$ gives two positive abscissae below one by the
first projection, but every $y_i/t>1$. If $C<0$, then $t>0$
and $q\ne0$, since otherwise the other axis is invariant.
On the disk $y>y_i$ for every exterior ordinate: each horizontal
line has only one normal zero. The vertical quartic has positive
root product $q^2/\Delta$, so some exterior ordinate $r$ is
positive. We may preserve it while cancelling a saddle or a
multiple factor: at three distinct points choose a different
saddle, and cancelling a multiple root always leaves a copy.
The vertical weight is \eqref{two:strip-weight} with $C$ in
place of $B$. Its logarithmic derivative is strictly negative,
since $1/(y-r)>1/y$ and $1+1/C<1$.

Finally let $C=0$, so $\ell=-k<0$. Write $Q=\ell x+q_0(y)$
and $j(y)=-q_0(y)/\ell$. Taking $U'=\exp(-y/\ell)$ and
$V=U'Q$ removes the square of the velocity, leaving restoring
force $-U'\ell P(j(y),y)$. The affine test corrected by
$(h_x/\ell)Xy$ is $h(j(y),y)$, a quadratic in $y$. All
exterior ordinates are again below the disk since $Q_x=\ell$.
Cancelling one as above leaves the strictly decreasing weight
$\exp(y/\ell)/[(y-r)(y-s)]$. This concludes the proof.
\end{proof}

For the cubic version, suppose two nested limit cycles on the same
irreducible curve surround the focus. Take
$P=xy-1$, $Q=cy^2+(b x+d)y+jx+l$ with $c>1$, $b\ne0$.
Suppose the finite equilibria are a focus, a node and a saddle. Put
\[
 s=-b/(c-1),\qquad X=x,\qquad Y=c(y-sx-\nu)/s,
 \qquad \nu=-(ds+j)/(cs).
\]
Dividing the field by $s$ gives the preceding two-axis form with
$B=1/c$, $C=c$, $p=-1/s$ and $\Delta=0$. The polynomial
\eqref{two:quartic} is cubic. Cancel the saddle: just one root
remains in \eqref{two:strip-weight}, so the same comparison
excludes a first positive focus abscissa. Since $H(0)>0$,
$H'(1)<0$, both exterior abscissae $r_1,r_2$ in focus coordinates
belong to $(0,1)$. Again $p>0$: the formula for $BD(O)$ holds
with $\Delta=0$ and three summands, while the cubic leading
coefficient $-p^2/(r_1r_2)$ gives
$p^2(v_1+v_2)^2\ge4B\det DX(O)>4B^2\det DX(O)$.
The focus scaling divides $p$ by $x_O^2$, hence in the original
chart
\begin{equation}\label{ret:cubic-axis}
               b>0,\qquad 0<x_E/x_O<1
\end{equation}
at either exterior equilibrium.

\section{One multiple direction at infinity}\label{sec:one}
\label{one:section}\label{sone:section}

Let $M$ be the intersection multiplicity at the unique
multiple direction. The remaining $n-M$ intersections are transverse
and occupy distinct directions, so there are zero, one or two.

We first obtain the projection and return test common to the three
partitions. In each partition the smooth-point equation
\eqref{geo:smoothpair} will settle the possible conjugate pair
before the remaining real points are put in order.

\subsection{The node and the projection}\label{snr:count}\label{snr:section}
For a single multiple direction, the polar bound above gives at least
one nonordinary finite node $E$. Under the conjugate-pair hypothesis
it is the fourth, necessarily real, base point. For real configurations
there can also be a second node. At either node we use the same local
equation \eqref{sgeo:germ}.

Write $\sigma=r/s>1$ for the ratio at this real node, with $r,s$
coprime. In linearizing coordinates record the general branches
$Y^s=c_0X^r$ by their count $j$ and the slow and fast axes by
$l,f\in\{0,1\}$. In an integer resonance a nonzero resonant term
would force a logarithm on every nonaxial slow branch, hence is
absent at a nonordinary singularity. The weights which occur below
are
\begin{equation}\label{snr:weights}
 u=sj+l+f/\sigma,\quad v=\sigma(sj+l)+f,\quad
 \tau=sj+l+f,\quad d=\mu_E-1=uv-u-v.
\end{equation}
For slow eigenvalue $\lambda$ one has $K(E)=\lambda v$,
$D(E)=\lambda(1+\sigma)$, $\det DX(E)=\sigma\lambda^2$.
These formulas follow by applying the weighted Euler field to the
product of the distinct factors. Equivalently $\mu_E=(u-1)(v-1)$.
Put the multiple direction of mass $M$ at $[0:1:0]$.
Its first exponent satisfies $0<\alpha<1$ by Section~\ref{inf:finite-inputs}.

To put the field in coordinates suited to a real return, write its
quadratic terms at the vertical direction as
$P_2=A x^2+Bxy$ and $Q_2=Cx^2+Exy+Gy^2$.
The ratio of the tangential to the normal eigenvalue of $wX$ is
$(G-B)/G=\alpha$. In particular $B\ne0$. Translate $x$ to remove
the pure linear $y$ term of $P$, then shear and translate $y$ to
remove the pure $x^2$ and $x$ terms. If the remaining constant
vanishes, there is an invariant affine line. Otherwise scalings of
the two coordinates and time give
\begin{equation}\label{one:normal}
 \dot x=xy-1,\qquad
 \dot y=cy^2+(b x+d)y+h x^2+k x+l,\qquad
 c=(1-\alpha)^{-1}>1 .
\end{equation}
A final scaling preserves this form and puts the focus at $(1,1)$.
Use the time of \eqref{one:normal}. On $x=0$
the normal velocity is $-1$, so the whole outer disk lies in $x>0$.

The same chart determines the interval available to a periodic orbit. At a regular value of $x$ in the projection of a
periodic disk the crossings of its boundary alternate in direction.
Since $xy-1$ is increasing with $y$, there are exactly two, and
$(x,1/x)$ lies between them. At a tangent point
$\ddot x=xQ(x,1/x)\ne0$. A tangency over an interior value of the
projection would give two extra intersections on one side, in
addition to the endpoints of an open chord through the disk.
Thus the point of the hyperbola above an interior value belongs to
the open disk. At an endpoint it belongs to the boundary. In
particular no external equilibrium lies above a projected value.

Set $t=1/x$ and introduce the polynomial
\[
 W(t)=t^2 Q(1/t,t)=ct^4+dt^3+(b+l)t^2+kt+h .
\]
Its nonzero roots are the finite equilibria, and
$\det DX(1/t,t)=W'(t)/t$ at each root. The preceding argument
places the outer disk over the component of the positive $t$-axis
containing $1$ after the external roots have been removed.

Write $\chi_t$ for the characteristic polynomial of $DX(1/t,t)$ at a root.
For any distinct nonzero real roots $r,s$,
\begin{equation}\label{node:focus-chord}
 \chi_r(r-s)=-\frac{s}{r}\,\chi_s(s-r).
\end{equation}
Indeed, use $(1,-rs),(0,1)$ as a basis. The first columns at the
two points are opposite, since the quadratic field vanishes at both
ends of their chord. At the root $t=r,s$ the first entry of the
first column is respectively $r-s,s-r$, and that of the second
column is $1/t$. Evaluating each characteristic polynomial at the
first diagonal entry gives the identity.

An eigenline through an exterior equilibrium of ordinate $r$
has a double zero of normal velocity there; its normal velocity
has degree at most two on the line. An invariant line is excluded,
so it has no other normal zero and misses the periodic disk.
For eigenvalue $\lambda$ the first row of $DX$ gives slope
$r(\lambda-r)$. The other intersection with $xy=1$, if affine,
has ordinate $r-\lambda$. Consequently $\chi_r(r-t)$ is nonzero
and has constant sign on the disk projection.

Normalize the focus ordinate to one. Let $i,k,j$ be the other
roots of $W$, counted with multiplicity, and suppose $i+k,ik$ are real.
For $\ell=y+ikx-i-k$, coefficient comparison in \eqref{one:normal} gives
\[
 X\ell=c[y-1+j(x-1)]\ell+T_j\dot x,\qquad T_j=b-(c-1)ik-cj .
\]
On the line its normal velocity is $T_j[-ikx^2+(i+k)x-1]$.
Every real zero is an exterior equilibrium abscissa and lies outside
the disk projection. A zero ordinate represents an endpoint at infinity.
The formula covers
real or conjugate endpoints, a tangent at a repeated root, and a
horizontal chord. An invariant line is excluded. A line meeting the
periodic disk would require both crossing signs, so $\ell$ misses it.
At the rightmost point $\ddot x=xQ<0$, hence the orbit is clockwise.
Integrating $X\ell/\ell$ and applying Green's formula gives
\begin{equation}\label{one:common-chord}
 cT_\Gamma\,[\langle t\rangle-1+j(\langle1/t\rangle-1)]
   =T_j\iint_{B_\Gamma}\frac{dx\,dy}{\ell^2}.
\end{equation}
Here $T_\Gamma$ and $B_\Gamma$ are the period and the disk of the orbit.

Let $u,v$ be the time means of $t,1/t$ on an orbit, or a convex
combination of such means. Strict Jensen gives $uv>1$, and the
strict sign of each chord in \eqref{one:common-chord} persists
under the combination. For the affine functions of the field
we may replace $y$ by $t$ in a mean since $X\log x=y-t$.
On a carrier oval $D-K$ has zero mean by $X\log|P/F_y|=D-K$.

Zero mean of $(t-a)(t-b)/t$ gives $(av-1)(1-bv)=uv-1>0$. For
$0<a<b$, $(u,v)$ lies on the open segment joining $(a,1/a)$ to
$(b,1/b)$. Whenever a nonzero multiple of
$(t-1)(t-\mu)/t$ has zero mean, $u-1+\mu(v-1)=0$.
Thus $\mu\ne1$, and $v-1$ has the sign
of $1-\mu$. Equation~\eqref{one:common-chord} gives
\begin{equation}\label{one:chord-means}
       \operatorname{sgn}T_j=\operatorname{sgn}[(j-\mu)(1-\mu)].
\end{equation}
For an original focus ordinate $w\ne0$, use $(wx,y/w)$ and
multiply time by $w$. The ordinate becomes $t/w$ and the
coefficient $\beta$ of $xy$ in $Q$ becomes $\beta/w^2$.
Thus for original ordinates $i,k,j$ and second root $m$,
\[
 \operatorname{sgn}[\beta-(c-1)ik-cwj]
     =\operatorname{sgn}[(j-m)(w-m)],
\]
since both sides of the sign comparison acquire the divisor $w^2$.

The first difference $\alpha=i/e$ lies strictly between zero and one
by Section~\ref{snr:count}. The orbit of a nonzero leading coefficient
under local monodromy has length $e$, so $M\ge e$ and $M\alpha\ge1$.
Use the field \eqref{one:normal} and its equilibrium polynomial $W$
from Section~\ref{snr:count}. In the disk let $t=1/x$. The change $U=t^c$, $V=-cU(y-t)$ is a diffeomorphism there. Direct
differentiation, using $\dot t=-t(y-t)$, gives
\begin{equation}\label{one:well}
 \dot U=V,\qquad
 \dot V=((1+2c)t+b/t+d)V-g(t),\qquad
 g(t)=ct^{c-2}W(t).
\end{equation}
Inside the component, $g(t)$ has the sign of $t-1$, and its derivative
with respect to $U$ at the focus is $W'(1)=\det DX(O)>0$. We may translate $U$ by $1$ when applying
Lemma~\ref{ret:halves}. On each periodic orbit,
\begin{equation}\label{one:averages}
 \langle g\rangle=0,\qquad
 \langle y\rangle=\langle t\rangle,\qquad
 \langle t\rangle\langle 1/t\rangle>1 ,
\end{equation}
where the brackets denote the average in the time of
\eqref{one:normal}. The identities follow by integrating
$d(V-\int f\,dU)=-g\,d\tau$ and $d\log x=(y-t)d\tau$.
Strictness follows because $t$ varies along a periodic orbit.

A root order can be excluded for all three partitions before we
specify the branches at any finite point. Work in the normalization
with focus ordinate $1$ (a simultaneous rescaling of the coordinates
and time puts any nonzero focus ordinate there). The coefficient
$K_y$ of the cofactor is $n$, $M+c$, or $M+2c$, respectively, for
zero, one, or two transverse branches. This follows by applying the
homogeneous Darboux equation to the leading form $x^M$ times its
zero, one, or two occupied slope factors. In each case $K_y>1+2c$.
For sole support the vertical focus line gives $n/c\ge4$;
with one transverse branch the vertical focus line gives $M/c\ge3$,
and with two we have $M>1$. Take $\rho=(1+2c)/K_y<1$. Then
$D-\rho K$ is independent of $y$ and equals $a+b/t$ on the disk.
It is nonzero at the strong focus.
If all three exterior roots $r_j$, counted with multiplicity,
are to the left of the focus, then $t>\max r_j$ everywhere on the
disk. The return quotient in \eqref{one:well} has the form of
Corollary~\ref{ret:saddle-weight}, with positive weight
\begin{equation}\label{one:outer-kernel}
              t^{1-c}/\prod_j(t-r_j).
\end{equation}
All its factors decrease. Thus in the positive focus normalization
only the order with the focus as the second root can occur:
$W'(1)>0$ allows exactly the second and fourth positions when the
other roots are real, counting repetitions.

If all four base units are real and affine, then $W(0)\ne0$.
The nonvertical directions are the two distinct real roots of
$(c-1)s^2+bs+W(0)$. Their residues $-s_j/[(c-1)(s_j-s_k)]$,
$k\ne j$, have opposite signs for $W(0)>0$. Together with the
positive vertical ratio $\alpha<1$, this would give the configuration
excluded by Proposition~\ref{ret:two-axes}. Thus $W(0)<0$. With the
focus second and the product negative the only order, including a
possible double root, is
\begin{equation}\label{one:real-order}
                         -a<0<1<u\le z .
\end{equation}
If $u<z$, the signs of $W'(t)/t$ give a saddle at $u$ and
positive determinants at $-a,z$.

For an affine test corrected on $xy=1$, $t h(t)$ is at most quadratic.
If it vanishes at the exterior root $u$, cancelling $t-u$ in
$h/g$ in \eqref{one:well} leaves an affine numerator divided by the
focus factor, times a constant and $B(t)=t^{1-c}/[(t+a)(z-t)]$.
For $a>0$, $c>1$ this weight strictly decreases on $0<t<v<z$ exactly when
\begin{equation}\label{one:endpoint}
       (z-v)\left(\frac{c-1}{v}+\frac1{v+a}\right)\ge1 .
\end{equation}
Indeed $(\log B)'=1/(z-t)-(c-1)/t-1/(t+a)$ strictly increases.
Even at equality its value is strictly negative for every $t<v$.
Thus one may take any upper bound $v<z$ for the disk projection.
The weight $tB(t)/(u-t)$ on $0<t<u\le z$ increases if $1<c\le2$
and $a\ge(c-1)u$. In its logarithmic derivative multiplied by $t$,
the terms $a/(a+t)$ and $t/(u-t)$ together exceed $c-1$:
they are respectively at least $(c-1)u/(u+t)$ and greater than
$(c-1)t/(u+t)$.

For later comparisons, if a corrected test $h$ vanishes at the
focus and $h/g$ there extends continuously, it suffices that all
left values lie strictly on one side of its value at the focus
and all right values on the other. Subtracting $(h/g)(1)g$ gives
a test of one strict sign off the focus, with the same period mean.

\subsection{A single point on the line at infinity}\label{sone:single}\label{snr:sole}
Use \eqref{one:normal} with the multiple point vertical.
The following argument works for every $n\ge6$. Its only global
inputs are the nested disks with a common focus, the pencil, their
line-intersection bounds, and the smooth conjugate pair.
At a sole occupied direction the leading form is $F_n=x^n$ and
$K=ny+k_0$. As $X(F/x^n)=(k_0+n/x)F/x^n$, an interior maximum
of $|F/x^n|$ in the inner disk gives $k_0=-nH$ with $H>0$ in the open range of $t=1/x$ on this disk. Write $Q_2=cy^2+bxy+hx^2$ and
$F_{n-1}=x^{n-1}f(y/x)$. Comparing degree $n$ in $XF=KF$ gives
\[
 [(c-1)t^2+bt+h]f'(t)-tf(t)=-nH.
\]
Hence $hf'(0)=-nH\ne0$ and all four base units are affine. The
coefficient of $t^{\deg f+1}$ gives $(c-1)\deg f=1$. The first
separation exponent is consequently $(c-1)/c=1/p$ with
$p=1+\deg f\ge2$. Each general place has a pole of $x$ of order $p-1$ and the possible extra sheet has bounded $x$. The branch decomposition gives
$n=pk+\varepsilon$, $\varepsilon=0,1$, and the degree of the
vertical projection is $m=(p-1)k$. On the vertical line through
the focus the two ovals take four intersections, and an on-curve
focus takes two more. In particular $n/c\ge m\ge4+2I$ where
$I$ is the indicator that the focus lies on the curve.

Suppose first that two of the remaining units are conjugate.
With $B=n/c$, equation~\eqref{sgeo:milnor} gives a nonordinary node $E$ and
\[
 d=(n-1)(B-2),\qquad u\le\tau\le m,\quad
 m\ge4+2I,\quad n\ge\tau+4+2I .
\]
For example,
$\mu_{\rm aff}=n(n-3)+\ell-n(n-1)/p>1$ since $p\ge2$, $n\ge6$,
$\ell\ge3$, and then $\ell=3+I$, $\mu_O=I$.
The last two inequalities count the two ovals on the vertical line
through $O$ and on $OE$.

For later use suppose $p=2$ and $\tau=m$. Then $u\le m\le n/2$
gives $v=1+(d+1)/(u-1)>n-3$, while
$2\tau-f=n-\varepsilon-f\ge n-2$, where $f$ records the fast axis.
Take a real conic through $O$ tangent to the slow eigenline at
$E$ and to the line at infinity at the occupied point. Passing
through $O$ and having the two prescribed contacts imposes five
homogeneous linear conditions on six coefficients. At $E$ the
intersection is at least $\min(v,2\tau-f)$: on a slow graph
the conic has order at least the smaller of its characteristic
order and twice its multiplicity, and the fast axis gives one.
At infinity the $k$ half-order places give two each and the
possible single sheet one, a total of $n$. In addition the conic
meets the ovals at least four times, on its two real arcs from
$O$ to $E$ if smooth, or on the two rays of a real component
through $O$ if reducible. A conjugate pair of lines cannot contain
the two distinct real points. The integral multiplicity at $E$ is at least $n-2$, so the total exceeds $2n$,
which excludes $p=2$ whenever $\tau=m$.

If $I=0$, take $E=(1,1)$, $O=(1/w,w)$, write
$G=y^2-Sy+b$ for the monic quadratic of the smooth ordinates. Then $H=w$, $w<0$. Reducing
$yK(D-K)=W'$ modulo $G$, then evaluating the node determinant, gives
\[
 S=\frac{nw}{n-1}-\frac{c(n-2)}{(n-1)(n-c)},\qquad
 b=S-1+M_*(1-w),\qquad M_*=\frac{n^2}{cuv}.
\]
Indeed, after cancelling $n(y-w)$, the congruence is
$(1+2c-n)y^2+(v_1+nw)y+\beta\equiv(c/n)(y-1)(2y-S)$,
where $v_1=-c(1+w+S)$. Using $S^2<4b$ and applying the
arithmetic-geometric mean inequality to the two positive terms in
$n(1-w)/(n-1)+n(n-2)/[(n-1)(n-c)]$ gives
\begin{equation}\label{snr:strict}
                 uv<\frac{(n-1)^2(B-1)}{n-2}.
\end{equation}

By \eqref{snr:strict}, $(n-1-u)(n-1-v)>0$; since $u\le m\le n-1$, this gives $v<n-1$.
Consequently $(u-1)(v-1)=d+1$ gives
$u>(n-1)(B-1)/(n-2)$. For $\varepsilon=1$ the difference
between $m$ and this lower bound is $(k-m)/(n-2)\le0$.
For $\varepsilon=0$ it is $(k-1)/(n-2)<1$, so $\tau=m$.
The conic excludes $p=2$. Thus $n=pk$, $m=(p-1)k\ge2k$ and
$k=n-m\ge4$. If the fast axis occurs, \eqref{snr:weights}
gives $d=(m-2)v$, hence $v=n-1$. Otherwise $u=m$ and
$v=n-1-(k-1)/(m-1)$ is nonintegral. Consequently the slow
axis occurs, or $v=rj$ would be an integer. Now the weights
give the integer $rj=(m-1)v/m=n-2(n-1)/m$.
Since $k\mid m,n$, this would force $k\mid2$. This excludes the off-curve focus.

On the curve the focus is an ordinary double point. The maximum
of $|F/x^n|$ on the inner disk is positive, attained in its
interior. There its logarithmic derivative $n(t-H)$ vanishes,
so $H$ and $1$ are in the same disk projection. Write $w<0$
for the exterior node ordinate, with the focus at $(1,1)$ as
in \eqref{one:normal}. Since the focus polynomial is positive,
\eqref{node:focus-chord} gives $\chi_w(w-1)>0$.
The eigenline observation following that equation now gives
$\chi_w(w-H)>0$. As $K(E)=n(w-H)$, this says
$(1-n/u)(1-n/v)>0$. Thus $v<n$ since $u\le m<n$. From
$(u-1)(v-1)=d+1$ it follows that $u>B-1+1/(n-1)$.
Here $m=(p-1)k=\lfloor B\rfloor$, so $\tau=m$.
At $p=2$ the conic argument above applies. For $p\ge3$ the
focus chord gives $k+\varepsilon=n-m\ge6$, hence $n\ge16$.

Write $Y=H-w$, $x=H-1$, $L=n-c$, $q=n-1$, and let $G$ be the
monic quadratic of the smooth ordinates. On the hyperbola one has
\[
 yK(D-K)=c(y-1)[(y-w)G'-dG].
\]
Indeed these cubics agree at the focus, the smooth pair and the node,
where $K(D-K)=-d\det DX(E)$. Evaluating at $y=H$ and comparing
coefficients, with $K=n(y-H)$ and $D(O)=-nx$, gives
\[
 G(y)=(y-H)^2+r(y-H)+rY/d,\qquad
 c(n-2)Y=n(n-2)+n(c-1)x-qLr .
\]
The negative discriminant gives $0<r<4Y/d$. The projection bound
$u\le B=n/c$ gives $cuv/n^2\ge k_0:=1-c(n-2)/(nL)$:
on $(u-1)(v-1)=d+1$ the product decreases up to $u=v$,
and at $u=B$ one has $v=n-c(n-2)/L\ge B$ since $n\ge p$.
At the node, $K^2=uv\det DX(E)$ now reads
\[
 \frac{-w}{1-w}=\frac{cuv}{n^2}\left[1-(1-1/d)r/Y\right].
\]
Thus $Y/(1-w)\le(1-k_0)Y+k_0(1-1/d)r$. On substituting the
linear equation for $Y$, the coefficient of $r$ is
$k_0(1-1/d)-q/n<0$, again by $n\ge p$. Subtracting one gives
\[
 x\left[\frac1{1-w}-\frac{c-1}{L}\right]<-\frac{2-c}{L}.
\]
Since $x>-1$, the equation for $Y$ gives $1-w=Y-x<(n+1)/c$.
The bracket is positive, so $x<0$ and $Y/|x|<L/(2-c)<2n$.
But the focus requires $n^2x^2<4c(1-w)G(1)$. As $n\ge16$,
$c\le3/2$ give $d>8n$, this would imply
\[
 \frac{n^2}{4(n+1)}<\frac{G(1)}{x^2}
     <1+8n/d+16n^2/d^2<9/4 ,
\]
which is impossible.

All four base units are therefore affine and real. At a real exterior equilibrium $K\ne0$ since
$H$ lies in the open projection of the inner disk and its point on
$xy=1$ is inside the disk. The polar identity gives
$\mu_{\rm aff}=n(n-3)+\ell-n(n-1)/p>1$ for $n\ge6$ and $p\ge2$.
Thus at least one exterior node is nonordinary, and the pencil
allows at most one ordinary double point. The only remaining possibility for a collision is
thus one saddle-node $S$, with the other simple point an external
nonordinary node $E$. Since the focus on the curve would already
use the whole intersection with $D-K=0$, the saddle-node in that
case must have $K(S)=0$ by the length-two local calculation. This
contradicts its exterior location. With a focus off the curve,
$D(S)=K(S)\ne0$ and the weak branch, alone or accompanied by the
strong branch, is present.

Normalize the focus to $1$, and write $u$ for the repeated
root. The determinant signs at the two simple roots put the node
at $-a<0$. By \eqref{one:outer-kernel} we may assume $u>1$.
Thus $W(t)=c(t-1)(t+a)(t-u)^2$ and $K(1/t,t)=n(t-1)$.
A length-two base point contributes a first-order identity,
\begin{equation}\label{one:collision-product}
             tK(D-K)=(\nu/2)W'(t)\pmod{(t-u)^2},
\end{equation}
with $\nu=2$ for the smooth weak branch and $\nu=1$ for the two
separatrices. Indeed, in smooth coordinates $(z,F)$ the tangent
component has a double zero and the transverse component is
$KF$. For the double point write the components as $za,Fb$ in
coordinates adapted to the two branches, with $a$ a unit and $b$
vanishing simply on $z=0$. In the quotient, $z=F^2=0$ and
$F b_F=b$, giving $K(D-K)=\det DX/2$. At a smooth point with $K=0$
write $X=(f,yk)$, $F=y$ and eliminate $f$ using the unit $f_x$.
On $f=0$ the function $k$ has a simple zero, so $y\,dk/dy=k$
in the local algebra and $\det DX=2kf_x=2K(D-K)$ there.
Changes of coordinates and of the defining unit preserve these
identities modulo the base ideal. Here $T=D-K$ vanishes at $u$.
With $N=n-1-2c>0$ its corrected value is
$T(1/t,t)=-N(t-u)(t-H)/t$. The zero mean on either carrier
oval puts $H$ in the disk projection, hence $H<u$.
Consequently $T'(u)=-N(u-H)/u<0$. In
\eqref{one:collision-product}, however, $uK(u)>0$ and
$W''(u)=2c(u-1)(u+a)>0$, which gives $T'(u)>0$.
This settles the repeated root.

Write $A=1+2c$, $N=n-A>0$,
and recall that $W$ now has four simple real roots. 
For a focus off the curve $H=1$. By \eqref{one:outer-kernel}
the order is $C<1<S<Z$, with $S$ a saddle.
Set $R(t)=t(D-K)(1/t,t)$. We claim
\[
 R(S)\ge-\frac cn(S-C)(Z-S),\qquad
 R(C)\le\frac cn(S-C)(Z-C).
\]
At a smooth point equality follows from $K(D-K)=W'/t$ and
$K=n(t-1)$. A double point gives $R=0$. The saddle $S$ has no
other local type. If $C$ is a nonordinary node, then $C<0$ by
the determinant sign. Its cofactor is negative and has magnitude
larger than $|D(C)|$ by \eqref{snr:weights}, so $R(C)<0$.
Subtracting and using the coefficients of the quadratic $R$ yields
\[
 (n-1)(n-c)(C+S-1)\le n-c-c(n-2)Z<0.
\]
Hence $C=-a$ with $a>S-1$. On $(0,S)$ the concave quadratic
$(S-t)(t+a)$ exceeds its value at $1$ for $0<t<1$ and decreases
for $t\ge1$. It follows that
$t^{2-c}/[(S-t)(t+a)(Z-t)]$ lies strictly below its value at $1$
on the left and strictly above it on the right. Since $g$ has the sign of $t-1$ and zero mean, this gives $\langle t\rangle>1$ on every orbit. Thus the corrected cofactor $n(t-1)$ has positive mean throughout the annulus, contrary to \eqref{geo:orbit-means}.

Suppose now that the focus lies on the curve, so
$n(1-H)=D(O)\ne0$. Put $\beta=-b/N$. In the time of
\eqref{one:normal}, carrier orbits have
$\langle t\rangle+\beta\langle1/t\rangle=1+\beta$, whereas off
the curve $\langle t\rangle=H$. These follow by integrating $D-K$
and the corrected cofactor $n(t-H)$, respectively. Write $u=S$, $z=Z$ in
\eqref{one:real-order}. The saddle $S$ is smooth since $K(S)\ne0$
and the focus uses the allowance on $D-K=0$. On $xy=1$ one has
$D-K=-(t-1)(N+b/t)$, and $H$ is in the projection $0<t<S$.
The pure cofactor weight $t^{2-c}/[(t+a)(S-t)(Z-t)]$ increases
if $a\ge(c-1)S$ by the test following \eqref{one:endpoint}.
Corollary~\ref{ret:saddle-weight} thus leaves $a<(c-1)S\le S$.
For $\beta>1$ the chord $T_{-a}>0$ gives
$a>N/c+(c-1)SZ/c>(c-1)S$: either $Z\ge c$, or
$(c-1)S<2<N/c=n/c-2-1/c$ since $n/c\ge6$.
The value $\beta=1$ makes the vanishing carrier mean a square.

If $\beta<0$ the chord omitting $Z$ gives
$T_Z=b+(c-1)aS-cZ>0$. Put $\lambda=n(S-H)>0$,
$u=c(Z-S)/\lambda$. The saddle equation and the focus trace give
\[
 NS+b=u(S+a),\qquad T_Z=(\lambda-S-a)[S+(S-1)u].
\]
Thus $Z-S=\lambda(NS+b)/[c(S+a)]>NS/c>S+a$.
After cancelling $S$, condition \eqref{one:endpoint} holds at $S$.

Finally let $0\le\beta<1$. The carrier mean gives
$\langle t\rangle\le1$ by strict Jensen, with equality at $\beta=0$.
For $H<1$ the focus trace
$n(1-H)=1+c+b+c(a-S-Z)$ and $b\le0$ give $a>S-1$.
The comparison above across $1$ then gives $\langle t\rangle>1$
on every orbit, a contradiction. For $H>1$ the carrier exponent
has the sign of $\langle t\rangle-H<0$.
Off the curve $\langle t\rangle=H$ gives
$\langle D\rangle\le-N(H-1)(1-\beta/H)<0$. Thus all cycles
would attract, contrary to the annulus argument.

\subsection{Two transverse branches}\label{sone:double}
\label{seleven:two-transverse}

\label{snr:triple}
Write $M=n-2$, $N=M-1$, and $c=(1-\alpha)^{-1}>1$ for the
first difference $\alpha$ at the multiple direction. We give two
local calculations also needed when all four finite points are real.
Use \eqref{one:normal}, with $O=(1,1)$. The two transverse directions are the roots of
$(c-1)s^2+bs+h$. Acting on the leading form
$x^M[(c-1)y^2+bxy+hx^2]$ gives
\[
 A=M+2c,\qquad K=Ay+bx+k_0,\qquad D-K=N(Y-y),
 \qquad NY=d-k_0 .
\]
The periodic disks lie in $x>0$ since $P=-1$ on $x=0$.
On a carrier oval $X\log x=y-1/x$ has zero mean.
So does $D-K$: the time derivative of $\log|P/F_y|$ there is
$D-K$, and $P/F_y=-Q/F_x$ extends across the vertical tangencies.
It follows that $Y=\langle 1/x\rangle>0$ in the original time.
Suppose the focus is on the curve and $E=(1/Z,Z)$ is its only
other affine curve singularity, a nonordinary node. Then $Y=1$.
Let $u<v$ be the cofactor ratios in \eqref{snr:weights}. The
polar identity \eqref{sgeo:milnor}, $\ell\ge3$ and $\mu_O=1$ give
\[
 \Theta:=\frac{\mu_E-1}{N}
   =\frac{M}{c}+2+\frac{\ell-2}{N}>\frac{M}{c}+2,\qquad
 N\Theta=uv-u-v .
\]
This holds also when a residual equilibrium on the smooth curve
has length two. For $\alpha=i/e$, $M=ke+\eta$, $\eta=0,1$,
$\deg x=k(e-i)+2\le M/c+2$: the $k$ ramified places each give a
pole of order $e-i$, the possible single sheet has bounded $x$,
and there are two transverse poles. Hence
$u\le\operatorname{mult}_E F\le\deg x<\Theta$. The line through the
focus and $E$ meets the two ovals four times and uses two
intersections at the focus, so $u\le n-6$ and $u-1<N$.
Since $N\Theta>0$ and $v>u$, we have $u>1$ and
$v=(N\Theta+u)/(u-1)>\Theta$. For the slow eigenvalue $\lambda$ at $E$,
$N(Z-1)=K(E)-D(E)=\lambda N\Theta/u$.
Thus $Z-1$ lies strictly between $\lambda$ and $\lambda v/u$
even if both are negative. The focus polynomial is positive on the
real axis and $\chi_Z(Z-1)<0$, so \eqref{node:focus-chord} with
$r=1$ gives $Z>0$.

For the other calculation suppose the focus is off the curve and
the roots are distinct, with ordinates $1,Z,B,C$. Assume $Z$ is a
real node with positive determinant, while $B,C$ lie on smooth
branches and comprise either two real roots or a conjugate pair.
Write $\delta=b/A$, $S=B+C$ and $H=c/(NA)$. We claim that
\begin{equation}\label{node:smooth-quadratic}
 (t-\delta)(t-Y)+H(t-Z)(2t-S)=(1+2H)(t-B)(t-C).
\end{equation}
Indeed $K(O)=0$ gives $K(1/t,t)=A(t-1)(t-\delta)/t$.
At either smooth root $t=B,C$, the eigenvalues are $K(1/t,t)$
and $N(Y-t)$, with product $W'(t)/t$. Cancelling $(t-1)/t$
gives a zero of the left side, and its leading coefficient gives
the identity. The linear coefficient and the focus trace give
\[
 (1+H)S=\delta+Y+2HZ,\qquad
 N(Y-1)=1+c-c(Z+S)+A\delta ,
\]
where the cubic coefficient of $W$ gives $d=-c(1+Z+S)$.
Taking a linear combination of these two equations gives
\[
 (A-c+c/N)(S-2\delta)
  =(1-2c/A)Y+(1+2H)(N+1+c)-c(1-2/N+6H)Z .
\]
Suppose $Z<0$. Each term on the right is positive for $N\ge2$,
so $S>2\delta$. Since $\det DX(1/Z,Z)>0$ we have
$(Z-B)(Z-C)>0$, and evaluation at $Z$ gives $\delta>Z$.
At $\delta$ the left side of \eqref{node:smooth-quadratic} is
strictly negative. Thus $B,C$ are real and may be ordered with
$Z<B<\delta<C$. The linear coefficient and $S>2\delta$ imply
$(1+2H)(\delta-Z)<Y-Z$ and $S<2Y$. Evaluation at $Y$ now gives
$C<Y$. This proves the claimed order using the equations at the
two smooth roots.

Finally suppose a conjugate pair occurs in the present configuration.
Section~\ref{snr:count} supplies a distinct real nonordinary node
$E$; the four points are simple. In
$W(t)=c(t-1)(t-Z)G(t)$ the quadratic $G$ is positive on the
real axis. Positivity of $W'(1)$ and $W'(Z)/Z$ implies first
$Z<1$ and then $Z<0$. On the curve this contradicts
\eqref{node:focus-chord} and the node-weight bounds above.
Off the curve \eqref{node:smooth-quadratic} forces the smooth
pair to be real. This excludes the conjugate pair in either case.

The finite equilibria are therefore real, with at least one nonordinary node. There can be at most two: the focus and three such nodes would
give affine index sum four while the positive vertical residue
allows at most two. We will treat both counts.
Now $M=n-2$ and $F_n$ is proportional to
$x^M[(c-1)y^2+bxy+h x^2]$. The two finite directions are distinct. The leading cofactor
is $(M+2c)y+bx$, so $D-K=-(M-1)(y-Y)$ for a constant $Y$. Every
carrier orbit has the same mean $\langle t\rangle=Y$. In particular
$Y=1$ if the focus lies on the curve. A zero small residue makes the corresponding direction a common
zero of $P_2,Q_2$. Put it horizontal. Then $Q=bx(y-h)+R(y)$,
$R(y)=cy^2+dy+l$, $b\ne0$, and $K=Ay+bx+k_0$, $A=M+2c$.
The common zero already lies on the projective line $D-K=0$, so
the focus is off the curve. Write
$F=x^{M+1}(y-h)+x^M f(y-h)+\cdots$: the coefficient of $x^{M+2}$
in $XF=KF$ determines the first factor up to scaling. The next
coefficient gives
\[
 b[(y-h)f'-f]=[(2c-1)y+k_0](y-h)-R(y).
\]
Its linear term in $y-h$ gives $k_0=d+h$. Consequently
$h=-(M-1)\langle t\rangle<0$, and $b<0$ since a focus requires
$P_y(O)Q_x(O)=b(1-h)<0$. In the chart $[1:s:z]$ the linear
parts of the two field components are $s,bs-bhz$, so this
point at infinity is simple. The finite Milnor bound in
Section~\ref{geo:degree} requires a nonordinary node. The
remaining base unit is real and is a saddle: the determinant signs
at the three roots of $yQ(1/y,y)$ are the signs of its derivative.
The cubic projection \eqref{ret:cubic-axis} gives $b>0$, a contradiction.

The zero residue having been excluded, all four base units are
real and affine. Thus $W(0)=h<0$ by \eqref{one:real-order},
and the polar
and chord bounds require a nonordinary curve singularity
$E=(1/Z,Z)$ outside the disk. Its two field eigenvalues have
the same sign. Put $N=M-1$, $A=M+2c$ and $k(t)=K(1/t,t)$.
At an exterior real equilibrium of ordinate $s$ we have
$D-K=N(Y-s)\ne0$: the equilibrium fibre misses the closed disk,
whereas $Y$ is the strict mean of $1/x$ on either oval.

First suppose the other two base units coincide at $S=(1/s,s)$.
Then $W=c(t-1)(t-Z)(t-s)^2$, so $Z<0$. The determinant at $S$
vanishes, excluding a nonordinary singularity there. An ordinary
double point would give $D=K$. If the focus is off the curve,
$K(O)=0$ leaves $K(S)\ne0$ by the pencil bound. Then $S$ is smooth
on the curve and its normal and tangent eigenvalues are $K(S)$
and $(D-K)(S)$, both nonzero, a contradiction. If the focus lies
on the curve, $S$ must again lie on it: otherwise $KF=0$ in the
local base algebra and $F$ is a unit, so $K=0$ there with length
two. The only affine curve singularities are therefore $O,E$, so
the on-curve estimate in Section~\ref{snr:triple} gives $Z>0$,
contrary to the constant term of $W$.

There remain four simple equilibria. Suppose $E$ is the only
nonordinary curve singularity. Neither of the other exterior points
can be an ordinary double point since $D-K\ne0$ there. Consequently
its field data are $k(t)N(Y-t)=W'(t)/t$ on a smooth branch and
$k(t)=0$ off the curve. If the focus is off the curve, both remaining
points are on smooth branches. In this case $k(t)=A(t-1)(t-\delta)/t$,
where $\delta=b/A$. If the focus is on the curve, the node estimate
of Section~\ref{snr:triple} again gives $Z>0$.

For $Z<0$ the focus is therefore off the curve.
By \eqref{node:smooth-quadratic} and its root ordering, the two
smooth ordinates can be named so that $Z<B<\delta<C<Y$.
Since the disk projection contains $Y$ and $1$ and misses $C$,
we have $C<1$, excluded by \eqref{one:outer-kernel}.
For $Z>0$ the order \eqref{one:real-order} reads $C<0<1<B<Z$,
with $B$ the saddle. The smooth-point equation gives
$k(C)>0$ when $C$ is smooth, while $k(C)=0$ if $C$ is off the
curve. Write $d=-c(1+Z+B+C)$ for the cubic coefficient of $W$.
Since $k(t)=At+b/t+d-NY$ and $D(O)=1+2c+b+d$, substitution yields
\[
 \begin{split}
 -D(O)-c(Z-1)-(B-1)(1-C)
  &=(c-1)B-[NY+1+cZ+(c-1)B]C\\
  &\quad +(A-c)C^2-Ck(C)>0 .
 \end{split}
\]
The two subtracted terms are positive and their product is
$c(Z-1)(B-1)(1-C)=\det DX(O)$. Hence $-D(O)>2\sqrt{\det DX(O)}$,
contradicting the focus discriminant. This exhausts the single-node
case for both focus positions.

\paragraph{Two nonordinary nodes.}
At each node $J=\det DX>0$ and $K(D-K)/J=1-\mu<0$.
The fourth point is simple, the saddle in \eqref{one:real-order}.
Both transverse residues are negative since $h<0$.
Their two real places lie outside the ovals on the normalization,
so Harnack gives $g\ge2$. There are at least three places at
infinity; hence $2g+r_\infty\le n-1$ gives $n\ge8$.
Put $N=M-1=n-3\ge5$ and $A=M+2c$, and denote the coefficient
of $xy$ in $Q$ by $\beta$. We have $c-1=i/(e-i)\ge1/N$.
Write $r=-a$ in \eqref{one:real-order}.
For the chord complementary to $j\in\{r,u,z\}$ set
$T_j=\beta-(c-1)st-cj$, where $s,t$ are the other two
exterior roots. Write $m=\langle t\rangle$ and
$q=\langle1/t\rangle$. By \eqref{one:common-chord},
$T_j$ has the strict sign of $m-1+j(q-1)$ and $T_z<T_u$.
On the curve $m=1$ and $q>1$, giving $T_r<0<T_z<T_u$.
Off the curve $r<\delta<u$ by the node at $r$ and smooth saddle
at $u$. A convex combination of periodic-orbit means has zero
cofactor mean by \eqref{geo:orbit-means}. Thus \eqref{one:chord-means} applies
with $\mu=\delta$ and excludes $\delta=1$. If $\delta>1$ then
$T_z< T_r$ and $T_u<0$. The identity
$T_z-T_r=(z-r)((c-1)u-c)$ gives $u<c/(c-1)$, while $T_u<0$
gives $A<\beta<cu$. This contradicts
$A(c-1)-c^2=M(c-1)+(c-1)^2-1>0$. Hence $\delta<1$.
For either focus position we now have $T_r<0<T_z<T_u$ and
$u>c/(c-1)$. Off the curve set
$\theta=(\beta-1-2c)/(A-\beta)>-1$. The density
$\rho=|F|^\theta x^{-1-2c-\theta A}$ is integrable on the annulus.
Since $K(O)=0$, direct differentiation gives
\[
  \operatorname{div}(\rho X)/\rho
     =D(O)+(1+\theta)\beta(x-1)^2/x .
\]
Its weighted integral vanishes as in \eqref{geo:weight}, so
$\beta D(O)<0$ since $D(O)\ne0$.

We compare two tests on the same projection $0<t<u$. The corrected
$D-K=N(Y-t)$ gives the increasing-weight test following
\eqref{one:endpoint} whenever $1<c\le2$ and $a\ge(c-1)u$.
Otherwise cancel the saddle $u$ as in Corollary~\ref{ret:saddle-weight}.
It is smooth or missing since $(D-K)(u)\ne0$, and the pencil bound
makes the test nonzero at the focus. Put $C=c-1$, $\tau=c/C$ and
$d=z-u$. Now $C+u/(u+a)>1$: either $C>1$ or $a<Cu$.
Thus failure of \eqref{one:endpoint} at $u$ requires $d<u$.

On the curve $Y=1$. Put $k=-c(1-a+u+z)-N$. At the saddle,
$\beta=-u(Au+k)+\epsilon cd(u+a)/N$, with $\epsilon=1$ on a
smooth branch and zero at a missing point. Inserting this in $T_z>0$ gives
\[
 d>\frac{u[M(u-1)+1+a]}{c(u-1)+\epsilon c(u+a)/N}\ge Nu/c>u ,
\]
since $N=M-1$ and the focus line gives $M\ge2c$.
This settles the on-curve focus.

Off the curve set $b=-\beta/A>-1$. The smooth saddle and the
focus trace give
\[
 cd(u+a)=AN(u+b)(u-Y),\qquad
 ca=Ab+c(u+z)-1-c+N(Y-1).
\]
If $\beta>0$, then $\beta D(O)<0$ gives $Y<1$. Under $z<2u$ the
trace gives $c(u+a)<Ab+4cu\le A(u+b)$ since $A=M+2c$.
The saddle would give $d>N(u-1)>Nu/c>u$, as $u>\tau$.
For $\beta<0$ we have $b>0$ and $Y>1$. The trace gives $a>z+Ab/c$
since $cu>c+1$. Thus the increasing weight already covers $c\le2$.
For $c>2$, eliminating $a$ from the last two equations gives
\[
 N(u-Y)=d\left(1+\frac{Cz-M-c}{A(u+b)+d}\right).
\]

To bound the actual projection, take the positive root $s$
of $Cs^2-Ab s-cauz=0$. The chord sign $T_{-a}<0$ gives $s>a$.
The line of slope $s$ through the node at $-a$ misses the disk:
its normal speed is affine on the line and vanishes at the node.
Its intersections with $xy=1$ have ordinates $-a$ and $v=s/a>1$,
so the disk projects into $0<t<v$ and $Y<v$. Since $a>z+Ab/c$, $v(v/\tau-1)<(z/a)(u-v)$, which gives
$v<\sqrt{\tau u}<(u+\tau)/2$ (for $v\le\tau$ use $u>\tau$).
If \eqref{one:endpoint} fails here, $z<\tau v$ implies
$Cd<\tau$ since $\tau<2$. Put $x=u-\tau$. The saddle identity
gives $Nx/2<N(u-Y)<5d/4$, so $Cx<5\tau/(2N)<1$ and
$C(z-\tau)=C(d+x)<3<N$. Substituting the trace in $T_{-a}<0$
now gives $N(Y-1)<Cx(z-\tau)-1/C<Nx-1/C$. Hence
$N(u-Y)>(N+1)/C$, contradicting $N(u-Y)<5\tau/(4C)$.
This proves the required decrease in the remaining case.

\subsection{One transverse branch}\label{sone:first}\label{seleven:one-transverse}\label{sth:one-transverse-short}

\label{snr:pair}
Set
$\alpha=i/e$ in lowest terms. Above the multiple point monodromy
groups the nonzero leading coefficients into $k$ orbits of length
$e$. At most one exceptional coefficient is zero. Thus
$M=ke+\eta$, $\eta=0,1$, and $x$ has degree
$J=k(e-i)+1$: the extra transverse branch supplies a simple pole,
the exceptional sheet none. In particular $J\ge4+2I$ and
$M/(M-1)\le c\le M/(3+2I)$.
We record why $i\le3$, independently of the positions of the
other finite points. Take the two occupied directions as axes,
so $X_2=(x(Ax+By),y(Cx+Ey))$ and $F_n=x^M y$.
Here $B=(1-\alpha)E\ne0$. If $C=0$, then
$Q=Ey^2+vx+zy+q$ with $v\ne0$, since an autonomous $y$ equation
precludes a periodic orbit. The horizontal transverse sheet
$y=\mathrm{constant}+O(1/x)$ gives bounded $P\,dy/dx$,
whereas $Q$ is unbounded on it. Thus $BC\ne0$. Translations give
lower terms $(ux+p,vy+q)$ with $pq\ne0$, because neither axis
can be invariant. The disk, crossed by neither axis, is in one quadrant.

Write $F/(x^My)=1+G_1+G_2+\cdots$, with $G_d$ homogeneous
of degree $-d$. In $G_d$ the monomials $x^{-j}y^{j-d}$ have
$j\ge d-1$, since the pole at $y=0$ has order at most one.
The coefficient of their highest $x$ pole under $X_2$ is
$(E-B)j-Ed$, which vanishes only at $j=d/\alpha$. For
$i\ge4$ this index is nonintegral at $d=1,2,3$.
The equation for $X_2G_1$ has a constant right side, so only
a multiple of $1/y$ could occur; its $x/y$ term forces $G_1=0$.
The constant cofactor term is therefore $Mu+v$. Next
$X_2G_2=-Mp/x-q/y$ forces $G_2=j_0/(xy)$ with
$Mp=(B+E)j_0$, $q=(A+C)j_0$. Finally
$X_2G_3=(u+v)G_2$ allows no pole of order two or more,
so $G_3=0$ and $u+v=0$. The following observation gives the
contradiction for $(a,b)=(M,1)$ and will be needed again.

\begin{lemma}\label{one:conic}
Suppose $P=x(Ax+By+u)+p$, $Q=y(Cx+Ey+v)+q$, $pq\ne0$.
Let $F_n=x^ay^b$, $a,b\ge1$, with $K(0)=au+bv$.
If $ap=(B+E)j$, $bq=(A+C)j$ and $u+v=0$, the carrier cannot
contain two nested limit cycles.
\end{lemma}
\begin{proof}
Set $H=xy+j/b$, $V=F/(x^{a-b}H^b)$. An axis misses the disk
because its normal velocity has constant nonzero sign. Differentiation
using the stated identities gives
\[
 XH|_{H=0}=-(a-b)py/b,\qquad
 X\log|V|=-\frac{(a-b)pj}{bxH}.
\]
If $a\ne b$, each proper arc of the conic is crossed in one
direction and therefore misses the disk. In the annulus $V^2$
has a positive interior maximum, contradicting the second identity.
If $a=b$, the conic is invariant and disjoint from the periodic
ovals, and $V$ is a regular first integral there.
\end{proof}

We have proved $i\le3$, hence $c=e/(e-i)\le4$. The focus and the
nonordinary node already use two finite base units. The other two
are a conjugate pair, two real affine units counted with multiplicity,
or include a base point at infinity. We first record a coefficient
identity used for both real and conjugate roots.

In \eqref{one:normal} write $\beta$ for the $xy$ coefficient of $Q$
and $Q_1=d_1y+j_1x$ for its linear part. For $i\ge2$ normalize $F_{M+1}=x^M(y-\kappa x)$. Here $\kappa,\kappa'$ are the
occupied and empty slopes. Put $R_1(t)=F_M(1,t)/(t-\kappa)$.
The degree-$M+1$ equation is
\[
 (c-1)(t-\kappa)(t-\kappa')R_1'-tR_1
             =K(0)-(d_1t+j_1)/(t-\kappa).
\]
A polynomial part would have degree $1/(c-1)=(e-i)/i$, which is
not an integer. Substituting $R_1=-\nu/(t-\kappa)$ gives
\begin{equation}\label{snr:nonunit-layer}
 c\nu=K(0)-d_1,\qquad [(2c-1)\kappa+\beta]\nu+d_1\kappa+j_1=0 .
\end{equation}
When all base units are affine and the focus lies off the curve, normalize the focus to $(1,1)$ and let $r_j$ be the three exterior ordinates, counted with multiplicity.
Write $R=K_x/c$ and $p_0=\prod r_j$. The leading equation gives $\kappa=-p_0/R$,
$K(0)=-(M+c)-cR$ and $(2c-1)\kappa+\beta=c(\kappa+R)$. Eliminating $\nu$ gives
$R(d_1-K(0))=K(0)\kappa+j_1$. With
$d_1=-c(1+\sum r_j)$ and $j_1=-c(p_0+\sum_{j<k}r_jr_k)$ this is
\begin{equation}\label{one:transverse-slope}
                   c\prod_j(R-r_j)+M(R^2-p_0)=0 .
\end{equation}

\paragraph{A conjugate pair.}
Both points are smooth
by Section~\ref{inf:finite-inputs}. The other exterior point is
the nonordinary node $E$. Here $\ell=3+I$ and the total affine
Milnor number is $\mu_E+I$. Thus \eqref{sgeo:milnor} gives
$d=\mu_E-1=M(M-1)/c$. Use its ordinate as the unit, so $E=(1,1)$
and $O=(1/w,w)$. In these coordinates
$W(t)=c(t-1)(t-w)G(t)$, $G(t)=t^2-St+B>0$ on $\mathbb R$.
The positive determinants at $1,w$ give $w=-W_0<0$ and $B>0$.
Put $A=M+c$, $q=M-1$, $N=q-c$, and write $H=K$, $a=A$ for an
off-curve focus and $H=D-K$, $a=-N$ for an on-curve focus.
On $xy=1$ the focus equation gives $H=a(t-w)(t-m)/t$.
The product of the $x$ coefficients of $H,D-H$ is $c(c-1)wB$ by
the quadratic direction equation. They are therefore $awm$ and
$c(c-1)B/(am)$, with $m\ne0$.

At the smooth pair $H(D-H)=\det DX$ by \eqref{geo:smoothpair}.
Cancel $t-w$ at these two roots and reduce
$a(t-m)(D-H)\equiv c(t-1)(2t-S)$ modulo $G$, using
$1/t\equiv(S-t)/B$. With $d_0=a-c$ this gives
\begin{align}
 S&=[ad_0w+a(2d_0-1)m+c(1-d_0)]/[d_0(a-1)],\notag\\
 C_m G(m)&=c(1-m)(S-2m),\qquad C_m=Mq-c(c-1)+c(c-1)/m .
 \label{snr:h}
\end{align}
If $m>0$ then $C_m>0$. Were $S\le0$, we would have
$G(m)>m(m-S)$, contradicting \eqref{snr:h} for $m\le1$.
For $m>1$ that equation is also impossible since $C_m>2c$ and
$(m-1)(2m-S)<2m(m-S)$. Thus $S>0$. In the reflected coordinate
$t=-1/x$ the test $D-(1+2c)K/A$ has the positive weight
$t^{1-c}/[(1+t)G(-t)]$, strictly decreasing because
$G(-t)=t^2+St+B$. This reflection changes the signs of both
coordinates and reverses time, putting the focus at $t=W_0>0$.
Here $\rho=(1+2c)/A<1$ by $M/c\ge3$ and $c>1$.
Corollary~\ref{ret:saddle-weight} applies on the positive axis.

For $m=-p<0$ we need a bound on the smaller node weight $u$
when the focus lies on the curve or $i=1$. In these cases
\begin{equation}\label{snr:on-weight-cap} u\le M/c .\end{equation}

Indeed, put $b=e-i$, $L=kb=J-1\ge3$. The finite polar identity,
subtracting the double focus when present, gives
$uv-u-v=Mq/c=(M-1+\eta)L$. If $u>M/c=L+\eta/c$, then
$u\le\tau\le J$ forces $\tau=J$. For $f=1$ the weights
\eqref{snr:weights} give $u=L+1/\sigma$ and
$v=\sigma L+1=(M-1+\eta)L/(L-1)$. The flag $l=1$ would give
the noninteger $rj=\sigma(L-1)=M-2+\eta+1/L$. Thus $l=0$,
$v=rj+1$ is integral and $L-1\mid ki+2\eta$. If $\eta=1$,
$u>M/c$ gives $\sigma<c$ whereas
$\sigma=(cL+1)/(L-1)-1/L>c$. Hence $L-1\mid ki$ and,
multiplying by $b$, $L-1\mid i$. This is impossible for $i=1$
or for an on-curve focus, where $L\ge5$ and $i\le3$.

For $f=0$ we have $u=J$, $v=M+\eta+1/L$. Thus $l=1$, since
otherwise $v=rj$ is integral. Now $rj=Lv/(L+1)$ gives
$L+1\mid ki+2\eta-2$. If $\eta=1$, multiplication by $b$ gives $L+1\mid i$, again impossible. Otherwise $OE$ uses $J$ intersections at $E$ and
$4+2I$ on the ovals and at $O$, so $ki\ge4+2I$. Thus
$L+1\mid ki-2$ implies $b<i$ and $L+1\mid i+2b$. Only an
on-curve focus is possible, with $L\ge5$ and $(i,b,k)=(3,2,3)$.
Here $n=16$, $J=7$, $v=15+1/6$. The conic through $O$ tangent
to the slow eigenline at $E$ and to infinity at the multiple point
(Section~\ref{snr:sole}) gives at least $\min(v,2J)=14$ intersections
at $E$, $\min(2i,e)=5$ at each of the three infinite places and six
at the focus and ovals. This exceeds $2n=32$.

Suppose first that the focus is off the curve. If $i\ge2$, rescale
the focus ordinate to one. In \eqref{one:transverse-slope} we have
$R=Ap/(cW_0)>0$, $p_0=B/w^3<0$, and the sole real exterior ordinate
is $1/w<0$. Both terms are positive. If $i=1$, the node bound gives
$v=1+(Mq/c+1)/(u-1)\ge M^2/(M-c)$. The fast eigenvalue
$A(1+W_0)(1+p)/u$ exceeds $1+W_0$. Since the focus chord
\eqref{node:focus-chord} gives $\chi_E(1+W_0)>0$, the slow
eigenvalue $A(1+W_0)(1+p)/v$ also exceeds $1+W_0$. Hence
$p>c^2/(M^2-c^2)$ and $C_m>M(M/c-1)>0$. But the first equation
in \eqref{snr:h} gives
$S-2m=A(w-w_0)/(A-1)<0$, where $w_0=[(M-c)p+cq]/(AM)>0$.
The second equation would make $G(m)<0$.

Finally suppose the focus lies on the curve. Put $\Delta=Mq/c$.
At the node, $(D-K)(E)=-N(1+W_0)(1+p)$ and the weights give
the slow and fast eigenvalues
\[
 \lambda_s/(1+W_0)=Nu(1+p)/\Delta,\qquad
 \lambda_f/(1+W_0)=Nv(1+p)/\Delta .
\]
The line $OE$ gives $u\le\tau\le M-5\le N$. Thus $Nv\ge uv>\Delta$,
and both eigenvalues exceed $1+W_0$ by the same focus chord.
Using $u\le M/c$ gives $Np>c$. The real chord through the
conjugate points has coefficient $(c-Np)[W_0+(c-1)B/(Np)]<0$.
It has the sign of $(1+p)(p-W_0)$ by \eqref{one:chord-means},
so $W_0>p$.

We use a characteristic line to locate the focus relative to the node.
For a real eigendirection $d$ at an equilibrium $S$ outside the outer
closed disk, put
$\ell(Z)=\det(d,Z-S)$ and $J(Z)=\nabla\ell\,DX(O)(Z-O)/\ell(O)$.
The characteristic line misses the closed disk, since its normal speed
has a double zero at $S$ and an invariant line has been excluded.
The quadratic chord identity $DX(S)(S-O)=-DX(O)(S-O)$ gives $J(S)$
equal to the normal eigenvalue. Hence $X\ell-\ell J$ has double zeros at
$O,S$ and is a constant times the square of the line $OS$. Its coefficient
has the sign of $\det(d,X_2(d))$, by evaluation along the characteristic
line. Integrating $X\log|\ell|$ against the periodic measure of
\eqref{geo:orbit-means} and using $\ell(O)\ell(Z)>0$ gives
\begin{equation}\label{sinf:eigenline-mean}
 \det(d,DX(O)(\langle Z\rangle-O))\det(d,X_2(d))<0 .
\end{equation}

Put $v_*=(1,-W_0p)$ and $s=\lambda_s-1>W_0$. The zero mean of
$D-K$ on a carrier oval and the segment relation in
Section~\ref{snr:section} make its mean displacement from $O$ a
negative multiple of $v_*$. At the focus $\det(v,DX(O)v)>0$ for
every $v\ne0$, since the form has no real zero direction and takes
the value $-P_y(O)=1/W_0$ at $(0,1)$. The first component of $DX(O)v_*$
is $p-W_0<0$, so its second is positive. Consequently
$\det((1,s),DX(O)v_*)>0$. Apply \eqref{sinf:eigenline-mean} to the
node eigenline of slope $s$. It gives $(c-1)s^2+\beta s+cwB>0$.
This quadratic has negative constant term and its positive root is
$\kappa W_0$, $\kappa=Np/(c-1)$, by the cofactor slope equation.
Thus $\lambda_s>1+\kappa W_0$. But the weight bound gives
$\lambda_s\le N(1+p)(1+W_0)/q<1+\kappa W_0$.
For the strict inequality fix $W_0>p>c/N$. At $p=c/N$ its left
side is $1+W_0$, and the right side increases faster with $p$
since $(N+1)W_0>c-1$. This excludes the conjugate pair.

\paragraph{Four real affine units.}
Normalize the focus to $(1,1)$. By \eqref{one:real-order} the roots
are $-a<0<1<u\le z$. We compare returns on $0<t<u$, which contains
the disk projection. The same test will apply whether there are one
or two nonordinary nodes.
Put $H=M+c$, $L=M-1-c$, $T=D-K$. As above $M/c\ge3+2I$. If $s,s'$ are the occupied and empty roots of
$(c-1)r^2+br+h$, write $cR=-(c-1)s'$, $cS=-(c-1)s$.
Acting on $x^M(y-sx)$ gives $(K_y,T_y)=(H,-L)$ and
$(K_x,T_x)=c(R,S)$, so $RS=-\alpha auz$ and $b=c(R+S)$.
The original field gives, on $xy=1$,
\[
 D(t)=(1+2c)t+c(R+S)/t+c(a-1-u-z),\qquad
 \det DX(u)=-c(u+a)(u-1)(z-u)/u .
\]
On $xy=1$ the cofactor vanishing at the focus is
$H(t-1)(t-m)/t$ off the curve and $-L(t-1)(t-m)/t$ on it,
where $m=cR/H$ and $m=-cS/L$, respectively. In the first case use the convex combination of periodic
measures with zero $K$ mean from \eqref{geo:orbit-means}. In the second
use the zero $T$ mean on a carrier oval. These choices give a zero mean
for the displayed cofactor in both cases. For an omitted exterior
ordinate $j$ the other two have product $-auz/j$. Thus \eqref{one:chord-means} gives
\begin{equation}\label{one:two-node-chords}
 \operatorname{sgn}[-(j-R)(j-S)/j]=\operatorname{sgn}[(j-m)(1-m)].
\end{equation}
The chord signs and $RS\ne0$ exclude $m=0,1,-a,u,z$. Off the
curve we also have $m<z$. Indeed $\chi_z(z-1)<0$ by
\eqref{node:focus-chord} and $\det DX(z)\ge0$, so both eigenvalues are nonnegative. At $z$ the pencil gives
$K(z)\ne0$ and hence $F=0$. The leading Darboux equation makes
$K(z)$ a nonnegative integer combination of the eigenvalues,
so $K(z)>0$, even for $u=z$.

At $u<z$ a smooth saddle satisfies $K(u)T(u)=\det DX(u)$. At
an ordinary or missing point $T(u)=0$ or $K(u)=0$, respectively.
When $u=z$ the focus chord gives a positive trace, so the double root
is a saddle-node. By the local alternatives in Section~\ref{sgeo:local}
its cofactor product is zero as well. We use this zero product directly
at a collision. For $m>0$ put $B=-S>0$, so
$BR=\alpha auz$.
If \eqref{one:endpoint} holds at $u$, then $u<z$ and cancelling
the simple saddle gives the comparison of Corollary~\ref{ret:saddle-weight}
on $0<t<u$. The test is nonzero at the focus by $D/K<1$ at a smooth
saddle and by the pencil at an ordinary or missing saddle. Also $T+(B/R)K=D-(1-B/R)K$
has no $1/t$ term after correction, and its focus value is $D(O)$
or $(B/R)D(O)$. Since $B/R>0$, this is a mixed test with
$\rho=1-B/R<1$. Its weight $t^{2-c}/[(t+a)(u-t)(z-t)]$
increases on $0<t<u$ for $c\le2$, $a\ge(c-1)u$, by the
logarithmic derivative following \eqref{one:endpoint}, also when $u=z$.

If $m>z$, only an on-curve focus is possible. The signs at $-a,z$
give $B<a$ and $R>z$. Since $T(u)>0$, the smooth saddle product
gives $K(u)<0$, while at a missing saddle or a repeated root
$K(u)=0$. But the trace gives
\[
 K(u)=M(u-1)+1+c(a-B)+c(R/u-z)>[M-cz/u](u-1)+1 .
\]
Hence $z/u>M/c\ge5$. For $c>2$ this gives
$(z/u-1)(c-1)>1$, so the endpoint comparison applies. For
$c\le2$, $a>B=Lm/c>Lz/c\ge3u$ gives the increasing weight
test. The remaining possibilities are $m<0$, $0<m<1$, and $1<m<z$.
The chord at $u$ will distinguish its position relative to $m$ when needed.

Now let $m<0$. The sign at $z$ gives $S>z$ and hence
$R/u=-\alpha az/S> -\alpha a$. On the curve $T(u)<0$.
At a smooth saddle $K(u)=|\det DX|/|T(u)|$ and at a missing one
it vanishes. The zero product at a repeated root gives the same bound. Thus
\[
 K(u)\le c(u+a)(z-u)/(Lu+cS)<u+a.
\]
But the trace gives $K(u)=M(u-1)+1+ca+cR/u+c(S-z)>u+a$.
Off the curve write $R=-\lambda a$. The sign at $-a$ puts $-a$
between $R$ and $m=cR/H$, so $1<\lambda<H/c$; also
$\lambda<\alpha u$ since $S>z$.
Here $K(u)>0$. The smooth saddle product gives the bound
\[
 (K-D)(u)\le\frac{c(u+a)(z-u)}{Hu+c\lambda a}\le(z-u)/\lambda ,
\]
also valid since $T(u)=0$ at an ordinary double or repeated point.
Yet the trace gives $(K-D)(u)=(M-1)u-M+c(1-\alpha/\lambda)z+
c(\lambda-1)a>z/\lambda$, since $M/c\ge3$ and $u>1/\alpha$.

For $0<m<z$, reading \eqref{one:two-node-chords} at $-a,z$ gives
$B>a$, $R>z$, $u>1/\alpha$ if $m<1$, and the reversed
inequalities if $m>1$.
Consider first $0<m<1$ and $c\le2$. The quotient of the corrected
cofactor vanishing at the focus by $g$ is proportional to
$J_m=t^{1-c}(t-m)/[(t+a)(u-t)(z-t)]$. It is nonpositive up
to $m$, and for $m<t<u$,
\begin{equation}\label{one:unit-quotient}
 t(\log J_m)'=1-c+\frac{m}{t-m}+\frac a{t+a}
                              +\frac t{u-t}+\frac t{z-t}.
\end{equation}
If $u/m\le9$, the terms with $m,u$ sum to at least
$2/(\sqrt{u/m}-1)\ge1\ge c-1$, giving strict comparison across the
focus and contradicting the zero mean. We may therefore take
$\mu=m/u<1/9$ and, by the increasing test, $x=a/u<c-1$.
If \eqref{one:endpoint} fails at $u$, then
$z/u-1<1/[c-1+1/(1+x)]<1$.

At the exterior point $u$ set $(Y,A)=(K-D,H)$ off the curve and $(K,L)$ on it,
evaluating $Y$ at $u$. The same local products, including zero at $u=z$, give
\[
 0\le Y/u\le\frac{c(1+x)(z/u-1)}{A(1-\mu)}<3/4
\]
since $H\ge4c$ and, on the curve, $L\ge3c$. Off the curve the
trace gives $Y=(M-1)u-M+c(z-R)-ca(1-\alpha z/R)$.
Using $cR=Hm$, $z>a$ and $u>1/\alpha$ yields
$Y/u>M/c-1-H/9\ge10/9$. On the curve
$Y=M(u-1)+1+ca-Lm+c(R/u-z)$. Since $R>z$ and $z<2u$,
$Y/u>(M-2c)(1-1/u)-L/9>M/c-2-L/9\ge20/9$.
This proves the endpoint bound for both focus positions and excludes a collision.

For $1<m<z$ off the curve, $u<1/\alpha\le H/c<R$ and
\eqref{one:two-node-chords} at $u$ gives $u<m$. Hence
$z>R=Hm/c$ gives $(z/u-1)(c-1)>M\alpha\ge1$, as needed in
\eqref{one:endpoint}. For $m>1$ on the curve with $c\le2$, we have
$a>B=Lm/c>L/c\ge3$, while $(c-1)u<c\le2$. The increasing weight
test applies.

It remains to consider $c>2$, for which $i\ge2$. Off the curve
only $m<1$ remains, with $R>z$. Both terms in
\eqref{one:transverse-slope} are then positive. On the curve
the occupied slope is $\kappa=B/\alpha$ and
$c\nu=-L(1+m)$ by \eqref{snr:nonunit-layer}. In the coordinates
$x,\ell=y-\kappa x-\nu$ one has
$X\ell=(cy+cRx+d_1+c\nu)\ell+\mathrm{constant}$ by the other
equation there, where $d_1$ is the linear $y$ coefficient of $Q$.
After dividing the field by $\kappa$, the first diagonal entry at
the focus is $1+1/\kappa$, and the off-diagonal product is
\[
 (1+R/\kappa)c\ell(O)/\kappa
       =(1+R/\kappa)[(M-1)/\kappa-1]<0 .
\]
Thus $\kappa>M-1$, giving $m=(c-1)\kappa/L>1$.
If the endpoint test at $u$ fails, then
$R<z<u/\alpha<1/\alpha^2<4<M-1$.
The displayed product is now greater than $-1$. The focus
discriminant bounds the difference of the diagonal entries by
two, so $D(O)>0$. For any cycle write $v=\langle1/t\rangle$.
Subtracting the signed chord means for $z,-a$ gives $v<1$.
Using the zero mean of $T$ on a carrier cycle and of $K$ on any
other cycle, its characteristic exponent has the sign of
$D(O)/H+(cR/H-m)(v-1)>0$, since $cR/H<4/6<1<m$.
All cycles would repel, contrary to the annulus argument. This exhausts the real affine orders.

\paragraph{A base point at infinity.}
Only the horizontal direction can be a base point, since $P_2=xy$ and
$Q_2(0,1)=c$. Thus $Q=cy^2+(b x+d)y+jx+l$, $b\ne0$ by
distinctness of the directions. If the horizontal direction is empty
its base scheme lies on $K^h=0$ and has length one by
Proposition~\ref{geo:pencil}. The focus lies on the curve.
If the direction is occupied then $F_n=x^M y$ and $K=Hy+bx+k$,
so $(D-K)^h=0$ there and the focus is off the curve. Set $v=-j/b$,
$Y=y-v$. The two highest powers of $x$ in $XF=KF$ give
$F=x^M Y+x^{M-1}g(Y)+\cdots$ and
$b(Yg'-g)=(k-d-cv)Y+\mathrm{constant}$. Thus $d-k=-cv$.
If $j=0$ then $D-K=-Ly$ has the nonzero carrier mean
$-L\langle 1/x\rangle$. Hence $j\ne0$, and the base point is simple:
in the chart $x=1$ the first base equation is $y=z^2$ and the
second starts with $jz$.

In either case the three affine units are the focus, a nonordinary
node and a simple real saddle. Indeed the determinants have the signs
of the derivatives of the cubic $W(t)/t$ at its three roots. By
\eqref{ret:cubic-axis} we have $b>0$ and, with the focus still at one,
the saddle and node ordinates satisfy $1<u<z$. Then $j=-cuz<0$.
In the occupied case $v>0$ and $D-K=-Ly-cv$ has strictly negative
carrier mean. In the empty case the occupied slope is $-b/(c-1)$,
so $K_x=0$. Thus $R=0$, $a=0$, $S=b/c>0$, and $m=-cS/L<0$.
The chord omitting $z$ has one endpoint at infinity;
\eqref{one:chord-means} gives $b-cz>0$. The saddle is smooth since
the focus and the base point exhaust the pencil allowances. The same
saddle product and trace as in the real case give
$K(u)<u$ and $K(u)=M(u-1)+1+c(S-z)>u$.

\begin{theorem}\label{one:theorem}
Let a real polynomial field of degree at most two leave invariant a
reduced minimal real irreducible curve. If precisely one point of
its projective closure has intersection multiplicity at least two
with the line at infinity, the curve contains at most one limit
cycle.
\end{theorem}
\begin{proof}
Lemma~\ref{slow:inputs} excludes $n\le5$. For $n\ge6$ the
number of transverse ends is zero, one or two. Sections~\ref{sone:single},
\ref{sone:first} and~\ref{sone:double} exclude these three cases.

\end{proof}

\section{Two multiple directions at infinity}\label{sec:two}\label{stwo:local}

Let $a,b\ge2$ be the two intersection numbers and $h=0,1$ that
at the third direction. We first derive the two-axis field. The local
equations and the smooth-point identity \eqref{geo:smoothpair} exclude
a conjugate pair before we order the four real base points.

\subsection{The two axes and the third direction}
Choose the vertical and horizontal directions to be the two multiple
directions. Write $\alpha,\beta$ for the first exponents at which
distinct Puiseux sheets separate there. Section~\ref{sec:infinity}
gives
\begin{equation}\label{two:spectrum}
 \alpha,\beta>0,\qquad \frac1\alpha+\frac1\beta>1,
 \qquad n=a+b+h .
\end{equation}
The strict inequality says that the index of the third direction is
negative. With separate nonzero scalings of the two coordinates the
homogeneous part of the field takes the form
$(x(x+By),y(Cx+y))$, where $B=1-\alpha$, $C=1-\beta$.
The two pure square coefficients can be normalized since the indices
at these directions are positive and finite. The local argument of Lemma~\ref{slow:elliptic}
excludes integer exponents $1,2,3$ at any multiple direction.
Thus $BC\ne0$. Translating $x$ and $y$ removes the pure $y$ term in
the first component and the pure $x$ term in the second. Thus
\begin{equation}\label{two:field}
 P=x(x+By+u)+p,\qquad Q=y(Cx+y+z)+q .
\end{equation}
If $p=0$ or $q=0$, an axis is invariant and the invariant-line
case applies. Otherwise each axis has nonvanishing normal velocity
and misses the closed outer periodic disk. Put
\[
 k=\frac\beta\alpha,\qquad
 L=y-kx+\frac{k(z-u)}{1+k},\qquad
 \kappa=\frac{z+ku}{1+k}.
\]
Direct differentiation gives $XL=(x+y+\kappa)L+r$, with
$r=q-kp-\kappa k(z-u)/(1+k)$. The same argument applies to
$L=0$. In these coordinates
\begin{align}
 F_n&=x^ay^b(y-kx)^h,\nonumber\\
 K_x&=a+Cb+h, &K_y&=Ba+b+h,\label{two:grad}\\
 D_x&=2+C, &D_y&=2+B.\nonumber
\end{align}
Indeed the homogeneous cofactors of $x,y,y-kx$ are $x+By,Cx+y,x+y$,
respectively. No identity for the constant term of $K$ is implicit
in \eqref{two:grad}.

\subsubsection{The unoccupied third direction}\label{stwo:unoccupied}
This calculation uses only the original field, the two ovals and the focus.
Suppose $\alpha,\beta>1$ and $h=0$. With
$G=F/(x^ay^b)$ the original polynomial identity becomes
\[
 XG=(K(0)-au-bz-ap/x-bq/y)G .
\]
Write $G=1+G_1+G_2+\cdots$, where $G_m$ is homogeneous of degree
$-m$. On a monomial $x^{-i}y^{i-m}$ the extreme coefficient at
the vertical end is $\alpha i-m$, and the horizontal end gives the
same rule with $\beta$. Thus $G_1=0$, $K(0)=au+bz$, and
$G_2=c/(xy)$ with
\begin{equation}\label{two:second}
 ap=(2-\alpha)c,\qquad bq=(2-\beta)c .
\end{equation}
Since $BC>0$, the disk has $xy<0$. At a positive interior maximum
of $G^2$ between the cycles we have $ap/x+bq/y=0$. Hence $pq>0$,
and \eqref{two:second} and \eqref{two:spectrum} give
$1<\alpha,\beta<2$.

At level $m$ a pole exceeding that of the source
requires $\alpha i=m$ or $\beta j=m$. Unless an exponent is $3/2$,
the pole bounds at level three are one at both ends. Hence $G_3=0$
and $u+z=0$, and Lemma~\ref{one:conic} applies by \eqref{two:second}.

Consequently, if the third direction is unoccupied and both exponents
exceed one, one of them equals $3/2$.

\subsubsection{A transverse third branch and an exponent above two}\label{snr:triangle}
Suppose $h=1$ and both exponents exceed one.
At a focus the products of the off-diagonal entries in the coordinates
$(x,L)$ and $(y,L)$ are respectively $B(1+k)x_OL(O)$ and
$-C(1+1/k)y_OL(O)/k$. Both are negative. After simultaneous reversal
of coordinates and time the three barrier lines therefore put the closed
disk in $x>0$, $y<0$, $L>0$. Scale their intercept to one and put
$\delta=1+k-\beta>0$. For $F/(x^ay^b)$, whose top term is $y-kx$,
the extreme pivot at Laurent level $j$ is $\alpha i-j$ for an $x$ pole
of order $i$ and $\beta i-j$ for a $y$ pole. At $j=1$ all poles are
excluded, so the next term is a constant. Comparing $x,y$ gives that
constant as $1$ and the constant cofactor of the third factor as
$\kappa$. At $j=2$ a pole of order even two has nonzero pivot, so the
following term is $A/x-kE/y$. Comparing $y/x,x/y,1$ gives
\begin{equation}\label{two:thirdside}
\begin{gathered}
 K=a(x+By+u)+b(Cx+y+z)+x+y+\kappa,\\
 (2-\alpha)A=ap,\qquad (2-\beta)E=bq,\qquad
 r=(2\delta+\beta)(A-E).
\end{gathered}
\end{equation}
Write $X_0=x_O$, $Y_0=-y_O$, $Z_0=L(O)$, $P_0=p/X_0$, $Q_0=q/Y_0$.
The equilibrium equations are
\[
 P_0=(Z_0+\delta Y_0)/k-\kappa,\qquad Q_0=Z_0+\delta X_0+\kappa.
\]
Here we need the transverse calculation only for a conjugate pair
of finite equilibria. At the two real points use positive coordinates
$x,-y$. In either of these projections the equilibrium quartic has
positive leading coefficient $\Delta=1-BC$ and positive constant
term, $p^2$ or $q^2$. Its derivative at the focus is positive:
eliminating the other variable gives $-B x_O\det DX(O)>0$
in the horizontal chart, and exchanging axes and reversing both
coordinates and time gives the same formula with $C$ in the other.
The conjugate quadratic factor is positive. Thus the remaining real
point $(x_i,-Y_i)$ satisfies $0<x_i<X_0$, $0<Y_i<Y_0$.
Subtracting the equilibrium equations after division by the respective
coordinates gives
\[
 1-p/(x_iX_0)=(1-\alpha)(Y_i-Y_0)/(x_i-X_0)<0,\qquad
 1-q/(Y_iY_0)=(1-\beta)(x_i-X_0)/(Y_i-Y_0)<0 .
\]
In particular $P_0,Q_0>0$.

As $\alpha,\beta>1$ and $1/\alpha+1/\beta>1$, at least one exponent
is less than two. Neither equals two by \eqref{two:thirdside}. First
suppose $1<\alpha<2<\beta$, interchanging the ends if needed. Put
$g=2-\alpha$, $e=\beta-2$, $T=2\delta+\beta$. The third equation
in \eqref{two:thirdside} and $r=q-kp-\kappa$ give
\[
 (Ta/g+k)X_0+(Tb/e-1)(Q_0/P_0)Y_0=-\kappa/P_0<1 .
\]
In particular $\kappa<0<r$. At an off-curve focus
$aP_0-bQ_0=-r/Z_0$, and on the curve
$(a-1)P_0-(b-1)Q_0=\kappa$. The denominator of $\alpha$ is at
most $a$, whence $\alpha-1\ge1/a$. Since
$(\alpha-1)(\beta-1)<1$, we obtain $e<a-1$ and
$T/e>1+2/(a-1)$. Thus the coefficient of $Y_0$ exceeds
$a(1-1/b)+2a/(a-1)>3$ off the curve and
$a-1+2b/(b-1)>3$ on it. The coefficient of $X_0$ exceeds $\beta+2$.
Consequently $(\beta+2)X_0+(\alpha+2)Y_0<\alpha$. But the focus
discriminant gives
\[
 |X_0+Y_0-P_0-Q_0|<2\sqrt{(\alpha-1)(\beta-1)X_0Y_0}<X_0+Y_0.
\]
Inserting $P_0+Q_0=1+1/k-\beta X_0-\alpha Y_0$ gives
$(\beta+2)X_0+(\alpha+2)Y_0>1+1/k>\alpha$, a contradiction.

\subsubsection{A sign test when the exponents straddle one}
For $0<\alpha<1<\beta$ write $d=\beta-1$, $B=1-\alpha$,
$\Delta=1+Bd$. Scale the focus to $(1,t)$, $t>0$; its
off-diagonal product $-Bd x_Oy_O$ is negative. The two axes
have nonzero normal velocity, so the disk lies in $x,y>0$.
A
nonintegral value of $1/\alpha$ removes the free coefficient in the
first homogeneous equation of $XF=KF$. Indeed the extreme pole
coefficient can vanish only for $i\alpha=1$ or $i\beta=1$.
Without these poles, matching the next homogeneous term gives
\begin{equation}\label{two:first}
 K=aH_x+bH_y+h(x+y+\kappa),\qquad
 H_x=x+By+u,\quad H_y=-dx+y+z .
\end{equation}
For an integral $1/\alpha$ that coefficient must be retained. The line
$K=0$ can then no longer be located by that equation alone.

If $1/\alpha$ is nonintegral and $p,q>0$, there can be no two
carrier ovals.
For $h=0$, the logarithmic derivative
of $F/(x^ay^b)$ is $-ap/x-bq/y<0$ wherever $F\ne0$, impossible at
the positive maximum of its square between the ovals. For $h=1$ put
$E_x=1+\beta/\Delta$, $E_y=1+\alpha/\Delta$,
$A=a+\beta/\Delta$, $E=b+\alpha/\Delta$, and
$\gamma=\alpha\beta/(\alpha+\beta)<1$. Writing
$C_0=1+t+(\beta p+\alpha q/t)/\Delta>0$, coefficient
comparison yields $K=AH_x+EH_y+\gamma C_0$ and
$D=E_xH_x+E_yH_y+C_0$. Choose
$\lambda=-\max(E_x/A,E_y/E)>-1$.
The multiplier $|F|^\lambda x^{-E_x-\lambda A}
y^{-E_y-\lambda E}$ has weighted divergence, after division by
itself,
$(1+\lambda\gamma)C_0-(E_x+\lambda A)p/x
-(E_y+\lambda E)q/y>0$.
The annular flux argument excludes this last nonintegral case.

\subsection{Reality of the remaining finite points}\label{snr:two}\label{geo:real}
Suppose there is a nonreal pair. Let $M,N$ be the two masses in the order $\alpha\le\beta$ of the
exponents, and $h=0,1$ the third mass. The fourth affine base point
besides $O$ and the smooth pair is a simple saddle $S$ by the affine
index sum. At $S$ the curve has zero, one or two smooth branches.
The base lengths of the two cofactor lines allow at most one off-curve
point and at most one ordinary double point among $O,S$.
Thus $c_*=\ell-\mu_{\rm aff}$ counts smooth points and equals two or
three, the latter exactly when $S$ is smooth. By \eqref{sgeo:milnor},
\begin{equation}\label{snr:energy}
 M(M-1)\alpha+N(N-1)\beta=n(n-3)+c_* .
\end{equation}
For $\alpha,\beta<1$ the left side is already too small at
$\alpha=\beta=1$. Suppose $\alpha,\beta>1$. For $h=0$ we may put
$\alpha=3/2$, $d=\beta-1\in(0,1)$, by Section~\ref{stwo:unoccupied}.
Each axis meets its multiple direction with contact at least
the mass times its exponent, since both exponents are below two.
Thus $a/2\le b$ and $db\le a$. Each parallel line through the
focus uses at least the mass at infinity and four intersections
with the ovals, so $a,b\ge4$. Equation~\eqref{snr:energy} now reads
\[
 E:=2ab-a(a-1)/2-db(b-1)-2a-2b=-c_*\le-2 .
\]
If $b\ge a$, then $db\le a$ gives
$E\ge(a-2)b-a(a+1)/2\ge a(a-5)/2\ge-2$.
Equality would require $a=b=4$ and $d=1$.
If $b\le a\le2b$, replacing $d$ by one strictly decreases $E$.
The resulting quadratic is concave in $a$. Its values at $b,2b$
are $b(b-5)/2$ and $b(b-4)$, both at least $-2$.
This excludes a nonreal pair throughout $h=0$.

At $h=1$ the energy gives
$(M-1)(n-M\alpha)+(N-1)(n-N\beta)=-c_*$.
At the horizontal direction the common sheet equation for $s=y/x$
has linear term $\beta s$ and constant source of order $(1/x)^2$.
Hence $y=0$ has contact at least $N\min(2,\beta)$ there, and
the vertical axis gives $M\min(2,\alpha)$ at its direction.
Both terms in the energy identity would be nonnegative if
$\beta\le2$. Now $\alpha<2<\beta$ by the strict residue inequality
and the exclusion of integer orders one and two. The triangle
calculation above excludes this possibility as well.

It remains to consider $0<\alpha<1<\beta$. Write $B=1-\alpha$,
$d=\beta-1$ and $c'=c_*-2\in\{0,1\}$. The energy becomes
\[
 N(N-1)d=B M(M-1)+2(M-1)(N-1)+c'+2h(M+N-1).
\]
The horizontal through the focus has intersection at least $N$
at infinity, whence $M+h\ge4+2I$. Thus $M\ge3$ and $Nd>M+h$.
If $d<1$ the horizontal axis has contact at least $(1+d)N$,
contrary to $Nd>M+h$. Hence $d>1$, $2N\le n$ and $N\le M+h$.
Also $MB\ge1$ since the denominator of $\alpha$ is at most $M$.
In the field \eqref{two:field} write
\[
 a_0=Nd-M-h,\quad b_0=MB+N+h,\quad g=a_0+2-d,\quad e=b_0-2-B .
\]
Then $\nabla K=(-a_0,b_0)$ and $\nabla T=(g,-e)$.
All four numbers are positive. Indeed, putting $A=a_0-d-1$ gives
\begin{equation}\label{snr:cone-excess}
 A=M-3+h+\frac{(MB-2)(M-1)+c'+2h(M-1)}N .
\end{equation}
If $h=0$ then $M\ge4$, giving $A\ge M-3-(M-1)/2\ge-1/2$.
If $h=1$ then $A>M-2$. In either case $a_0=A+d+1>0$,
$g=A+3>0$ and $e=(M-1)B+N+h-2>0$.

Choose the simultaneous signs of coordinates and time so that
$Bx_O>0$ and $-dy_O<0$, possible by the focus discriminant.
In particular $x_O,y_O>0$. With $H=x^2+ux+p$, eliminating $y$
gives $W=H^2-Bx(-dx+z)H+B^2qx^2$. The leading and constant
coefficients are positive. The two real roots have the same sign,
and $\det DX=-W'(x)/(Bx)$ at a root. Thus $x_O<x_S$.
Interchanging the axes gives $0<y_S<y_O$.
The normal velocity along $x=x_S$ has just one zero, at $S$.
Each ray from $S$ therefore misses the disk by the entry and exit
argument; the same holds for $y=y_S$. In the disk $x<x_S$,
$y>y_S$, so $K>K(S)$ and $T<T(S)$. The interior maximum of
$F^2$ in the annulus and the zero mean of $T$ on either carrier
oval give
\begin{equation}\label{snr:saddle}
                   K(S)<0<T(S).
\end{equation}
Thus $S$ is smooth, $c'=1$, and the displayed numbers are its
normal and tangent eigenvalues. We now use the sign of the constant
$p$ in the horizontal component. An invariant axis excludes $p=0$.

For $p<0$ use capital letters $X,Y$ for the original coordinates and put
$L_S=X_S+BY_S+u=-p/X_S>0$. Change variables to
$x=X/X_S$, $y=(X+BY+u)/L_S$ and multiply the transformed field
by $L_S^{-1}$. Now $S=(1,1)$, $O=(1/w,w)$, $w=X_S/X_O>1$.
The positive time scaling preserves both signs at $S$.
The first component is $xy-1$ and the second has the form
$Q_*=cy^2+\beta_0xy+\gamma x^2+v_0y+p_1x+h_1$ with
$c=1/B>1$. On the hyperbola put
\[
 L(y)=y^2Q_*(1/y,y)=c(y-w)(y-1)G(y),\qquad
 G(y)=y^2-sy+b>0 .
\]
Take $U=K$ for $I=0$, $U=T$ for $I=1$, and $V=D-U$.
The slopes $A=U_y$, $A'=V_y$ are nonzero with opposite signs,
since $K_y=M+(N+h)c>1+2c$. Write
\[
 U(1/y,y)=A(y-w)(y-m)/y,\qquad
 V(1/y,y)=A' p_2(y)/y
\]
with $p_2$ monic quadratic. At $1$, $U(S)$ has the sign opposite
to $A$, hence $m<1$. In this chart all three roots of
$H=(y-1)G$ are smooth equilibria and satisfy $UV=L'/y$.
Comparing leading coefficients after evaluation at those three
roots gives the polynomial identity
\[
 D_0(y-m)p_2(y)=(D_0+3)H-yH',\qquad D_0=-AA'/c>0 .
\]
Its value at zero gives $m p_2(0)=(1+3/D_0)b>0$, and its value
at $m$ gives $mG'(m)/G(m)=D_0+2+1/(1-m)>2$.
Thus $s<0$ if $m<0$ (use $sm-2b>0$), and $s<2m<2$
if $0<m<1$.

On the disk $t=1/x>1$ the quadratic $G(t)$ is positive and
increasing, since $s<2$. Cancel the factor $t-1$ of the actual
smooth saddle using $D-\rho K$, $\rho=D(S)/K(S)<1$. In the well
\eqref{one:well} the resulting weight is $t^{1-c}/G(t)$.
It decreases strictly, and the test at the focus is nonzero.
Corollary~\ref{ret:saddle-weight} gives the contradiction.

For $p>0$, set $x_S-x_O=1$ by a positive dilation and the
corresponding time scaling. Write $O=(W,t(V+1))$, $S=(W+1,tV)$
with $W,V,t>0$. The two equilibrium equations give
$p=W(W+1)(1-Bt)$ and $q=t(t+d)V(V+1)>0$. Their Jacobians are
\[
 L_O=\begin{pmatrix}Bt(W+1)-1&BW\\-dt(V+1)&t-dV\end{pmatrix},
 \qquad
 L_S=\begin{pmatrix}1+BtW&B(W+1)\\-dtV&-d(V+1)-t\end{pmatrix}.
\]
The sign test following \eqref{two:first} leaves $\alpha=1/e_0$,
$e_0\ge2$, and hence $B\ge1/2$.
For $U=K$ off the curve and $U=-T$ on it, write
$\nabla U=(-a,b)$. In both cases $bd>a$. The differences for
$(a,b)=(a_0,b_0)$ and $(g,e)$ are respectively
$M(1+Bd)+h(1+d)$ and $(M-1)(1+Bd)+(h-1)(1+d)$;
they are positive since $(M-1)B\ge1$.

Put $H_1=P/x$, $H_2=Q/y$. Since the determinant of their
differentials at $O$ is $\det L_O/(x_Oy_O)>0$, write
$dU=s_1dH_1+s_2dH_2$ there. Cramer's rule gives $s_1>0$ from
$bd-a(t-dV)/[t(V+1)]>0$. Subtract their linear terms at $O$.
The two remainders are exactly $p(x-x_O)^2/(xx_O^2)$ and
$q(y-y_O)^2/(yy_O^2)$. If $s_2\ge0$, then
$s_1H_1+s_2H_2-U\ge0$, with equality only on $x=x_O$.
Both $H_i$ are logarithmic derivatives. On the curve integrate
over either oval. Off it take the positive interior maximum
of $|F|x^{-s_1}y^{-s_2}$ in the annulus. Its entire backward
semiorbit would have $x=x_O$, hence be the focus by the first
field equation. Thus $s_2<0$. The second Cramer numerator gives
\begin{equation}\label{snr:taylor}
        B(a+bt)W<b(1-Bt),\qquad Z=BtW<\frac{bt}{a+bt}<1.
\end{equation}
The real eigenvalues of $L_S$ lie strictly between its diagonal
entries because its off-diagonal entries have negative product.
On the curve this gives $g+et=T(S)<1+Z<1+et/g$, contradicting
$g=A+3>1$.

Off the curve write $a=a_0$, $b=b_0$ and $E=b-2+B$. The negative
eigenvalue $K(S)=-a-bt$ gives $dV>a-d+(b-1)t$. The focus
discriminant reads $(Z+dV+Bt-1-t)^2<4Z(dV+d)$. Solving this
quadratic inequality for $dV$ and comparing the bounds gives
\[
 A+Et<Z+2\sqrt{Z[1+d+(1-B)t]}
       <bt/a+2\sqrt{bt(1+d)/a}.
\]
For the last inequality use \eqref{snr:taylor} and
$a<b(1+d)$, so $[1+d+(1-B)t]/(a+bt)\le(1+d)/a$.

Thus the focus would require
\[
             A+(E-b/a)t<2\sqrt{bt(1+d)/a}.
\]
This is impossible by the arithmetic--geometric mean inequality
as soon as $AE\ge b$, because $a=A+1+d$.

For $h=1$, \eqref{snr:cone-excess} gives
$A=M-2+[MB(M-1)+1]/N\ge2$ by $M\ge3$, $N\le M+1$.
For $h=0,M\ge5$ it again gives $A\ge2$. In both cases
$b=MB+N+h\ge4$ and $2E>b$. For $h=0,M=4$ and $B\ge2/3$,
$A\ge1+3/N$ and $E>N$, so $(A-1)E>3>b-E$.
Only $M=4$, $h=0$, $\alpha=1/2$ remains. The real smooth saddle
supplies a third real component, so $g_{\rm geom}\ge2$.
There are at least three places at infinity and $\ell=3$;
the time identity $2g_{\rm geom}=n-1-r_\infty$ requires
$n\ge8$. Since $N\le4$, necessarily $n=8$, $N=4$. But
\eqref{snr:energy} now gives $\beta=37/12$, with denominator
greater than four. Thus all finite base points in the remaining configurations are real.

\subsection{The all-real configurations}
When both positive exponents are below one, Proposition~\ref{ret:two-axes}
applies directly.

\subsubsection{Both exponents above one}\label{stwo:triangle}
Take $x_O>0>y_O$, put $z'=-y$, $g=\alpha-1$, $d=\beta-1$,
and write $(X_0,Y_0)=(x_O,-y_O)$. The field becomes
\[
 \dot x=x(x+gz'+u)+p,\qquad \dot z'=z'(-dx-z'+z)-q.
\]
In the original coordinates $B=-g$, so the exponent in
\eqref{two:strip-weight} is $1-1/g$. The derivative
$H'(1)>0$ in the positive normalization places the focus
second or fourth in the real ordering. If fourth, the positive
quartic root product gives a positive exterior root $r$. We can
cancel another factor and leave $r$ in the denominator. At
distinct points take one of the two saddles. If a root is
multiple, cancelling it either preserves $r$ or leaves a copy
of $r$. Both remaining factors are positive on the disk, and
$1/(x-r)>1/x$, so the weight strictly decreases. This excludes
fourth position by Corollary~\ref{ret:saddle-weight}.
Exchanging the original axes, reversing both coordinates and
time, and scaling the new focus abscissa to one gives the same
proof for $z'$, with $d$ in place of $g$. Thus the focus is
second in each ordering. The positive root product puts all
four coordinates on the positive half-axis in each ordering.

The two exterior points with larger $x$ and the two with larger
$z'$ have a common point $(x_i,z_i)$. At this point the equations
of the chord from the focus $(X_0,Y_0)$ give
\[
  1-p/(x_iX_0)=-g(z_i-Y_0)/(x_i-X_0)<0,\qquad
  [1-p/(x_iX_0)][1-q/(z_iY_0)]=gd .
\]
Replacing $x_i,z_i$ by the smaller $X_0,Y_0$ makes both negative
factors strictly smaller. Their product now exceeds $gd$, giving
$\det DX(O)=-X_0Y_0[(1-p/X_0^2)(1-q/Y_0^2)-gd]<0$,
contrary to the focus.

\subsection{Inversion at an exterior saddle}

For $\alpha=1/2$ and $\beta>1$ the first projection in the proof of
Proposition~\ref{ret:two-axes} gives $O=(1,t)$ and $0<s\le v<1<w$.
The rightmost point $S_0=(w,y_w)$ is a simple saddle even if $s=v$. Indeed, in \eqref{two:quartic}, $H'(w)=\Delta(w-s)(w-v)(w-1)>0$ and
$\det DX(S_0)=-H'(w)/(Bw)<0$. On $x=w$ the normal velocity
$Bw(y-y_w)$ vanishes only at $S_0$. Lemma~\ref{geo:disk} rules out
a crossing of the disk, and a boundary tangency would also require
zero normal velocity. Thus the closed outer disk lies in $x<w$.

\begin{lemma}\label{two:inverse}
In the two-direction configuration with vertical exponent $1/2$,
let $S_0$ be a simple saddle whose vertical line misses the outer
closed disk and has nonzero normal velocity away from $S_0$. Inversion
at $S_0$ takes the nested carrier limit cycles to nested limit cycles
of a real field of degree at most two. Their common minimal carrier
has exactly one multiple direction at infinity.
\end{lemma}
\begin{proof}
Translate $S_0$ to the origin in coordinates $x_1,y_1$. With
$H=B=1/2$ and $B_1=P_y(S_0)\ne0$, \eqref{two:field} becomes
\[
 P=a_1x_1+B_1y_1+Ax_1^2+Hx_1y_1,\qquad
 Q=p_1x_1+q_1y_1+Cx_1^2+D_0x_1y_1+2Hy_1^2 .
\]
Set
$\Phi(x_1,y_1)=(U,Z)=(1/x_1,y_1/x_1^2)$. The inverse is
$(x_1,y_1)=(1/U,Z/U^2)$ and $\det D\Phi=-x_1^{-4}$.
Differentiating and multiplying the pushed-forward field by $U$ gives
\[
 \dot U=-a_1U^2-B_1UZ-AU-HZ,\qquad
 \dot Z=p_1U^2+(q_1-2a_1)UZ-2B_1Z^2+CU+(D_0-2A)Z .
\]
Both closed disks and a collar of the outer oval lie in the same
half-plane bounded by $x_1=0$. There $\Phi$ is an analytic
diffeomorphism onto the half-plane of the same sign of $U$, so the
image disks are compact and nested. Write $\Pi$ for the first return
to a transversal at either oval and $\phi$ for the restriction of
$\Phi$. On both sides of each oval the image return is
$\phi\Pi\phi^{-1}$ for $U>0$ and $\phi\Pi^{-1}\phi^{-1}$ for $U<0$.
For inversion about $(w,y_w)$ both ovals lie in $U<0$. A return and its
inverse have the same fixed points, so isolation is preserved even
at multiplier one.

To determine the image curve and its directions, write
$F=\sum f_{ij}x_1^i y_1^j$ and let $L=\max_{f_{ij}\ne0}(i+2j)$.
Then
\[
 G(U,Z)=U^L F(1/U,Z/U^2)=\sum f_{ij}U^{L-i-2j}Z^j .
\]
The terms with $i+2j=L$ have distinct powers of $Z$, so $U\nmid G$.
After $x_1$ and $U$ are inverted, substitution identifies the two
coordinate rings and carries the invariant prime ideal $(F)$ to $(G)$.
As $U\nmid G$, this ideal contracts to $(G)$ in $\C[U,Z]$. Thus $G$
is real, reduced, absolutely irreducible and invariant under the
polynomial field. By B\'ezout each image oval determines this same
minimal carrier.

At the old vertical end use $v=x_1/y_1$, $r=1/y_1$. With
$r=\tau^2$, Lemma~\ref{inf:sheets} gives $a$ sheets
$v=c_j\tau+O(\tau^2)$, including the possible single sheet with
$c_j=0$. Substitute $v=\tau\xi$ in $F^h(v,1,r)=r^nF(v/r,1/r)$.
Factoring into the $a$ sheets times a unit gives first term
$c\tau^a\prod_j(\xi-c_j)$ with $c\ne0$.
Each monomial of $F$ contributes $f_{ij}\xi^i\tau^{2n-i-2j}$.
At fixed $\tau$-exponent the powers of $\xi$ are distinct, so the
least exponent is also $2n-L$. Thus $L=2n-a$.

Let $F_m$ be the lowest nonzero homogeneous part of $F$ at $S_0$,
with $m=0$ if $F(S_0)\ne0$. By Section~\ref{sgeo:local} every branch at the saddle is a
smooth separatrix, unique in its eigendirection. Since $P_{y_1}(S_0)=B_1\ne0$,
neither eigendirection is vertical. Thus $m=0,1,2$ and
$F_m(x_1,y_1)=c_0\prod_{j=1}^m(y_1-t_jx_1)$ with distinct finite
slopes $t_j$ and $c_0\ne0$. In $G$ the monomial indexed by $(i,j)$
has total degree $L-i-j$. Consequently its degree $N$ and its
highest homogeneous part are
\begin{equation}\label{two:inverse-leading}
 N=2n-a-m,\qquad
 G_N(U,Z)=U^{N-m}F_m(U,Z)
         =c_0U^{N-m}\prod_{j=1}^m(Z-t_jU).
\end{equation}
The point $[0:1:0]$ has multiplicity
$N-m=a+2b+2h-2m\ge2$ because $a,b\ge2$, $h\ge0$ and $m\le2$.
Each $[1:t_j:0]$ has multiplicity one. This proves the lemma.
\end{proof}

By \eqref{two:inverse-leading} the image partition is $(N,0,0)$,
$(N-1,1,0)$ or $(N-2,1,1)$ according as $m=0,1,2$. Its degree
satisfies $N-n=b+h-m\ge0$. Theorem~\ref{one:theorem} covers every carrier degree for a field
of degree at most two. It therefore applies at degree $N$ to the
minimal carrier $G=0$ with its single multiple direction, excluding
the two image cycles.

For the remaining mixed exponents, Proposition~\ref{ret:two-axes}
applies to the four real affine base units.

\begin{proof}[Conclusion of the proof of Theorem~\ref{main:theorem}]
The multiplicities in Section~\ref{sec:infinity} give five rows up
to permutation. Theorem~\ref{one:theorem} excludes $(n,0,0)$,
$(n-1,1,0)$ and $(n-2,1,1)$. For $(a,b,0)$ and $(a,b,1)$ the
same-side exponents have been excluded by the homogeneous
equations and the two real projections. With exponents on
opposite sides of one, Lemma~\ref{two:inverse} and the one-direction
theorem apply at the half exponent; the vertical return comparison
applies throughout the remaining range.
This exhausts the intersection divisor of a putative carrier with
two limit cycles.
\end{proof}

\section*{Use of generative AI}
OpenAI Codex assisted in developing and checking parts of the proofs, drafting
and revising the manuscript, and writing symbolic verification scripts.

\end{document}